\documentclass[11pt]{article}
\usepackage[a4paper,hmargin=26mm,top=26mm,bottom=25mm,headheight=14pt,headsep=6mm]{geometry}
\usepackage[T1]{fontenc}
\usepackage{lmodern,amsmath,amssymb,amsthm,mathtools,enumitem,mathrsfs,amscd}
\usepackage{microtype,xcolor,fancyhdr,etoolbox}
\definecolor{accent}{HTML}{12646E}
\usepackage[colorlinks=true,linkcolor=accent,citecolor=accent,urlcolor=accent,
  pdftitle={The local Langlands correspondence for tamely ramified groups},
  pdfauthor={Manish Mishra}]{hyperref}
\newtheorem{mainthm}{Theorem}

\newtheorem{theorem}{Theorem}[section]
\newtheorem{proposition}[theorem]{Proposition}
\newtheorem{corollary}[theorem]{Corollary}
\newtheorem{lemma}[theorem]{Lemma}
\theoremstyle{remark}\newtheorem{remark}[theorem]{Remark}
\newcommand{\C}{\mathbb C}
\newcommand{\Z}{\mathbb Z}
\newcommand{\Q}{\mathbb Q}
\newcommand{\wh}{\widehat}

\newcommand{\cB}{\mathcal B}

\newcommand{\fs}{\mathfrak s}
\newcommand{\cusp}{\mathrm{cusp}}
\newcommand{\nr}{\mathrm{nr}}
\newcommand{\der}{\mathrm{der}}

\newcommand{\Fr}{\mathrm{Fr}}

\newcommand{\kk}{\mathbb F_q}
\newcommand{\tr}{\mathrm{tr}}
\DeclareMathOperator{\Irr}{Irr}
\DeclareMathOperator{\Hom}{Hom}
\DeclareMathOperator{\End}{End}
\DeclareMathOperator{\Ad}{Ad}

\DeclareMathOperator{\Res}{Res}
\DeclareMathOperator{\Ind}{Ind}
\setlist{nosep,leftmargin=1.6em}
\numberwithin{equation}{section}

\newcommand{\sdual}{\mathfrak s^\vee}
\newcommand{\CInd}{\operatorname{c\!-\!Ind}}
\newcommand{\Tor}{\mathcal T}
\newcommand{\pf}{P_F}

\newcommand{\wt}{\widetilde}
\newcommand{\G}{\Gamma}
\newcommand{\Gk}{\Gamma_L}
\newcommand{\GLin}{\Gamma_0}
\newcommand{\A}{\mathcal A}
\newcommand{\cP}{\mathcal P}
\newcommand{\cp}{c_{\mathrm{rat}}}
\newcommand{\cdl}{c_{\mathrm{par}}}
\newcommand{\aux}{\mathrm{aux}}
\newcommand{\fin}{\mathrm{fin}}
\newcommand{\bb}{\mathbf b}
\newcommand{\ds}{\delta_{\mathrm{seed}}}
\newcommand{\LL}{\mathcal L}
\newcommand{\SX}{\mathcal S}
\newcommand{\Kal}{\mathcal K}
\newcommand{\Tr}{\mathcal D}
\newcommand{\Ch}{\mathsf C}
\newcommand{\cmp}{\mathrm{cmp}}
\newcommand{\ar}{\mathrm{ar}}
\newcommand{\geo}{\mathrm{geom}}
\newcommand{\ns}{\mathrm{ns}}
\newcommand{\Lc}[1]{{}^{L}\!#1}

\newcommand{\tame}{\mathrm{tame}}
\newcommand{\E}{\mathsf E}
\newcommand{\op}{\mathrm{op}}
\newcommand{\cC}{\mathscr C}
\newcommand{\cF}{\mathcal F}
\newcommand{\W}{W_F}

\newcommand{\Src}{\mathscr R}
\newcommand{\Par}{\mathscr P}

\newcommand{\Et}{\mathscr E}
\newcommand{\newpart}[1]{\par\smallskip\noindent\emph{#1}\enspace}
\setlist{leftmargin=1.75em,topsep=4pt,itemsep=3pt,parsep=0pt}
\allowdisplaybreaks[1]
\begin{document}
\thispagestyle{plain}
\begin{center}
{\LARGE\bfseries The local Langlands correspondence\\[4pt]
for tamely ramified groups\par}
\medskip
{\normalsize
\renewcommand{\thefootnote}{\fnsymbol{footnote}}%
\hypersetup{linkcolor=black}%
Manish Mishra\footnote[1]{The author was partially supported by the SERB Core
Research Grant (CRG/2022/000415) and the ANRF MATRICS Grant
(ANRF/ARGM/2025/000365/MTR).}\par}
\smallskip
{\small 11 December 2026\par}
\end{center}
\begin{abstract}
Let \(G\) be any connected reductive group over a \(p\)-adic field \(F\).
When \(p\) is sufficiently large relative to the absolute root datum of
\(G\), we construct a local Langlands correspondence in Kaletha's
formulation for rigid inner forms. For each rigid inner twist defining
\(G\), this gives a bijection between the isomorphism classes of all
irreducible smooth complex representations of \(G(F)\) and the conjugacy
classes of relevant rigid enhanced Langlands parameters.
We also give a comparison normalization. After aligning the reciprocity
conventions and the rigid characters, it agrees with Solleveld and Xu
on non-singular depth-zero blocks and, in the exhaustion range, with a
compatible choice of Kaletha's parametrization of non-singular
supercuspidals using the twisted Yu construction.

Building on our construction of rigid enhanced cuspidal Langlands
parameters from Galois-side Yu data and our correspondence for tame
supercuspidal representations, we extend the latter correspondence to
entire Bernstein blocks by the method of Aubert, Baum, Plymen and Solleveld.
After reducing to depth zero, we identify the twisted extended quotient
that parametrizes each block with its counterpart on the Galois side.
\end{abstract}
\begingroup
\small
\makeatletter
\patchcmd{\l@section}{1.0em}{0.65em}{}{}
\makeatother
\tableofcontents
\endgroup
\clearpage

\section{Introduction}\label{sec:goal}

For a nonarchimedean local field $F$, local class field theory identifies the
smooth characters of $F^\times$ with the one-dimensional complex
representations of the Weil group $W_F$. The local Langlands correspondence (LLC)
asks for an analogue for a connected reductive group $G$. On one side are
the irreducible smooth complex representations of $G(F)$. On the other are
Langlands parameters, homomorphisms
\[
  \varphi:W_F\times\mathrm{SL}_2(\mathbb C)\longrightarrow
  {}^LG=\widehat G\rtimes W_F
\]
over $W_F$, satisfying the usual continuity, semisimplicity and algebraicity
conditions, taken up to $\widehat G$-conjugacy. Here $\widehat G$ is the
complex group with dual root datum. For $G=\mathrm{GL}_n$ this gives a
bijection with $n$-dimensional Frobenius-semisimple Weil--Deligne
representations. For a general $G$, several representations may have the
same parameter. Its fibre is an \emph{$L$-packet}. Already for
$\mathrm{SL}_2$, Labesse and Langlands related the occurrence of several
members to stable conjugacy \cite{TI-LL}.

This paper asks how to recover an \emph{individual} representation from the
Galois side, including a representation occurring as a subquotient of
parabolic induction. Two questions arise even before making the
construction. Which inner form carries the representation? And if several
members of the packet occur on that form, what distinguishes them?
For a tame supercuspidal representation the construction begins with
a cuspidal character of a finite group at a vertex of a Bruhat--Tits
building. To reach the other
members of a Bernstein block, we must also understand the symmetries of
parabolic induction. This second passage is the subject of the present paper.

\subsection*{Rigid inner forms and the statement}

Inner forms share an $L$-group. For example, $\mathrm{GL}_2(F)$ and
$D^\times$, for a quaternion division algebra $D/F$, have the same dual
group. Vogan's formulation keeps the inner twist as part of the
classification and uses representations of a component group to label
packet members \cite{TI-Vogan}. His pure inner twists require the inner
class to lift from $H^1(F,G^*_{\mathrm{ad}})$ to $H^1(F,G^*)$, where
$G^*$ is the quasi-split form. The quaternion example illustrates the
obstruction. Its class in $H^1(F,\mathrm{PGL}_2)$ is nontrivial,
whereas $H^1(F,\mathrm{GL}_2)=1$.

Kaletha's rigid inner twists give such a description for every inner form
\cite{TI-Rigid}. In a rigid inner twist $(G,\xi,z)$ the isomorphism
$\xi:G^*_{\overline F}\to G_{\overline F}$ specifies an inner twist.
The cocycle $z$ lifts its twisting action to $G^*$ on an extension of the
Galois group. On the kernel it takes values in a finite central
$F$-subgroup $Z\subset G^*$. Fixing $z$ records the lift, and rigid
duality translates it into a character $\chi_z$. To use this character,
form
\[
 p_Z:\widehat{G^*/Z}\longrightarrow\widehat G,\qquad
 S_\varphi^+=\pi_0\!\left(p_Z^{-1}C_{\widehat G}(\varphi)\right),
 \qquad
 C_G^Z=\pi_0\!\left(p_Z^{-1}(Z(\widehat G)^{W_F})\right).
\]
Thus one takes the centralizer of the parameter, lifts it to the dual
cover, and then takes components. We use a superscript $+$ on a subgroup
for its full inverse image under $p_Z$. A \emph{rigid enhancement} is an
irreducible representation $\rho^+$ of $S_\varphi^+$. It is relevant
to $(G,\xi,z)$ when every $c\in C_G^Z$ acts by $\chi_z(c)$ through the
natural map $C_G^Z\to S_\varphi^+$. This also makes sense when the map
has a kernel. Write $\Phi^{+,Z}(G^*;\chi_z)$ for the resulting conjugacy
classes of pairs $(\varphi,\rho^+)$. For a given $\varphi$, this
central-character test picks out the labels of the packet on $G(F)$.

To state the range, recall that every irreducible smooth representation
occurs as a subquotient of parabolic induction from a supercuspidal
representation $\tau$ of a Levi subgroup $M$. Supercuspidal means that
$\tau$ itself never occurs as a subquotient of induction from a proper
parabolic of $M$. The \emph{Bernstein block} of the original representation
is indexed by the pair $(M,\tau)$ up to conjugacy and unramified twist,
written $\mathfrak s=[M,\tau]_G$. The block has \emph{tame supercuspidal
support} if $\tau$ is in the essentially tame subcategory of Dat--Fintzen
\cite[\S2.8.3]{DF}. This includes supercuspidals obtained from tame Yu
data. The Galois-side test uses the wild inertia subgroup $P_F\subset W_F$.
The centralizer $C_{\widehat G}(\varphi|_{P_F})$ must be a Levi subgroup
of $\widehat G$. The wild restriction can be nontrivial. Depth zero is
the special case in which its dual-group coordinate is trivial. On the
representation side, depth zero means that the representation has a
nonzero vector fixed by the pro-unipotent radical of some parahoric.
On the dual side the analogous partition into \emph{inertial series}
groups enhanced parameters according to their quasi-cuspidal support,
up to conjugacy and unramified twist \cite{DS}.

Throughout, $F/\mathbb Q_p$ is finite with residue field $k=\mathbb F_q$,
and $G^*$ is pinned, quasi-split and splits over a tamely ramified
extension. We assume $p>5$, the residue-field bounds of
\cite[\S9.1]{Seed} for all the finite and unipotent groups used, and
that $p$ is prime to the orders of the centres of the auxiliary simply
connected semisimple groups. At arbitrary depth we also assume that $p$
is a torsion prime of neither $G$ nor $\widehat G$. These conditions
hold in sufficiently large residual characteristic for fixed root datum.

\begin{mainthm}[Rigid enhanced correspondence]\label{thm:A}
Under these hypotheses there exists a normalization giving a bijection
\begin{equation}\label{eq:main}
  \mathcal L_z:\operatorname{Irr}^{\mathrm{tame}}(G(F))
    \xrightarrow{\ \sim\ }\Phi^{+,Z}_{\mathrm{tame}}(G^*;\chi_z).
\end{equation}
\begin{enumerate}[label=\textup{(\roman*)}]
\item It extends a compatible choice of the tame supercuspidal correspondence
of \cite{Seed} and matches the Dat--Fintzen wild class with restriction
to $P_F$, up to conjugacy. It pairs Bernstein blocks $\mathfrak s$ in
its domain with rigid enhanced inertial series $\mathfrak s^\vee$ and
induces bijections
\[
 \mathcal L_{\mathfrak s}:\operatorname{Irr}(G(F))^{\mathfrak s}
      \xrightarrow{\ \sim\ }\Phi^{+,Z}(G^*;\chi_z)^{\mathfrak s^\vee}.
\]
\item The inducing orbits correspond algebraically, with their integral
character lattices and the affine actions of their full inertial Weyl
groups. After reduction to depth zero the correspondence matches
the simple labels obtained by setting the Hecke parameters to one
with the individual summands of unnormalized generalized Springer
induction. At depth zero it matches tempered representations
with bounded parameters.
\item In the \emph{exhaustion range}, where in addition $p\nmid |W_{\mathrm{abs}}(G)|$,
the bijection is defined on all of $\operatorname{Irr}(G(F))$ and
has image $\Phi^{+,Z}(G^*;\chi_z)$.
\end{enumerate}
\end{mainthm}

\paragraph{Comparison with existing correspondences.}
Our construction uses arithmetic reciprocity. We express the correspondences
of Kaletha and of Solleveld--Xu in geometric reciprocity. For a torus, the
two conventions attach inverse cocycle classes to the same character.
To extend this change of convention to rigid enhanced parameters, let
$\Ch_G$ be the Chevalley involution of $\widehat G$ that inverts the pinned
torus, extended to \({}^LG\) by the identity on $W_F$. Its lift to the dual
cover induces an isomorphism
$\Ch_G^+:S_\varphi^+\to S_{\Ch_G\circ\varphi}^+$. We use the involution
\[
  \Tr_G[\varphi,\rho^+]
    =\bigl[\Ch_G\circ\varphi,\,
            (\rho^+)^\vee\circ(\Ch_G^+)^{-1}\bigr].
\]
The second entry transports the dual representation to the new component
group. On the covered fixed centre, $\Ch_G^+$ acts by inversion and
duality inverts the scalar a second time, preserving the rigid character
$\chi_z$.

This is the operation on enhanced parameters in Kaletha's conjectural
contragredient formula \cite[(2), or (1.2) in the preprint]{KalContra}, written here in the rigid
setting. For a Whittaker datum $\mathfrak w=(B,\psi)$, put
$\mathfrak w^{-1}=(B,\psi^{-1})$. In the direction from tempered
representations to enhanced parameters, the formula reads
\[
  \operatorname{LLC}_{\mathfrak w^{-1}}(\pi^\vee)
    =\Tr_G\bigl(\operatorname{LLC}_{\mathfrak w}(\pi)\bigr).
\]
Both sides use the same reciprocity convention. The inverse Whittaker
datum occurs because the dual of a $\psi$-generic representation is
$\psi^{-1}$-generic.

In our comparison we keep $\pi$ fixed. Write $\SX_G$ for the
correspondence of Solleveld--Xu \cite{SX} and $\Kal_G$ for Kaletha's
correspondence for $F$-non-singular supercuspidals
\cite[Def.~3.4.1 and \S4]{Kal}, with the twisted Yu construction
and $\chi''$-data of \cite{TI-FKS}. In both cases we express the
geometric output in the rigid sector $\chi_z$. If the rigid pairing
is held fixed, the enhancement is already in this sector. If the
pairing is reversed along with reciprocity, the original enhancement
has character $\chi_z^{-1}$. We then first apply
$I_G[\varphi,\rho^+]=[\varphi,(\rho^+)^\vee]$. The two dualizations
in $\Tr_G I_G$ cancel, leaving transport by $\Ch_G$ on the original
enhanced class. We use the same convention for all Levi subgroups
and all groups occurring in reduction.

Appendix~\ref{sec:ns} chooses the lower maps and reductions
in \eqref{eq:square} to give a comparison bijection $\LL_z^{\cmp}$
with the domain and target of \eqref{eq:main}. In arithmetic coordinates,
\begin{equation*}\tag{G.0}\label{eq:ns-comparison}
  \LL_z^{\cmp}(\pi)=
  \begin{cases}
    \Tr_G\SX_G(\pi) & \text{on non-singular depth-zero blocks},\\
    \Tr_G\Kal_G(\pi)& \text{on non-singular supercuspidals if }
                         p\nmid |W_{\rm abs}(G)|.
  \end{cases}
\end{equation*}
Since $\Tr_G^2=1$, the geometric normalization
$\LL_z^{\geo}=\Tr_G\circ\LL_z^{\cmp}$ agrees with $\SX_G$ and $\Kal_G$
on the respective loci in the sector $\chi_z$. The two formulas
agree on depth-zero non-singular supercuspidals by
\cite[Prop.~10.7]{SX}. Proposition~\ref{prop:packet-comparison}
chooses the packet labels for $\Kal_G$ using the freedom in
\cite[\S\S4.4--4.5]{Kal}. Agreement with a separately prescribed
Whittaker labelling would require a further comparison.

The map $\LL_z$ of Theorem~\ref{thm:A}\textup{(i)} extends the chosen
supercuspidal correspondence of \cite{Seed}. With common reductions
and rational references, Proposition~\ref{prop:fixed-normalization}
reduces agreement of $\LL_z$ and $\LL_z^{\cmp}$ on non-singular
supercuspidals in the exhaustion range to the depth-zero test
\eqref{eq:seed-test} on each elliptic summand.

\subsection*{Why the supercuspidal construction starts at depth zero}

A supercuspidal representation supplies the inducing datum from which a
Bernstein block is built. Yu in turn constructs a tame supercuspidal
starting with a supercuspidal of depth zero \cite{TI-Yu}. His input uses
a chain of tame twisted Levi subgroups
$G^0\subsetneq G^1\subsetneq\cdots\subsetneq G^d=G$, a depth-zero
supercuspidal on $G^0(F)$, and characters at increasing positive depths.
A twisted Levi becomes an ordinary Levi after scalar extension. At each
proper step a generic character defines a Heisenberg representation of
a finite quotient of filtration subgroups. Its Weil extension supplies
a factor of the inducing representation. Compact induction, with the
quadratic twist of Fintzen--Kaletha--Spice in the version used here,
produces the representation of $G(F)$ \cite{TI-FKS}. With the tower
fixed, the positive-depth steps are thus governed by its characters.

On the Galois side the starting datum is a cuspidal enhanced parameter. Discreteness of
$\varphi$ means that its image lies in no proper $L$-Levi. An enhancement
contains further information. The Deligne $\mathrm{SL}_2$ gives a
unipotent element in the centralizer of the Weil part, and the
enhancement gives an equivariant local system on its orbit, using the
appropriate cover. Aubert--Moussaoui--Solleveld call the enhanced
parameter \emph{cuspidal} when the parameter is discrete and this local
system is cuspidal in generalized Springer theory. This geometric
cuspidality excludes the local systems obtained by Springer induction
from a proper Levi. Dillery--Schwein give the rigid version and the
corresponding quasi-cuspidal support for general enhancements
\cite{TI-AMS,DS}. In particular a supercuspidal can have a parameter
with nontrivial Deligne $\mathrm{SL}_2$.

In \emph{Construction and exhaustion of enhanced supercuspidal Langlands
parameters from Galois-side Yu data}, the author constructs the
corresponding tower of parameters \cite{TI-GYu}. The positive-depth
characters enter by torus duality and successive $L$-embeddings. The
construction starts with a rigid cuspidal enhanced parameter of depth
zero on $G^0$ and carries its enhancement through the tower. Matching
the two starting objects therefore allows the same positive-depth
character data to be used on both sides. The supercuspidal paper
\cite{Seed} also compares different presentations by fixing the wild
inertia class and matching the rigid inner forms that occur in its
reduction. Together these steps reduce the supercuspidal problem to
constructing mutually inverse maps
\[
 \operatorname{Irr}_{0,\mathrm{cusp}}(G(F))
   \ \longleftrightarrow\ \Phi^{+,Z}_{0,\mathrm{cusp}}(G^*;\chi_z)
\]
for the groups and inner forms that occur as starting groups.

\subsection*{The two pieces of a depth-zero parameter}

At depth zero, tame inertia can still have a nontrivial semisimple
image. It accounts for one piece of the parameter. A second piece
appears when we pass to its centralizer.
Feng--Opdam--Solleveld constructed an LLC for unipotent supercuspidals
of groups splitting over an unramified extension. Their parameters
have trivial inertial coordinate and a cuspidal enhancement
\cite{TI-FOS}. On the representation side, a unipotent supercuspidal
contains the inflation of a unipotent cuspidal character of a finite
reductive quotient of a parahoric. Fujii refined the essentially
unipotent correspondence for rigid inner twists and treated disconnected
groups with the splitting-preserving component actions needed here
\cite{Fuj}. In a separate work he combined the unipotent correspondence
with finite Jordan decomposition for simple adjoint groups splitting over
an unramified extension. He constructed a surjection from depth-zero
cuspidal enhanced parameters to depth-zero supercuspidals. His
bijectivity results include the adjoint groups of types $A_n$, $G_2$,
$F_4$ and $E_8$ in his setting \cite[Thm.~1.1]{TI-FujJD}.

The first piece is a parameter for a diagonalizable group. On a
supporting torus $S$ it is expressed by a torus parameter
$\varphi_S:W_F\to{}^LS$, or equivalently by a depth-zero character
$\theta$ of $S(F)$. Its restriction to parahoric units gives a
character of the residual torus. Finite-torus duality turns that
character into the semisimple label $s$ of a Lusztig series. The
full torus character also records values away from the units, which
will matter on the vertex stabilizer.

For the second piece put
$\widehat H_\varphi=C_{\widehat G}(\varphi(I_F))^\circ$, where $I_F$
is inertia. Frobenius preserves this connected reductive group, and
its outer action defines an unramified quasi-split group $H_\varphi^*$
with dual $\widehat H_\varphi$. With a choice of Frobenius lift the
ordinary parameter factors as
\[
       \varphi=\xi_\varphi\circ\lambda_\varphi,
       \qquad \xi_\varphi:{}^LH_\varphi^*\longrightarrow{}^LG^* .
\]
The parameter $\lambda_\varphi$ has trivial inertial coordinate and
retains the Deligne $\mathrm{SL}_2$ of $\varphi$. A constituent
extracted from $\rho^+$ selects a rigid inner form of $H_\varphi^*$
and supplies a cuspidal enhancement for this unipotent parameter.
The two building blocks come with a common embedding and a common
action of their symmetries. For instance, changing the Frobenius lift
by a central element can twist $\lambda_\varphi$ and change
$\xi_\varphi$ inversely, preserving their composite.

\subsection*{Jordan decomposition at a vertex}

Let $x$ be a point of the enlarged Bruhat--Tits building whose image
$[x]$ in the reduced building is a vertex. Write
\[
 P_x=G(F)_{x,0},\qquad P_x^+=G(F)_{x,0+},\qquad
 N_x=P_x/P_x^+=\mathbf G_x(k).
\]
The parahoric $P_x$ has pro-unipotent radical $P_x^+$ and connected
reductive quotient $\mathbf G_x$. A depth-zero supercuspidal contains,
at a suitable vertex, the inflation of a cuspidal character of $N_x$.
Recovering this character is a problem in the representation theory
of a finite group.

Suppose first that the compact fixer satisfies $G(F)_x=P_x$ and that
$Z(\mathbf G_x)$ is connected. Write $\mathbf G_x^\vee$ for the finite
dual reductive group with its dual Frobenius. For a rational semisimple
element $s$ its centralizer $\mathbf C_s=C_{\mathbf G_x^\vee}(s)$ is
connected. For the rational Lusztig series indexed by $s$, finite
Jordan decomposition gives
\[
    J_{x,s}:\mathcal E(N_x,s)
        \xrightarrow{\ \sim\ }\operatorname{Uch}(\mathbf C_s(k)).
\]
We use the version compatible with Harish--Chandra induction in the
author's work with Arote \cite{TI-AM}. In connected centre this is the
classical correspondence characterized by Digne--Michel \cite{TI-DM}.
Compatibility with induction gives a test for cuspidality in the series.
In particular, a cuspidal unipotent label gives a cuspidal character of
$N_x$ when $\mathbf C_s$ is contained in no Levi of a proper
$k$-parabolic of $\mathbf G_x^\vee$.

One can now follow a parameter to its representation. The rigid
unipotent correspondence gives an auxiliary unipotent supercuspidal.
Choose an elliptic torus supporting its finite unipotent type.
Realizing that torus in $G$ identifies the ambient vertex $x$.
On its residual torus the character from $\varphi_S$ specifies $s$.
The comparison of residual root data with Frobenius carries the
auxiliary unipotent label to a cuspidal unipotent character $u$ of
$\mathbf C_s(k)$. The finite type we seek is
\[
                        \sigma=J_{x,s}^{-1}(u).
\]
Thus $s$ selects the series and $u$ selects the character inside it.
Inflate $\sigma$ to $P_x$. If $G(F)_{[x]}=P_x$, compact induction
from $P_x$ gives the desired supercuspidal. In general elements of
$G(F)_{[x]}$ may translate $x$ in the split central directions, even
when $G(F)_x=P_x$. One then uses the full inducing representation
on $G(F)_{[x]}$ with the prescribed toral and central values.

For example, take $G=\mathrm{PGL}_2$ split and let $x$ be the vertex
of the standard lattice. Its stabilizer is $\mathrm{PGL}_2(\mathcal O_F)$
and $N_x=\mathrm{PGL}_2(k)$. Choose a complex root of unity $a$ with $a^{q+1}=1$ and
$a\ne\pm1$. For a generator $\tau_I$ of tame inertia and an arithmetic
Frobenius $\mathrm{Fr}$, take the dual-group coordinates
\[
 \varphi(\tau_I)=
 \begin{pmatrix}a&0\\0&a^{-1}\end{pmatrix},
 \qquad
 \varphi(\mathrm{Fr})=
 \begin{pmatrix}0&-1\\1&0\end{pmatrix}
 \qquad\text{in }\widehat G=\mathrm{SL}_2(\mathbb C),
\]
with trivial wild and Deligne parts. These matrices satisfy the Weil
relation because $a^q=a^{-1}$. Their common centralizer is
$\{\pm1\}$, and the relevance character for the split form selects its
trivial representation. Finite-torus duality gives the regular
semisimple class $s$ in the nonsplit torus of the finite dual
$\mathrm{SL}_2(k)$ corresponding to $a$. Its centralizer is that
torus, whose only unipotent character is $1$. Thus $J_{x,s}^{-1}(1)$
is the cuspidal character of $\mathrm{PGL}_2(k)$ of degree $q-1$ in
this series. The representation on the split group is
\[
 \operatorname{c\!-\!Ind}_{\mathrm{PGL}_2(\mathcal O_F)}^{\mathrm{PGL}_2(F)}
           \operatorname{infl}\bigl(J_{x,s}^{-1}(1)\bigr).
\]
In higher rank $\mathbf C_s$ can have a derived group with several
cuspidal unipotent characters. The unipotent enhancement then
distinguishes the possible values of $u$ in the same series.

\subsection*{Disconnected quotients and the auxiliary datum}

Dropping the two simplifying hypotheses introduces two distinct issues.
A disconnected centre of $\mathbf G_x$ allows $\mathbf C_s$ itself
to be disconnected. The pinned Jordan decomposition of Arote and the
author treats arbitrary centre for a connected finite reductive group
\cite{TI-AM}. Independently, the compact fixer of the point $x$ can
give a larger finite group
\[
  1\longrightarrow N_x\longrightarrow
  E_x=G(F)_x/P_x^+\longrightarrow\Omega_x\longrightarrow1 .
\]
These are the finite Bruhat--Tits quotients. Their components come
from length-zero symmetries fixing the point. Disconnectedness here
refers to the reductive quotient with identity component $\mathbf G_x$.
Its rational points $E_x$ contain $N_x$ as a normal subgroup. The
larger fixer $G(F)_{[x]}$ used for compact induction can still have
additional translation degrees.

An irreducible representation of $E_x$ restricts to a sum over an
$\Omega_x$-orbit of irreducibles of $N_x$. Even knowing the orbit and
the multiplicities may leave several possibilities. If an invariant
$\sigma$ extends across a quotient of order two, its two extensions
differ by a sign on the other component. Both restrict to exactly
$\sigma$. In general the intertwiners of a constituent compose up to
scalars, and Clifford theory describes the missing choice by a
projective representation of its stabilizer in $\Omega_x$. Kaletha
encountered this phenomenon in passing from non-singular
Deligne--Lusztig constituents to representations of a full stabilizer
\cite{Kal}. The author's enhanced Jordan decomposition for Bruhat--Tits
quotients attaches to the connected unipotent label the component
action and its projective multiplicity representation. Its inverse
recovers the full finite coefficient of the type \cite{JD}.

The given enhancement is a
representation of $S_\varphi^+$, whereas the unipotent correspondence
uses a group attached to $H_\varphi^*$. In the original covered
component group let $A_{\mathrm{amb}}$ denote the normal subgroup
coming from the connected inertial centralizer, with the prescribed
rigid centre retained. Choose an irreducible constituent $\nu$ of the
restriction of $\rho^+$ to this subgroup. Its central character
determines the auxiliary rigid form, and it supplies the unipotent
enhancement in the corresponding central character sector. Alongside
$\nu$ one must keep
\[
          E_\nu=\operatorname{Hom}_{A_{\mathrm{amb}}}(\nu,\rho^+)
\]
with the projective action of the stabilizer of $\nu$. The dimension
of $E_\nu$ is its multiplicity. The operators on $E_\nu$ remember,
for instance, the sign in the order-two example. On the $\nu$-isotypic
space the constituent and the multiplicity space enter together as
$\nu\otimes E_\nu$. Induction from its stabilizer recovers the full
enhancement.

The technical comparison in \cite{Seed} follows those operators through
the auxiliary unipotent correspondence and back to the ambient vertex.
It identifies their products with the products required by enhanced
Jordan decomposition, including products involving a translation and a
finite component. A simultaneous rescaling respects the values already
prescribed by the torus character and is compatible with a change of
supporting torus. One can then apply inverse enhanced Jordan
decomposition, recover the representation of $G(F)_{[x]}$, and compactly
induce. Running the steps backwards recovers $\rho^+$, including the
action on $E_\nu$.

\subsection*{Global normalization}

Here \emph{global} refers to making choices throughout the construction
over the fixed local field. To compare two systems of intertwiners one
chooses generators for their one-dimensional intertwining spaces. If
their products have factors $\alpha(g,h)$ and $\beta(g,h)$, a
rescaling $b$ must satisfy
\[
       \frac{\alpha(g,h)}{\beta(g,h)}
                =\frac{b(g)b(h)}{b(gh)}.
\]
A solution must take prescribed values on central and toral elements.
It must also give the same comparison when one changes a representative
of a conjugacy orbit. A global normalization fixes the references and
such compatible comparisons on whole orbits of the connected data,
before choosing the simple multiplicity representations above them.

The supercuspidal paper \cite{Seed} proves existence by comparing the
products, imposing the toral values, and extending the resulting
rescaling on each orbit. For each such system the finite, unipotent and Yu constructions
give mutually inverse supercuspidal maps. There can be several
normalizations. Two rescalings with the same coboundary differ by
a character, and some characters survive the toral prescriptions.
The finite Jordan decomposition of \cite{TI-AM} uses a rational pinning. The
author expects that singling out a correspondence from the pinning
alone will require studying the stability and endoscopic character
identities of its packets. A stable packet sum can be insensitive to permutations
of its members.

\subsection*{From a supercuspidal on a Levi to all representations in its block}

Fix $\mathfrak s=[M,\tau]_G$, and let $t=(\varphi_\tau,\rho_\tau^+)$
be the enhanced parameter assigned to $\tau$. As the inducing
representation varies by unramified twists, the representations in the
block can be described in terms of a family of finite groups and their
projective representations. The author's \emph{Comparing $p$-adic
representations and Langlands parameters by reduction to depth zero}
relates this description to generalized Springer theory on the parameter
side \cite{DR}. To extend a correspondence of inducing data to the
individual irreducibles, we compare the character lattices, the affine
actions of the inertial Weyl groups, and the multipliers of the point
stabilizers.

We first choose a supercuspidal normalization equivariant under the ambient
normalizer. A construction for $M$
viewed in isolation need only respect equivalence in $M(F)$. In an
ambient group $J$ an element of $N_J(M)(F)$ can carry $\tau$ to one
of its unramified twists. The two ways of computing the image of that
twist must agree, including on the enhancement. At depth zero we
construct a central-character preserving choice $\ell_M$ such that
\[
  \ell_M(x\otimes{}^a\!\tau)=z_x\,{}^{a^\vee}\!\ell_M(\tau)
  \quad
  \bigl(x\in X_{\mathrm{nr}}(M),\
        a\in N_J(M)(F)/M(F)\bigr).
\]
Here $X_{\mathrm{nr}}(M)$ is the complex torus of ordinary unramified
characters, $z_x$ its dual central twist, and $a^\vee$ is the
corresponding dual normalizer class. For $M=J$ we choose the
twist-equivariant supercuspidal correspondence within the construction
of \cite{Seed}. For proper Levis we make the choices in the presence of
their ambient normalizers, including in each group $J$ that occurs in
reduction. The
construction chooses the cuspidal and ambient comparisons together.

\paragraph{The character lattice.}
The inducing orbit $\mathcal T_{\mathfrak s}=\{x\otimes\tau\}$
is a torsor under the torus $T_{\mathfrak s}=X_{\mathrm{nr}}(M)/S_\tau$,
where $S_\tau=\{x:x\otimes\tau\simeq\tau\}$ is the finite group of
self-twists. The integral lattice entering the block is
\[
 X^{\mathfrak s}=X^*(T_{\mathfrak s})
   =\{\lambda\in X^*(X_{\mathrm{nr}}(M)):\lambda|_{S_\tau}=1\}.
\]
On the dual side one twists $t$ by the connected unramified torus of
the dual Levi. A self-twist there must preserve the enhanced pair.
Equivariance and injectivity of $\ell_M$ identify the self-twists on
the two sides. This identifies $X^{\mathfrak s}$ with
$X^{\mathfrak s^\vee}$ integrally and gives an algebraic isomorphism
$F_0:\mathcal T_{\mathfrak s}\to\mathcal T_{\mathfrak s^\vee}$,
$x\otimes\tau\mapsto z_xt$.

\paragraph{The inertial Weyl group and its affine action.}
An element $a$ of the relative normalizer belongs to $W^{\mathfrak s}$
precisely when \( {}^a\tau\simeq x_a\otimes\tau \) for some $x_a$.
The same equation holds for $t$ and $z_{x_a}$. This identifies
$W^{\mathfrak s}$ with $W^{\mathfrak s^\vee}$, including any kernel
of its action on the orbit. Equally important, the class
$c_a=x_aS_\tau$ is determined by this equation. Taking $\tau$ for
the origin, $a$ acts on $T_{\mathfrak s}$ by
$y\mapsto c_a\,a(y)$. Comparing the equations for the pairs
$(x_a,a)$ identifies the affine actions and hence the actual
stabilizers $K_v$ of corresponding points $v$ and $F_0(v)$.

\paragraph{The multiplier at a point.}
Fix such a point $v$. A symmetry in $K_v$ fixes the isomorphism class
of the inducing representation. Choosing operators to implement the
symmetries gives a projective action. After accounting for the products
of lifts in the Levi, composition introduces scalars
$\mu_v(a,b)$. Rescaling the operators changes $\mu_v$ by a
coboundary. The same construction for the \emph{full} enhancement
gives a class on the dual stabilizer. Using the implementing-operator
convention on both sides, the comparison is
\[
          [\mu_v^{\mathrm{rat}}]=[\mu_{F_0(v)}^{\mathrm{par}}]
                        \quad\hbox{in } H^2(K_v,\mathbb C^\times),
\]
where the dual class is pulled back by the stabilizer identification.
This is Theorem~\ref{thm:main}. To prove it we compare operators on the
group of all transporters returning a connected cuspidal datum to its
orbit. A single scalar cochain there compares the two multiplication laws,
including products with ambient normalizer elements. It is chosen
before passing to either full inducing object. The possible discrepancy
on each $K_v$ is the restriction of one class on the stabilizer of the
connected datum. The cochain makes that class trivial there, so equality
holds even at those points where the stabilizer grows.

A point in the ordinary orbit quotient can now be lifted to an
individual representation. Over the orbit of
$v$, the representation-side parametrization uses simple modules of a twisted
stabilizer algebra after the reflection parameters in the Hecke
algebra have been set to one. On the dual side simple summands of
generalized Springer induction are distinguished by the corresponding
multiplicity modules. Keeping a point of the torus together with one
of these simple labels, and dividing by the Weyl action on both, is
the \emph{twisted extended quotient}. At a point with trivial
stabilizer there is just one label. At a point with stabilizer of
order two there are two, even though both lie over the same point of
the ordinary quotient. The multiplier comparison identifies the
graded algebras after rescaling generators. The Hecke corner is an
opposite algebra and the Springer multiplicity module has a right
action. With these conventions a simple label on the first side
selects a unique Springer summand on the second. Its orbit and local
system recover the Deligne part and the full enhancement. Transporting
the choice over the Weyl orbit gives the required depth-zero block
bijection $\ell^0_{\mathfrak s}$.

\subsection*{The commutative square}

There are two appearances of depth zero in this proof. Yu's construction
reduces the \emph{supercuspidal input} to a depth-zero supercuspidal.
For a whole Bernstein block, wild inertia reduces the \emph{entire block}
to one at depth zero. The latter can contain non-supercuspidal
representations. This is why the preceding comparison of simple
labels is necessary.

Fix a representative $\omega$ of a wild restriction with Levi centralizer
$\widehat H=C_{\widehat G}(\omega)$. The Weil action supplied by a
section over $\omega$ determines a quasi-split lower group $H_\omega^*$.
Choose a rigid class $\eta$ on this group mapping to $[z]$ for the marked
embedding, and put $H=H_{\omega,\eta}$. On the representation side the
Dat--Fintzen equivalence $\mathsf E_{\omega,\eta}$ carries the depth-zero
category of $H(F)$ to the corresponding summand for $G(F)$ \cite{DF}.
On the Galois side $J_{\omega,*}$ restores the fixed wild part. More
explicitly, if the upper parameter has Weil part $\varphi(w)$ and
$\sigma_\omega(w)$ is the chosen section, then the Weil coordinate
downstairs is $\varphi(w)\sigma_\omega(w)^{-1}\in\widehat H$. The
Deligne homomorphism is retained. The covered centralizers identify,
so the same enhancement descends, and its character on the lower
covered centre specifies $\eta$.

Write $\mathscr R_{\mathfrak s}$ for the irreducibles in the upper
block and $\mathscr P_{\mathfrak s^\vee}$ for its rigid enhanced
series. The analogous lower blocks have indices $\mathfrak s_0$ and
$\mathfrak s_0^\vee$. In this notation the two routes from an upper
representation to a lower parameter agree. Displaying the groups on
which all four sets depend gives the square below. The band on the
lower row is the one inherited under the marked embedding.
\begin{equation}\label{eq:square}
\begin{CD}
 \operatorname{Irr}(G(F))^{\mathfrak s} @>{\mathcal L_{\mathfrak s}}>>
              \Phi^{+,Z}(G^*;\chi_z)^{\mathfrak s^\vee}\\
 @V{\mathsf E_{\omega,\eta}^{-1}}VV @VV{J_{\omega,*}^{-1}}V\\
 \operatorname{Irr}_0(H(F))^{\mathfrak s_0} @>>{\ell^0_{\mathfrak s_0}}>
              \Phi^{+,Z}_0(H_\omega^*;\chi_\eta)^{\mathfrak s_0^\vee}.
\end{CD}
\end{equation}
In particular, to find the parameter of $\pi$ one reduces $\pi$ on
the left, uses the depth-zero correspondence across the bottom, and
restores wild inertia on the right. This gives the formula
\[
  \mathcal L_{\mathfrak s}
    =J_{\omega,*}\circ\ell^0_{\mathfrak s_0}\circ
                             \mathsf E_{\omega,\eta}^{-1}.
\]
The content of commutativity lies in the common marking of the blocks
and in the construction of the bottom arrow with the prescribed
cuspidal restriction. Once these have been established, the formula
determines the top arrow. The lower group need not be elliptic in
$G$, so one uses its whole depth-zero dual. For trivial $\omega$ the
two vertical reductions may be taken to be the identity.

\subsection*{Compatibility and scope}

For a fixed ordinary parameter $\varphi$, the members
on $G(F)$ are indexed by exactly those irreducibles of $S_\varphi^+$
on which $C_G^Z$ acts by $\chi_z$. For a fixed inertial series,
the extra labels above a point of the inducing orbit quotient are
the simple modules for its twisted stabilizer algebra. The first description
indexes the members of a packet. The second indexes the representations over a
point of the inducing orbit quotient. For Theorem~\ref{thm:A}
the projections to this quotient are the parameter-one Hecke
projection and the unnormalized Springer projection transported
through \eqref{eq:square}. Equality of the original normalized
support maps is a further problem.

In the non-singular depth-zero
supercuspidal case the connected inertial centralizer is toral in the
central resolution used for the comparison. The unipotent label there
is trivial, while a Deligne--Lusztig representation can still have
several constituents. Kaletha's geometric intertwiners distinguish
the individual constituents \cite{Kal}. Solleveld--Xu extend the
correspondence to every irreducible in a block with such depth-zero
support \cite{SX}. The trivial Deligne $\mathrm{SL}_2$ condition here
is on the inducing cuspidal parameter. A constituent of the block
can have nontrivial Deligne image.

For $\LL_z^{\cmp}$, Appendix~\ref{sec:ns} constructs the projection
on a non-singular depth-zero block directly from the Langlands datum.
If $\pi$ is the Langlands quotient for $x\otimes\sigma$, with
$\sigma$ tempered of cuspidal support $[M,y\tau]$, $\tau$ unitary
and $x,y$ positive real unramified characters, the projected point
is $[M,x_M\tau]$, where $x_M=x|_{M(F)}$. In particular the positive
factor $y$ in the support of $\sigma$ drops out.
Proposition~\ref{prop:sx} identifies the image of this point with
unnormalized Springer support and matches the simple labels over each
point orbit. The duality in \eqref{eq:dual-label} acts on a Springer
multiplicity space, and \eqref{eq:inverse-multiplier} describes the
change of the parameter multiplier. This comparison requires no graded
isomorphism between the rational and Springer algebras.

\subsection*{Historical perspective}

There have long been different ways to approach the local correspondence.
The proof for general linear groups over local fields of positive
characteristic by
Laumon--Rapoport--Stuhler and the proofs over $p$-adic fields by
Harris--Taylor and Henniart relate representations to arithmetic by
global methods \cite{TI-LRS,TI-HT,TI-Hen}. For groups with
nontrivial packets, the endoscopic classification of Arthur for
symplectic and special orthogonal groups and that of Mok for
quasi-split unitary groups use character identities across groups to
determine the tempered correspondence \cite{TI-Arthur,TI-Mok}. In
another direction, Fargues--Scholze use the geometry of bundles on
the Fargues--Fontaine curve to attach a semisimple Weil parameter to
a smooth irreducible representation \cite{TI-FS}.

The line of work closest to the present construction begins with two
ways of making a representation accessible. The building of
Bruhat--Tits and the filtrations of Moy--Prasad associate finite
reductive groups to vertices. The work of Moy--Prasad and Morris
describes depth-zero supercuspidals in terms of types on vertex
stabilizers \cite{TI-BT,TI-MP,TI-Morris}. Deligne--Lusztig theory and
Lusztig's Jordan decomposition organize the characters of those finite
groups by tori, semisimple classes and unipotent representations
\cite{TI-DL,TI-Lus}. DeBacker--Reeder used these ingredients to
construct regular depth-zero packets and prove stability in their
setting \cite{TI-DR}. Yu's construction and Fintzen's exhaustion
theorem give the passage to positive depth in the tame range
\cite{TI-Yu,TI-Fintzen}. Kaletha's regular and non-singular packets
make it possible to follow an elliptic torus and its character
through that passage \cite{TI-Reg,Kal}. The unipotent and finite
Jordan correspondences discussed above enter when the connected
centralizer of inertia has a nontrivial derived group.

For representations obtained by parabolic induction there is a
parallel history. Bernstein's decomposition organizes the category
by supercuspidal support. The Deligne--Langlands classification of
affine Hecke modules by Kazhdan--Lusztig and Lusztig's classification
of unipotent representations exhibited the part played by Hecke
algebras and unipotent orbits \cite{TI-KL,TI-LusPadic}.
Aubert--Baum--Plymen--Solleveld proposed describing the smooth dual
using extended quotients of the Bernstein tori \cite{TI-ABPS}.
Generalized Springer theory supplies such descriptions for enhanced
parameters \cite{TI-AMS,DS}. For tame types, the Hecke algebra
comparisons of Adler--Fintzen--Mishra--Ohara and the parameter
calculations of Ohara make reduction to depth zero effective on the
representation side \cite{AFMOS,AFMO,Ohara}. Dat--Fintzen's
equivalences organize this reduction by wild inertia \cite{DF}.
The present paper uses both descriptions to compare the projective
stabilizer labels. This account follows the route taken by the proof,
and the author apologizes to the many contributors whose work on the
local correspondence could not be discussed here.

\subsection*{Organization of the paper}

Sections~\ref{sec:norm} and~\ref{sec:orbits}
construct the ambient-equivariant cuspidal normalization and identify
the unramified orbits, their lattices and their affine normalizer
actions. Section~\ref{sec:endpoints} identifies the two
algebras at a point and states the equality of their intertwining
classes. Sections~\ref{sec:class}--\ref{sec:actual}
prove that equality for the full inducing objects.
Section~\ref{sec:depthzero} passes to individual Springer
summands and constructs the bottom arrow of \eqref{eq:square}.
Sections~\ref{sec:wild} and~\ref{sec:global}
identify the marked blocks under wild reduction, establish the range
on both sides, and prove Theorem~\ref{thm:A}.

Appendices~\ref{sec:resolution}--\ref{sec:assembly}
supply the common transporter group and the sign, torus, finite and
auxiliary calculations that construct the comparison cochain.
Appendix~\ref{sec:ns} constructs the comparison normalization on
non-singular blocks and supercuspidals and gives the criterion
for agreement with a fixed supercuspidal correspondence.
Appendix~\ref{sec:grid} gives a finite test covering every
stabilizer that occurs, including the jumps.

\clearpage
\section{Cuspidal data and their normalizers}\label{sec:norm}

\subsection{The effective torus and the inducing orbit}
For \(\fs=[M,\tau]_G\), with \(\tau\) supercuspidal, write
\[
 U_M=X_{\nr}(M),\qquad
 S_\tau=\{x\in U_M:x\tau\simeq\tau\},\qquad
 T_{\fs}=U_M/S_\tau,\qquad \Tor_{\fs}=U_M\tau .
\]
Thus \(T_{\fs}\) acts simply transitively on the orbit
\(\Tor_{\fs}\). The orbit has no preferred origin. Its integral
character lattice is
\begin{equation}\label{eq:Xdef}
 X^{\fs}=X^*(T_{\fs})
   =\{\lambda\in X^*(U_M):\lambda|_{S_\tau}=1\}.
\end{equation}
For the Bernstein orbits we use ordinary unramified characters. On the parameter
side take the connected unramified torus
\[
 U_{M^\vee}=\big((Z(\wh M)^{I_F})_{\Fr}\big)^\circ .
\]
For a cuspidal rigid enhanced class \(t=(\varphi,\rho^+)\) in
the relevant \(L\)-Levi, form \(S_t,T_{\sdual},\Tor_{\sdual}\)
and \(X^{\sdual}\) in the same way, with
\(\sdual=[{}^LM^*,t]_{\rm inert}\). The equality \(z_x t\simeq t\)
requires an isomorphism of the enhanced objects. Both self-twist
groups are finite. For the rational side this follows already
by restriction to the split centre, whose valuation lattice has
full rank, and on the dual side see \cite[Lem.~4.5.7]{DS}.

\begin{theorem}[Normalization and orbit comparison]\label{thm:orbits}
For the rigid depth-zero problems and the matched tame reductions
specified below there are choices matching the inertial indices
and giving
\begin{equation}\label{eq:XW}
 \boxed{\quad
     X^{\fs}\ \simeq\ X^{\sdual},\qquad
     W^{\fs}\ \simeq\ W^{\sdual},\qquad
     \Tor_{\fs}\ \simeq\ \Tor_{\sdual}.
 \quad}
\end{equation}
The first is an isomorphism of integral lattices with Weyl action.
The last is algebraic and equivariant for the full affine actions.
In particular it identifies the stabilizers of all points.
\begin{enumerate}[label=\textup{(\roman*)}]
\item At depth zero let \(J\) be the ambient group, including any
lower group in wild reduction. Choose \(M\) in each rational
conjugacy class of parabolic Levis. There is a central-character
preserving bijection
\[
 \ell_M:\Irr_{0,\cusp}(M(F))
      \longrightarrow \Phi^{+,Z}_{0,\cusp}(M^*;\chi_{z_M})
\]
such that, for \(A=N_J(M)(F)/M(F)\),
\begin{equation}\label{eq:cov}
      \ell_M(x\,{}^a\tau)= z_x\,{}^{a^\vee}\ell_M(\tau)
      \qquad (x\in U_M,\ a\in A).
\end{equation}
Here the unramified tori and relative normalizers have their
specified common identifications. The two lattices and inertial
subgroups in \eqref{eq:XW} are then equal inside the common
lattice and group.
\item At arbitrary depth use the respective vertical maps of
\cite[\S\S7, 10--12]{DR} for a matched reduction. For the wild
normalization in Section~\ref{sec:wild} the reductions can be
chosen block by block within each fixed wild summand. The
result applies to its entire essentially tame range, and hence
to all blocks in the exhaustion range.
\end{enumerate}
\end{theorem}

Here \(W^{\fs}\) is the stabilizer of the entire orbit
\(\Tor_{\fs}\) in the relative normalizer. We keep its kernel
on the orbit if one is present. On the dual side the action
includes the transport of \(\rho^+\).

For the identification \(x\mapsto z_x\), put
\(D_M=Z(\wh M)^{I_F}\) and \(P_M=X^*(D_M)=\pi_1(M)_{I_F}\).
By the Kottwitz homomorphism \cite[\S7]{Kottwitz}, an ordinary
unramified character of \(M(F)\) is a character of
\(P_M^{\Fr}/(P_M^{\Fr})_{\mathrm{tors}}\), pulled back along the
Kottwitz map. On the dual side the character group of
\((D_M)_{\Fr}=D_M/(\Fr-1)D_M\) is \(P_M^{\Fr}\). Passing to its
identity component quotients this character group by its torsion.
Thus \(U_M\) and \(U_{M^\vee}\) have the same character lattice.
In our arithmetic reciprocity convention, \(z_x\) is trivial on
inertia and its value at arithmetic Frobenius represents the class
of \(x\) in \((D_M)_{\Fr}\). Changing the representative multiplies
the cocycle by a coboundary. The construction is equivariant for
the based normalizer action by functoriality of the Kottwitz map.

For \(M=J\) the relative normalizer is trivial. Here we use the
supercuspidal correspondence of \cite{Seed} with its
twist-equivariant normalization from Proposition~\ref{prop:twist}.
For a proper Levi we construct the normalization in the presence
of its full ambient normalizer. Theorem~\ref{thm:main} compares
intertwining classes for this choice of \(\ell_M\).
On the non-singular union, Proposition~\ref{prop:sx} gives a
second inducing map \(F_M=\Tr_M\SX_M\) satisfying \eqref{eq:cov}.

\subsection{The common action}\label{sec:parabolic-fibre}

Fix a standard parabolic and Levi pair \((P^*,M^*)\) in the
quasi-split reference \(J^*\), and represent the ambient rigid class
by \(z\) with band \(Z\subset Z(J^*)\). The fibre over \([z]\) of
\(H^1(u\to W,Z\to M^*)\to H^1(u\to W,Z\to J^*)\)
parametrizes the \(J(F)\)-conjugacy classes of rational pairs of this
type on \(J\). Indeed, the translate of \((P^*,M^*)\) by
\(g\in J^*(\overline F)\) descends to the twist precisely when
\[
             z_M(e)=g^{-1}z(e)\,\gamma(g)\in M^*(\overline F)
             \qquad(e\text{ above }\gamma).
\]
This is the descent equation because the simultaneous stabilizer of
the pair is \(M^*\). The restriction to \(u\) is still \(z|_u\)
by centrality of \(Z\). Right multiplication of \(g\) by an element
of \(M^*(\overline F)\) changes \(z_M\) by a Levi coboundary.
Two choices giving the same cocycle differ on the left by a rational
point of the twist. Conversely any rigid Levi class above \([z]\)
admits such a representative, by the definition of cohomology in
\(J^*\).

The fibre is therefore nonempty precisely when the parabolic type
occurs on \(J\), in which case it is a singleton. Indeed, rational
parabolics of the same type are \(J(F)\)-conjugate, and the rational
points of the unipotent radical of a parabolic act transitively on
its rational Levi factors \cite[\S\S3--4]{BorelTits}. Fix such a pair
with Levi \(M\). We obtain
\begin{equation}\label{eq:normalizer}
 A=N_J(M)(F)/M(F)\ \simeq\
       N_{\wh J}({}^LM^*)/\wh M .
\end{equation}
Write \(W_J\) and \(W_M\) for the absolute Weyl groups of the
standard pair. Each class in \(N_{W_J}(W_M)/W_M\) has a unique
representative preserving the Levi positive system, since \(W_M\)
acts simply transitively on its chambers. For a Galois-fixed class \(a\), this representative
and its pinned Tits lift \(n_a\) are Galois fixed. Conjugation by
\(n_a\) preserves the ambient cohomology class and hence its unique
Levi reduction. Thus there is \(m\in M^*(\overline F)\) such that
\(m n_a z_M(e)n_a^{-1}\gamma(m)^{-1}=z_M(e)\).
It follows that \(m n_a\) descends to the rational normalizer.
The map from \(N_J(M)(F)\) to the fixed classes is therefore
surjective, and its kernel is \(M(F)\). In the dual root datum a
class in \(N_{W_J}(W_M)/W_M\) lifts to the normalizer of the standard
\(L\)-Levi precisely when it is Weil fixed. Necessity follows from
the normalizer condition modulo \(\wh M\). For sufficiency, the pinned
lift of the positive-system representative commutes with the pinned
Weil action.

For an action \(a\) on the pinned Levi, take all \(g\) such that
\(g\,a(z_M(e))\gamma(g)^{-1}=z_M(e)\) for \(e\) above \(\gamma\).
This is the rigid transporter description. Two lifts differ
by \(M(F)\). On the dual side use the corresponding based
action and the whole inverse image of the centralizer in the
plus cover. Products of ambient Tits representatives can differ
from the representative of the product by a central Levi
element. Such central elements act trivially on isomorphism classes.

\subsection{Internal products and conjugation by the normalizer}

Write \(H_0\triangleleft\Gamma\), \(B=\Gamma/H_0\).
For a normalized scalar multiplier \(\alpha\) denote its
homogeneous units by \(e_j^\alpha\), with
\(e_j^\alpha e_k^\alpha=\alpha(j,k)e_{jk}^\alpha\).
The algebra on \(H_0\) inherits a conjugation action by \(\Gamma\).
Put \(i^j=jij^{-1}\) for \(i\in H_0\). Then
\[
 \Ad(e_j^\alpha)e_i^\alpha
    =\frac{\alpha(j,i)}{\alpha(i^j,j)}e_{i^j}^\alpha.
\]
We use this convention for \(i^j\) only in the following comparison.

\begin{lemma}[Internal products and mixed conjugation]\label{lem:mixed}
Let \(\Delta=\alpha/\beta\). A diagonal map
\(e_i^\alpha\mapsto b_0(i)e_i^\beta\) on the two internal
algebras is an algebra isomorphism commuting with all
\(\Gamma\)-conjugations if and only if
\begin{align}
 \Delta(i,k)&=\frac{b_0(i)b_0(k)}{b_0(ik)}
       &&(i,k\in H_0),\label{eq:internal}\\
 \frac{\Delta(j,i)}{\Delta(i^j,j)}
     &=\frac{b_0(i)}{b_0(i^j)}
       &&(j\in\Gamma,\ i\in H_0).\label{eq:mixed}
\end{align}
It induces a \(B\)-equivariant bijection on simple classes. It
also commutes with every common twist of the internal operators
by a character of \(H_0\).
\end{lemma}
\begin{proof}
Multiplication of two basis elements gives \eqref{eq:internal}.
Applying the displayed conjugation formula before and after
rescaling gives \eqref{eq:mixed}. The internal subgroup acts by
inner automorphisms and the two scalar rescalings for a twist
and for \(b_0\) commute.
\end{proof}

If \(c\) solves only \eqref{eq:internal}, the discrepancy
\[
 e_j(i)=\frac{\Delta(j,i)}{\Delta(i^j,j)}
                 \frac{c(i^j)}{c(i)}
\]
is a character of \(H_0\). Indeed it is the difference of two
multiplicative conjugation actions on the homogeneous lines.
It satisfies \(e_{jk}(i)=e_k(i)e_j(i^k)\), and \(e_j=1\)
for \(j\in H_0\). Changing \(c\) by a character changes this
cocycle by a coboundary. The resulting degree-one class measures the obstruction to
equivariance. The calculation below produces a single
\(b_0\) satisfying both identities with the required central values.

\subsection{Construction in the tame case}

The two parts of an enhanced parameter share their transporters.
For clarity, in the notation of Appendix~\ref{sec:resolution}
let \(t_I\rtimes\sigma\) be the inertia element,
\(K=C_{\wh M}(t_I\rtimes\sigma)^\circ\), and \(Kn\) the
Frobenius component. Write the full Frobenius as \(hn\).
A degree \(d\) returning the inertia element and the coset acts by
\[
            h\longmapsto v_d\,d(h),\qquad
            v_d=r_d n r_d^{-1}n^{-1}\in Z(K).
\]
Conjugating \(hn\) by \(r_d\) gives this formula, so the
transport of the unipotent datum and its enhancement includes the
factor \(v_d\).

We recall the construction here, with the geometric and scalar
calculations in the appendices. Before choosing a simple full
coefficient, retain the marked vertex, semisimple series and
connected cuspidal unipotent datum up to transport. We call this
a seed. On the parameter side retain the corresponding inertia,
Frobenius component, auxiliary rigid form and connected seed.
\begin{enumerate}[label=\textup{\arabic*.}]
\item Resolve the ambient group first and pass to the inverse-image
Levi. Lemmas~\ref{lem:res} and \ref{lem:synch} ensure that the
external action fixes the band and that the torus degrees can
be synchronized integrally even in the presence of torsion
after division by the band.
\item For one representative of a seed orbit use
Proposition~\ref{prop:returns}. It gives a common group
\[
 1\longrightarrow\Gamma_0\longrightarrow\Gamma
       \longrightarrow A_b\longrightarrow1 ,
\]
where \(A_b\subset A\) returns the seed orbit and \(\Gamma_0\)
consists of the internal returns. In Lemma~\ref{lem:mixed}
use \(H_0=\Gamma_0\). The internal degrees carry both a
valuation \(k(i)\) and a component \(\gamma(i)\).
\item The finite multiplicity system has multiplier
\(\alpha=a_s^{-1}\). The auxiliary one has multiplier
\(\beta=m_{\rm aux}\). Take the cochain
\begin{equation}\label{eq:b0}
 \boxed{\displaystyle
 b_0(i)=\frac{b_{\rm fin}(i)}
             {\epsilon(i)\exp(2\pi i C(i))},\qquad i\in\Gamma_0 .}
\end{equation}
Here \(\epsilon\) accounts for the two Tits sign systems,
\(C\) is the ramified torus cochain of \eqref{eq:tame-C},
and \(b_{\rm fin}\) is the finite comparison of
Proposition~\ref{prop:tp-primary}. The common torus unit
\(\theta_t(\exp V_{j,k})\) cancels in the quotient. In
particular on a toral degree \(d_\lambda\) the ratio is
\(\Omega_0(u_\lambda)\), by Corollary~\ref{cor:tame-central}.
Proposition~\ref{prop:relative} gives a primitive on the full
group. Its restriction satisfies \eqref{eq:internal}--\eqref{eq:mixed}.
\item Use \(X_i=b_0(i)W_i\) on the actual internal multiplicity
spaces. The rational inverse takes the diagonal invariants
and induces from packet inertia. The parameter inverse tensors
with the connected enhancement and induces from its inertia.
These operations and the twists are verified in
Appendix~\ref{sec:assembly}. In particular \(x\) acts on both
sets of internal operators by \(x(k(i))\).
\end{enumerate}

\begin{proof}[Proof of the normalization assertion in Theorem~\ref{thm:orbits}\textup{(i)}]
For \(M=J\) take the choice detailed in
Appendix~\ref{sec:superchoice}. For \(M\ne J\),
Lemma~\ref{lem:mixed} identifies the full objects over the seed
equivariantly under \(A_b\) and unramified twisting. Transport
to every seed in the \(A\)-orbit. Two such transports differ by an element of \(A_b\), so they
induce the same map on isomorphism classes. Twists conjugate under the same based
action on both sides, giving joint equivariance. The prescribed
toral values give equality of ordinary central characters and
permit descent from the ambient resolution, as proved in
Appendix~\ref{sec:assembly}. Taking the union over seed orbits
gives \eqref{eq:cov}. This uses the full finite-coefficient
calculation of \cite[\S6]{JD}.
\end{proof}

\section{The character lattices and the inertial Weyl groups}\label{sec:orbits}

Let \(t=\ell_M(\tau)\). We suppress \(a\mapsto a^\vee\)
and \(x\mapsto z_x\) in comparing subgroups. Introduce
\[
 \mathcal R_\tau=\{(x,a)\in U_M\rtimes A:
              {}^a\tau\simeq x\tau\},\qquad
 \mathcal R_t=\{(x,a)\in U_M\rtimes A:
              {}^{a^\vee}t\simeq z_x t\}.
\]
We use \((x,a)(y,b)=(x\,{}^ay,ab)\). These are subgroups by the
twist rule. One may equivalently use stabilizers for the action
\((x,a)\cdot\tau=x^{-1}\,{}^a\tau\).

\begin{proposition}\label{prop:returns-xw}
The correspondence of Section~\ref{sec:norm} gives
\(\mathcal R_\tau=\mathcal R_t\). Under that equality the sequences
\[
 1\longrightarrow S_\tau\longrightarrow\mathcal R_\tau
       \xrightarrow{\ \mathrm{pr}_2\ } W^{\fs}\longrightarrow 1,
 \qquad
 1\longrightarrow S_t\longrightarrow\mathcal R_t
       \xrightarrow{\ \mathrm{pr}_2\ } W^{\sdual}\longrightarrow 1
\]
are identical.
\end{proposition}
\begin{proof}
Joint equivariance and injectivity give
\begin{equation}\label{eq:iff}
 {}^a\tau\simeq x\tau
 \quad\Longleftrightarrow\quad
 \ell_M({}^a\tau)\simeq\ell_M(x\tau)
 \quad\Longleftrightarrow\quad
 {}^{a^\vee}t\simeq z_x t .
\end{equation}
At \(a=1\) we get the kernel, and an \(a\) occurs in the image
precisely when it stabilizes the entire unramified orbit.
Both tests use the full inducing object. This includes every
component of the inertial normalizer.
\end{proof}

\subsection{The lattice and the affine action}

Write \(S\) for the common kernel and \(T=U_M/S\).
The map
\begin{equation}\label{eq:orbit0}
 F_0:\Tor_\fs\longrightarrow\Tor_{\sdual},
 \qquad x\tau\longmapsto z_x t
\end{equation}
is the identity on \(T\) in the displayed base points and hence
is algebraic on the inducing orbit. Dualizing the quotient sequence gives
\begin{equation}\label{eq:ann}
 0\longrightarrow X^\fs
 \longrightarrow X^*(U_M)\longrightarrow S^\vee\longrightarrow 0,
 \qquad S^\vee=\Hom(S,\C^\times).
\end{equation}
The last map is restriction. Exactness follows from duality of
diagonalizable groups. The same sequence holds on the parameter
side. Thus the two lattices coincide \emph{integrally}, of index
\(|S|\) in the common raw lattice. Their dual cocharacter lattices
are identified as well.

For \(a\in W=W^\fs\), choose \((x_a,a)\in\mathcal R_\tau\).
The class \(c_a=x_a S\) is determined by the fibre at \(a\).
The kernel \(S\) is \(W\)-stable by conjugation, and the subgroup
law gives
\begin{equation}\label{eq:affaction}
 c_{ab}=c_a\,{}^a c_b,\qquad
       a\star y=c_a\,{}^a y,\qquad
       W_y=\{a\in W:c_a=y\,({}^ay)^{-1}\}.
\end{equation}
All three formulas are identical on the two sides. Changing the
origin by \(u\in T\) changes \(c_a\) to
\(u^{-1}c_a\,{}^au\). Thus a simultaneous change of origin preserves the comparison
of the affine actions.

The character lattice is intrinsic to the orbit since
\(\mathcal O(\Tor_{\fs})^\times/\C^\times=X^\fs\).
A choice of origin identifies the coordinate ring with a Laurent
group algebra, whose units are scalar monomials. In those
coordinates pullback of a monomial by \(a\star\) is
\[
       (a\star)^* e^\lambda
             =\lambda(c_a)e^{\lambda\circ a}.
\]
Passing to units modulo constants removes the scalar and gives the linear action on
characters.
For a left Weyl action on the lattice use pullback by the inverse.
We write \(\iota_0:W^\fs\to W^{\sdual}\) for the resulting
identification at depth zero.
This proves Theorem~\ref{thm:orbits}\textup{(i)}, including equivariance
on the lattices. Taking \(A\)-orbits of unramified orbits gives
a bijection of the depth-zero inertial indices, since every
rational Levi class was used once.

\section{Clifford products at the two endpoints}\label{sec:endpoints}

Fix a depth-zero ambient group \(J\), a marked supporting Levi
\(M\) and a pair of orbits in \eqref{eq:orbit0}. Write
\(v\in\Tor_{\fs}\), \(t_v=F_0(v)=(\varphi_v,\rho_v^+)\) and
\[
       L=K_v=A_v=A_{t_v}=W^{\fs}_v\simeq W^{\sdual}_{t_v}.
\]
We use \(L\) for this finite group to reserve \(K\) for the
connected centralizer of the inertial element in the comparison
below. The rational group \(N_v\) is the preimage of \(L\) in
\(N_J(M)(F)\). On the other side put
\(S_v^+=\pi_0(C_{\wh M}(\varphi_v)^+)\). Take the full preimage
in \(\wh{J^*/Z}\) of the group of elements normalizing
\({}^LM^*\) and centralizing \(\varphi_v\) that preserve the
isomorphism class of \(\rho_v^+\). Denote its component group
by \(\wt S_v^+\). We have exact sequences
\[
 \begin{aligned}
 1&\longrightarrow M(F)\longrightarrow N_v\longrightarrow L\longrightarrow1,\\
 1&\longrightarrow S_v^+\longrightarrow\wt S_v^+\longrightarrow L\longrightarrow1.
 \end{aligned}
\]
For the second row, a return of the enhanced class can be
corrected by a Levi conjugator to fix the parameter itself.
The kernel before passage to components is the full covered
Levi centralizer, of finite index.

\subsection{Implementing operators}
Let \(1\to N\to D\to L\to1\) be such an extension with invariant
irreducible representation \(\sigma\) of \(N\). Choose a normalized
section \(a\mapsto s_a\) and operators \(P_a\) with \(P_1=1\).
We use the convention
\begin{equation}\label{eq:conv}
 P_aP_b=\xi(a,b)\,\sigma(s_as_bs_{ab}^{-1})P_{ab},
 \qquad P_a\sigma(h)P_a^{-1}=\sigma(s_a h s_a^{-1}).
\end{equation}
Thus \([\xi]\) is the class of a projective extension of \(\sigma\)
whose multiplier is inflated from the quotient.

Write \(c(D,N,\sigma)=[\xi]\in H^2(L,\C^\times)\). The
coefficients have trivial action. Replacing \(s_a\) by \(h_a s_a\)
and \(P_a\) by \(\sigma(h_a)P_a\) leaves \(\xi\) unchanged.
Schur's lemma accounts for the remaining choice of scalar, which
changes \(\xi\) by a coboundary. Put
\[
 \cC(D,N,\sigma)=\End_D(\Ind_N^D\sigma).
\]
In the tensor model a homogeneous endomorphism of degree \(a\) is
\(R_a(g\otimes u)=g s_a^{-1}\otimes P_a u\).
Covariance makes it well defined. Frobenius reciprocity gives
one line for each \(a\), and the section defect in \eqref{eq:conv}
cancels in the tensor product, so \(R_aR_b=\xi(a,b)R_{ab}\).
In the opposite algebra the units \(R_a^{-1}\) in degree \(a\)
have multiplier \(\xi^{-1}\).

We use the two classes
\begin{equation}\label{eq:classes}
 \cp(v)=c(N_v,M(F),v),\qquad
 \cdl(v)=\iota_0^*c(\wt S_v^+,S_v^+,\rho_v^+).
\end{equation}
To extend the correspondence from inducing data to an entire block,
we compare these classes at every point of the inducing orbit.

\begin{theorem}[Intertwining classes]\label{thm:main}
Use the cochain \eqref{eq:b0} obtained by restriction from the
full group of returns and the comparison of connected intertwining
lines of Appendix~\ref{sec:fu-twists} made before restriction to
the internal degrees. Then at every point \(v\) one has
\begin{equation}\label{eq:last}
       \boxed{\quad\cp(v)=\cdl(v)\quad\text{in }H^2(K_v,\C^\times).\quad}
\end{equation}
\end{theorem}

For \(M=J\) the equality is automatic. We first relate the two
classes to the endpoint parametrizations. We prove the equality
in Sections~\ref{sec:class}--\ref{sec:actual}.

\subsection{The parameter-one Hecke algebra}
Use the algebras and reductions of \cite[Thm.~4.2 and
\S\S5--6]{DR} with the full compact Levi stabilizer and a $0$-generic
embedding. For the bijection on simple modules we use
Proposition~\ref{prop:tempered}. The theorem in \cite{DR} assumes
$p\nmid|W_{\rm abs}|$. Outside that range we use the depth-zero
argument of \cite[\S\S5--6]{DR}, starting with the depth-zero
cuspidal type in the given block. The full type is obtained
from \cite[Thm.~9.1, \S9.1]{Seed} by taking a compact constituent
and its inertia group. Genericity is obtained by avoiding the extra
affine walls in the split central directions. The cover and support
presentation come from \cite[\S5, Thm.~5.3.6]{AFMOS}. This
presentation retains the twisted length-zero factor. For its affine
factor, \cite[\S\S4.2--4.4, Thm.~4.4.1]{Ohara} identifies the
Coxeter system and its parameters with those of the unipotent type.
Both results apply directly to the given depth-zero datum.
The rest of \cite[\S5]{DR} computes the lattice centre, rescales
affine generators and takes matrix corners over $\C$. In
\cite[\S6]{DR} the group input is exactly this presentation and
the unipotent affine realization. The local graded reductions,
equivariance, lattice enlargement, finite crossed products and
assembly are over $\C$ at positive real parameters. The averaging takes place over
the coefficient field, so the argument applies throughout our depth-zero range.

In the notation of \cite[\S4]{DR} let \(B_0\) be the algebra
at reflection parameters one. Its actual Levi subalgebra has
centre \(\mathcal O(\Tor_\fs)\). In the semisimple quotient of
the central fibre over \([v]\), take the corner at \(v\), then
the commutant of the resulting Levi matrix algebra. Denote this
last algebra by \(A^{\rm p}_v\). The simple labels at \(v\)
are its simple left modules.

\begin{proposition}[The evaluated source corner]\label{prop:pcorner}
Write $\tau=v$ for the actual cuspidal twist, $K_0=A_\tau$, and
$N_\tau$ the preimage of $K_0$ in $N_J(M)(F)$. Then the left
endpoint commutant at $\tau$ is graded isomorphic to
\begin{equation}\label{eq:source}
 A^{\rm p}_\tau\simeq\mathscr C(N_\tau,M(F),\tau)^{\op}.
\end{equation}
Its multiplier is the inverse of the implementing multiplier
in \eqref{eq:conv} for $\tau$.
\end{proposition}
\begin{proof}
Let $K=M(F)_x$ be the enlarged point stabilizer, $\delta$ the
compact constituent, $H$ its inertia in the reduced fixer and
$\mathcal N$ its normalizer in the support calculation of
\cite[\S5]{DR}. Representatives $n_b$ of $K_0$ can be taken in
$\mathcal N$. Indeed the full types giving $\,{}^b\tau$ and
$\tau$ are conjugate in $M(F)$, and the compact constituents
are then conjugate inside the full fixer. Write $s_b=n_b$
in \eqref{eq:conv}. Thus $d_{bc}=n_b n_c n_{bc}^{-1}$ belongs to $H$. Choose $T_n$ on $\delta$ implementing conjugation by $n$, with
$T_{nk}=T_n\delta(k)$, and let $E=\Hom_K(\delta,\tau)$.
The Levi algebra has operators $R_h(f)=\tau(h)fT_h^{-1}$.
Its evaluated image is $\End(E)$. Use the full normalizer lines
$U_n$ of multiplier $\mu^{-1}$ for $T_nT_m=\mu(n,m)T_{nm}$.
The cochain $d_q$ of \cite[\S5]{DR} identifies these with the
parameter-one endpoint including its actual Levi subalgebra.

An implementer on $E$ for $U_{n_b}$ is
$S_b(f)=P_b fT_{n_b}^{-1}$, with $P_b$ from \eqref{eq:conv}.
For $U_{n_b}U_{n_c}=D_{bc}U_{n_{bc}}$ denote the evaluated matrix
also by $D_{bc}$. Direct multiplication yields
\[
 D_{bc}=\frac{\mu(d_{bc},n_{bc})}{\mu(n_b,n_c)}R_{d_{bc}},
 \qquad S_b S_c=\xi(b,c) D_{bc} S_{bc}.
\]
The translating defects are evaluated in $R_{d_{bc}}$, even if
$\dim E>1$. The units $S_b^{-1}U_{n_b}$ commuting with $\End(E)$
have product coefficient $(S_bS_c)^{-1}D_{bc}S_{bc}=\xi(b,c)^{-1}$.
They span the full commutant. Indeed the evaluated corner is
$\bigoplus_{b\in K_0}\End(E)U_{n_b}$ by the endpoint presentation.
An element $C U_{n_b}$ commutes with $\End(E)$ exactly when
$C S_b$ is scalar.
\end{proof}

\subsection{The Springer endomorphism algebra}
Let \(\cF_t\) denote the induction object for the cuspidal
local system of the enhanced point \(t\) in the covered Weil
centralizer. Put \(A^\vee_t=\End(\cF_t)\), with composition as
product. We use the version of generalized Springer theory in
\cite[\S\S3.3--3.4, 4.6--4.8]{DS}.

For a pair $(\psi,u)$ in the notation of \cite{DS}, we test discreteness
on the full Deligne homomorphism $\varphi$ enriching the pair. We use the same
convention in Sections~\ref{sec:depthzero}--\ref{sec:global}. Equivalently,
we require
\[
  \bigl(Z_{\widehat J}(\psi,u)/R_u Z_{\widehat J}(\psi,u)\bigr)
                \big/\operatorname{im} Z(\widehat J)^{W_F}
   \quad\text{to be finite}.
\]
Indeed $Z_{\widehat J}(\varphi)$ is a Levi factor of the pair centralizer
by \cite[Fact 4.2.2]{DS}, applied first with trivial band. For the covered
groups the same fact and \cite[Cor.~4.2.3]{DS} identify the component groups.
This is the minimal $L$-Levi criterion used in \cite[proof of Lemma 4.6.4]{DS}. In the sentence after \cite[Def.~4.4.1]{DS} the maximal
reductive quotient is essential. For example, for a split group with
dual $\mathrm{SL}_2$, trivial Weil coordinate and the identity Deligne map, the
pair centralizer is $\mu_2\times\mathbb G_a$, whereas the full
centralizer is $\mu_2$.

\begin{proposition}[The dual corner]\label{prop:dcorner}
Let $t=(\varphi,\rho)$ be the enhanced cuspidal point of
$\,{}^LM^*$, $K_0^\vee$ its stabilizer in $A$, and
$S=\pi_0(C_{\wh M}(\varphi)^+)$. Let $\widetilde S$ be the
component extension over $K_0^\vee$ in the ambient plus
group as above. Then
\begin{equation}\label{eq:dual}
 A^\vee_t\simeq\mathscr C(\widetilde S,S,\rho)
\end{equation}
as graded algebras with compatible intertwining lines.
\end{proposition}
\begin{proof}
Write $D=C_{\wh J}(\varphi|_{\W})^+$ and $B=D\cap\wh M^+$.
Let $v$ be the unipotent element of the Deligne homomorphism
and $\mathcal V$ the cuspidal local system on its $B$-orbit.
A normalizer of the orbit may be adjusted by $B$ to fix $v$.
Adjust it further by the connected centralizer of $v$ in $B$
to preserve the full triple, by conjugacy of triples with a
fixed nilpotent. The unipotent radical in that centralizer is
connected. This realizes the component extension of the stabilizer
of the local system by the covered centralizer of the full
parameter, using \cite[Lemma~4.7.2]{DS} for the quotient.
Here the centralizer of the triple is taken in the preimage
of the normalizer of the supporting Levi. This condition retains
the relative degree.

On the regular induction locus the finite cover of
\cite[\S3.3]{DS} gives translates of the inducing local system
indexed by the relative normalizer. An endomorphism is specified
by its column at the identity sheet, since the other columns are
its translates. An entry in a stabilizing degree is an isomorphism
of local systems. Use the line of maps
$\mathcal V\to(\Ad n_b)^*\mathcal V$ and index the sheet by
$n_b^{-1}$. Evaluation at the fixed point $v$ gives precisely
the intertwiner $P_b$ of \eqref{eq:conv}.
Composition sends the identity sheet to $n_c^{-1}$ and then to
$n_c^{-1}n_b^{-1}$. Reduction to the chosen sheet for $bc$ inserts
$\rho(d_{bc})^{-1}$, where $d_{bc}=n_b n_c n_{bc}^{-1}$,
on the fibre, giving exactly \eqref{eq:conv}.

In \cite[Thm.~3.4.1, Lemma~3.4.3 and Prop.~3.4.4]{DS} the calculation
on the regular locus uses the Fourier partner
$\mathcal V'$. Choose an invariant nondegenerate form on the ambient Lie algebra restricting
nondegenerately to the Levi. Such a form comes from the Killing
form on the derived algebra and an invariant form on the centre,
obtained from a positive definite form on a real cocharacter
space by finite averaging. The normalizer acts by isometries.
Equivariant change of variables in the Fourier kernel identifies
Fourier transform of a pullback with pullback of the transform,
compatibly with composition and the $B$-equivariant structure.
Thus the lines of maps from translates of the cuspidal complex to
itself, with their products, are identified with those for its
Fourier partner. The constant central factor and restriction to
the regular central open do not change these lines, since the open
is connected. Full faithfulness of intermediate extension and
Fourier equivalence give the same products on the nilpotent
induction object. This proves \eqref{eq:dual}.
\end{proof}

\section{Projective extensions of the inducing objects}\label{sec:class}

We compare the two classes in \eqref{eq:classes} through a
common multiplicity space. The calculation has two parts.
First we express the ratio of the actual classes in terms of
a cocycle of the group returning the seed. We then use the
torus and sign calculations to trivialize that cocycle.

\subsection{The residual class on the quotient}

There are two different uses of multipliers in this argument.
The internal ones are needed to define full objects. After
these objects have been identified, a point stabilizer acts
on the intertwining lines. We isolate the additional information
needed in the latter step.

\begin{lemma}\label{lem:residue}
With the notation of Lemma~\ref{lem:mixed}, extend \(b_0\)
to a cochain \(\widetilde b\) on \(\Gamma\). It can be extended
so that
\[
          \Delta/(\partial\widetilde b)
                   =\operatorname{inf}_{B}^{\Gamma}\delta_B
\]
for a normalized \(2\)-cocycle \(\delta_B\) on \(B\).
Its class for fixed \(b_0\) does not depend on the extension
with this property. The two identities of Lemma~\ref{lem:mixed}
alone give no constraint on that class.
\end{lemma}
\begin{proof}
Choose a normalized section \(s:B\to\Gamma\). Set
\(\widetilde b(i s(a))=b_0(i)/\Delta(i,s(a))\).
The quotient \(r=\Delta/\partial\widetilde b\) is trivial
on \(H_0^2\) and on \((i,s(a))\). The cocycle identity on
\((i,k,s(a))\) gives \(r(H_0,\Gamma)=1\).
Equation~\eqref{eq:mixed} then gives \(r(\Gamma,H_0)=1\).
Applying the cocycle identity with an internal entry shows
that \(r\) is constant on cosets in each argument. Two such
extensions differ by a cochain constant on cosets, proving the
independence assertion. Conversely multiplying \(\alpha\) by
any inflated multiplier preserves both identities.
\end{proof}

For instance take \(H_0=1\), \(B=(\mathbb Z/2)^2\) and
\(\delta_B(a,b)=(-1)^{a_1 b_2}\). The action on the unique
internal simple is unchanged, yet the two coordinate generators
anticommute in the twisted algebra. The twisted algebra has
one simple class and the untwisted algebra has four.

\subsection{The class of an internal simple module}

Work first in the resolution of Appendix~\ref{sec:ambient-res}, using the
pinned action with the rigid transporter on the rational side and
the covered pinned transporters on the parameter side. The actual
ambient sections are treated in \S\ref{sec:actual}.
Choose one marked seed below \(v\), up to internal transport. Its
group of returns has projections
\[
 1\longrightarrow \GLin\longrightarrow\G
       \xrightarrow{\ p\ } B\longrightarrow1,\qquad
 1\longrightarrow R_0\longrightarrow\G
       \xrightarrow{\ \gamma\ }D\longrightarrow1 .
\]
Here \(B=A_b\), \(E=\gamma(\GLin)\), \(R_0\subset\GLin\),
\(D/E=B\), and \(L\subset B\). We write \(\bar j=p(j)\),
\(\bar d=dE\), and \(\Gk=p^{-1}(L)\).
The scalar systems on \(\G\) are
\begin{equation}\label{eq:formal}
 \alpha=a_s^{-1},\qquad \beta=m_{\aux},\qquad
 \beta(j,k)=z_{d,e}(\mu)\,v_e(f d^{-1} n_j),
 \quad d=\gamma(j),\quad e=\gamma(k).
\end{equation}
In this formula \(n_j\) is the geometric Kottwitz degree in
\eqref{eq:fu-degree}, and \(v_e\) is the correction to the Frobenius lift
in \eqref{eq:zzvv}. The argument uses the full central character \(\mu\).

For a normalized multiplier \(m\) on \(\G\), write
\(\A_m=\C_m[\GLin]\) and \(e_j e_k=m(j,k)e_{jk}\) in
\(\C_m[\G]\). Consider a finite-dimensional simple
\(\A_m\)-module \(U\) whose class is fixed by \(L\) under conjugation
by the homogeneous units. Write \(U_i=U(e_i)\) for \(i\in\GLin\).
The central lattice acts on these internal modules through the
prescribed central scalars of the coefficient.

\begin{lemma}\label{lem:module}
There are operators \(\wt U_j\) for \(j\in\Gk\), equal to \(U_j\)
on \(\GLin\), and a normalized scalar cocycle \(\xi_m\) on \(L\)
such that
\begin{equation}\label{eq:res}
 \wt U_j\wt U_k=m(j,k)\,\xi_m(\bar j,\bar k)\,\wt U_{jk}.
\end{equation}
The class \(o_m(U)=[\xi_m]\) is uniquely determined by these
conditions.
\end{lemma}

\begin{proof}
Choose \(s_a\in\Gk\) over \(a\in L\), with \(s_1=1\). On
\(\A_m\) put \(\sigma_a=\Ad(e_{s_a})\) and set
\[
 u_{a,b}=e_{s_a}e_{s_b}e_{s_{ab}}^{-1}
 =\frac{m(s_a,s_b)}{m(h_{a,b},s_{ab})}e_{h_{a,b}},
 \qquad h_{a,b}=s_as_bs_{ab}^{-1}.
\]
Take \(D_1=1\) and \(D_a U(y) D_a^{-1}=U(\sigma_a y)\).
Schur's lemma gives a unique scalar in
\begin{equation}\label{eq:factor}
 D_aD_b=\xi_m(a,b)U(u_{a,b})D_{ab}.
\end{equation}
The identity \(u_{a,b}u_{ab,c}=\sigma_a(u_{b,c})u_{a,bc}\)
gives the cocycle law. Now put
\(\wt U_{i s_a}=m(i,s_a)^{-1}U_iD_a\). Multiplying
\(e_i e_{s_a}e_{i'}e_{s_b}\) in the two ways gives
\eqref{eq:res}. Conversely \eqref{eq:res} with one internal entry
forces the implementing relation and this same extension rule.
Two choices differ by one scalar for each \(a\in L\), so they
change \(\xi_m\) by a coboundary. This also proves independence
of the section.
\end{proof}

Write \(X\) for the internal \(\alpha\)-module on the rational
side, and \(W\) for the internal \(\beta\)-module on the parameter
side. Identify their vector spaces by the choice of Appendix~\ref{sec:assembly},
so that
\[
                         X_i=b_0(i)W_i\qquad(i\in\GLin).
\]
Both classes are fixed by \(L\) by the transport of internal
simples in that appendix. For the moment we allow any internal
cochain with the prescribed central values satisfying
\eqref{eq:internal}--\eqref{eq:mixed}, and write \(\ds\) for
the resulting quotient cocycle. By Lemma~\ref{lem:residue}, we can write
\begin{equation}\label{eq:delta}
 \frac{\alpha}{\beta}=(\partial\bb)\,p^*\ds,\qquad
 \bb|_{\GLin}=b_0,\qquad
 \partial\bb(j,k)=\bb(j)\bb(k)/\bb(jk).
\end{equation}
Dividing \(\wt X_j\) by \(\bb(j)\) in \eqref{eq:res} now gives
\begin{equation}\label{eq:pre}
         o_\beta(W)=o_\alpha(X)\,\Res^B_L[\ds].
\end{equation}
The use of the fixed internal operators is essential. Inflation
from \(L\) to \(\Gk\) need not be injective.

\paragraph{Induction with a fixed multiplier.}
We will use the following elementary observation twice. Let \(G'\)
map onto \(L\) with kernel \(G_0\), and let \(P\subset G'\)
surject onto \(L\). Suppose that \(\wt V\) on \(P\) has multiplier
inflated from \(\xi\) on \(L\). Induce it in the central extension
\(\C^\times\times_{\xi}G'\), using the pullback of \(\xi\) and
the tautological action of \(\C^\times\). Its restriction to
\(G_0\) is
\begin{equation}\label{eq:ind}
       \Ind_{P\cap G_0}^{G_0}\big(\wt V|_{P\cap G_0}\big)
\end{equation}
because \(G'=G_0P\). This follows by restricting functions to
\(G_0\) in the induced model. The same statement holds for compact
induction from an open subgroup, using the discrete scalar group.
On the induced space the lifts \((1,g)\) multiply with factor
\(\xi\). When \eqref{eq:ind} is irreducible its implementing class
is therefore exactly \([\xi]\).

\subsection{The rational implementing class}\label{sec:source}

Let \(\wt M_{z,L}\) be the pinned rigid transporter above \(L\).
Inside it take the subgroup \(\cP\) returning the reduced vertex
and the packet of the chosen connected coefficient. Put \(P_0=\cP\cap
M(F)\). Write \(N\) for the finite connected reductive quotient
of the parahoric. Quotienting \(\cP\) first by the positive radical
and then by \(N\) gives the group \(\cB\) of vertex and packet
degrees. In particular there are surjections
\[
 \Gk\xrightarrow{\ j\mapsto b_j\ }\cB\longrightarrow L,
 \qquad \ker(\Gk\longrightarrow\cB)=A_0=\ker(k|_{\GLin}).
\]
Indeed Proposition~\ref{prop:returns} retains, over the given rational
degree, a finite dual transporter of the label. Forgetting this
transporter has exactly the indicated kernel, the finite self-twists
of the regular-embedding representation \(\Pi\). Surjectivity follows
from the packet description in Appendix~\ref{sec:const}. In particular \(\cP\)
meets every required external degree.

\begin{proposition}\label{prop:source}
The implementing class of \(v\) in \(\wt M_{z,L}\) is \(o_\alpha(X)\).
\end{proposition}

\begin{proof}
In the quotient by the positive radical use the same representatives
\(r_b=n_b\) of \(b\in\cB\) as in Appendix~\ref{sec:tp-primal},
with \(r_1=1\) and \(y_1=1\). Put \(h_{b,c}=r_b r_c r_{bc}^{-1}\in N\).
For \(j,k\) mapping to \(b,c\) let \(U_j=\Pi(y_b)S_j\), where
\(r_b=y_b p'_b\) and \(S_j\) is the genuine pinned system of
\cite[Prop.~6.2]{JD}. The finite product in \eqref{eq:tp-as} reads
\begin{equation}\label{eq:finiteU}
 U_jU_k=a_s(j,k)\Pi(h_{b,c})U_{jk}.
\end{equation}
In fact \(S_j\Pi(y_c)S_j^{-1}=\eta_j(\sigma_b y_c)
\Pi(\sigma_b y_c)\) and
\(h_{b,c}=y_b\sigma_b(y_c)z_{b,c}y_{bc}^{-1}\). This accounts
for both factors in \(a_s=\eta_j(\sigma_b y_c)/\omega(z_{b,c})\).

Take \(\wt X\) as in Lemma~\ref{lem:module}. The space of the packet
coefficient in the inverse of \cite[Prop.~6.5]{JD} is
\[
 V=(V_\Pi\otimes X)^{A_0},\qquad
 i\in A_0\ \text{acts by }S_i\otimes X_i .
\]
On this space let \(N\) act on the first factor and let \(r_b\)
act by \(U_j\otimes\wt X_j\) for any \(j\) over \(b\). Before
taking invariants, \eqref{eq:finiteU} and \eqref{eq:res} give
\begin{equation}\label{eq:ratprod}
 (U_j\otimes\wt X_j)(U_k\otimes\wt X_k)=
 \xi_\alpha(\bar j,\bar k)
 (\Pi(h_{b,c})\otimes1)(U_{jk}\otimes\wt X_{jk}).
\end{equation}
If either entry is in \(A_0\), the scalar and the section defect
are both one. Hence conjugation preserves the diagonal \(A_0\)
action and changing \(j\) over \(b\) inserts a diagonal operator.
The formula thus gives well-defined operators on \(V\). Covariance
on \(N\) follows from the definition of \(U_j\).

Inflation gives a projective extension to \(\cP\) with multiplier
\(\xi_\alpha\) pulled back from \(L\). Its restriction to \(P_0\)
is the original packet coefficient by Appendix~\ref{sec:const}. Induction to
the full reduced fixer, then compact induction to \(M(F)\), is
\(\CInd_{P_0}^{M(F)}V=v\) by transitivity. Apply
\eqref{eq:ind} to \(\cP\subset\wt M_{z,L}\). This proves the
claim, also when the full fixer permutes the packets.
\end{proof}

\section{The implementing class of the full enhancement}\label{sec:target}

Keep the resolved pinned presentation. Write \(S=S_v^+\) and let
\(\wt S\) be its extension by \(L\) in that presentation. Denote by
\(S_0\) the saturated neutral subgroup, namely the image in \(S\)
of the full preimage of \(K\cap C_{\wh M}(\varphi_v)\), with
\(K=C_{\wh M}(\mathbf t)^\circ\) for the inertial element
\(\mathbf t\). This contains the required ambient fixed central
preimage since \(Z(\wh M)^I\) is connected in the resolution.
All representations of component groups may be inflated to their
preimages.

\subsection{Lifting returning degrees to the stabilizer of a weight}

The restriction of \(W\) to \(R_0\) is a sum of characters with
one \(E\)-orbit of weights. Indeed \(\beta|_{R_0^2}=1\), \(R_0\)
is abelian, and the translates of one common eigenvector span \(W\)
by simplicity. Take one such weight \(\psi\) and write \(W_\psi\)
for its whole eigenspace. For \(d=\gamma(j)\) the identities
\[
       \beta(j,r)=1,\qquad \beta(dr,j)=v_d(dr)
       \qquad(r\in R_0)
\]
give the action on weights
\begin{equation}\label{eq:action}
              (d\star\psi)(dr)=\psi(r)v_d(dr).
\end{equation}
Here \(dr\) means the action of \(d\) on the additive group \(R_0\).
In particular \eqref{eq:fu-label} is valid also for \(\wt W_j\), since
the extra scalar in \eqref{eq:res} is one on mixed products.

Put \(D_*=\{d\in D:d\star\psi=\psi,\ \bar d\in L\}\) and
\(E_\psi=E\cap D_*\). We have an exact sequence
\begin{equation}\label{eq:star}
           1\longrightarrow E_\psi\longrightarrow D_*
                     \longrightarrow L\longrightarrow1.
\end{equation}
For any lift of an element of \(L\), \(\wt W_j\) maps \(W_\psi\)
onto a weight space in the same \(E\)-orbit. Correct the lift on
the left by an element of \(E\) returning that weight to \(\psi\).
The corrected lift fixes the chosen weight and maps to the same element of the
quotient, proving surjectivity.

Choose \(\varphi_v\) in the conjugacy class corresponding to this
weight, and let \(\rho_\psi\) be the constituent on \(S_0\) in the
connected correspondence of Appendix~\ref{sec:affine-fujii}. Set
\(I_*=\operatorname{Stab}_{\wt S}[\rho_\psi]\). Then
\begin{equation}\label{eq:inertia}
 I_*/S_0=D_*,\qquad (I_*\cap S)/S_0=E_\psi,\qquad
 I_* S=\wt S .
\end{equation}
To see the first identification, project a covered transporter to
its component in the normalizer of the inertial element, retaining
the external degree. The kernel on the parameter centralizer is
\(S_0\), since a transporter in the identity inertial component
projects into \(K\). The identity component of the parameter
centralizer already lies there. A transporter of \(\rho_\psi\)
preserves its rigid sector and its connected enhanced object.
It therefore returns the connected seed by the recovery of
Appendices~\ref{sec:external} and~\ref{sec:const}. Its component belongs to \(D\)
and satisfies \eqref{eq:action} with \(d\star\psi=\psi\).
Conversely a return in \(D_*\) admits the covered conjugator of
Appendix~\ref{sec:geodeg}, preserving \(\rho_\psi\). Since \(\bar d\in L\),
any such conjugator preserves the class of \(\rho_v^+\) as well.
Indeed two returning conjugators of \(\varphi_v\) in the same
external degree differ by an element of \(S\) on components.
This proves the first two assertions. The third follows from
\eqref{eq:star}, or from transitivity of \(S\) on the constituents
of \(\rho_v^+|_{S_0}\).

\subsection{The two factors on the weight space}

For \(d\in D_*\) choose \(j_d\in\Gk\) above it, normalized at one.
Put \(n_d=n_{j_d}\) and write
\[
 r_{d,e}=j_dj_ej_{de}^{-1}\in R_0,\qquad
 r_{d,e}=n_d+d n_e-n_{de},\qquad f r_{d,e}=r_{d,e}
\]
in the degree coordinates of \eqref{eq:fu-degree}. On \(W_\psi\) set
\(T_d=\wt W_{j_d}|_{W_\psi}\). By \eqref{eq:res},
\begin{align}
 T_d T_e&=\xi_\beta(\bar d,\bar e)\,\kappa(d,e)T_{de},
       \label{eq:kappa}\\
 \kappa(d,e)&=\beta(j_d,j_e)\,
          v_{de}(r_{d,e})^{-1}\psi(r_{d,e}).\notag
\end{align}
The denominator comes from writing \(j_d j_e=r_{d,e}j_{de}\)
and using \(\beta(r_{d,e},j_{de})=v_{de}(r_{d,e})\).

Choose actual \(g_d\in I_*\) over \(d\) as in \eqref{eq:fu-parameter}, and
put \(\Delta_{d,e}=g_dg_eg_{de}^{-1}\in S_0\).
The connected implementing operators on \(\rho_\psi\) obey
\begin{align}
 P_dP_e&=a_\lambda(d,e)\rho_\psi(\Delta_{d,e})P_{de},
     \label{eq:conn}\\
 a_\lambda(d,e)&=w_e(f d^{-1}n_d)^{-1}z_{d,e}(\mu)^{-1},
       \qquad w_e=v_e\,{}^e\chi/\chi .\notag
\end{align}
Here \(\chi\) is the extension of \(\psi\) to the geometric degree
group used in Appendix~\ref{sec:affine-fujii}, with \({}^e\chi(n)=\chi(e^{-1}n)\).
Equation \eqref{eq:fu-parameter} computes this multiplier
on the generating constituent of \(\rho_\psi\). In that
calculation the factor \(z_{d,e}\) is evaluated on the extended
representation, since it need not separately lie in the neutral
centralizer. We keep the same lifts and the same extension here.

We compare \eqref{eq:kappa} and \eqref{eq:conn}. Set \(q(d)=\chi(f d^{-1}n_d)\).
Stabilization in \eqref{eq:action} gives
\(\psi(r)/v_{de}(r)=\chi((de)^{-1}r)\) for \(r\in R_0\).
By \eqref{eq:formal}, \eqref{eq:kappa} and \eqref{eq:conn},
\begin{align}
 a_\lambda(d,e)\kappa(d,e)
 &=\frac{\chi(f d^{-1}n_d)}{\chi(f(de)^{-1}n_d)}
                  \chi((de)^{-1}r_{d,e})\notag\\
 &=\frac{\chi(f d^{-1}n_d)\chi(f e^{-1}n_e)}
         {\chi(f(de)^{-1}n_{de})}
   =\partial q(d,e).\label{eq:q}
\end{align}
For the second equality insert \(f r_{d,e}=r_{d,e}\) and use
commutation with \(f\). Thus \(P'_d=q(d)^{-1}P_d\) has
implementing multiplier \(\kappa^{-1}\).

\begin{proposition}\label{prop:dual}
The implementing class of \(\rho_v^+\) in \(\wt S\) is \(o_\beta(W)\).
\end{proposition}

\begin{proof}
On \(V_{\rho_\psi}\otimes W_\psi\) use \(\rho_\psi\otimes1\)
on \(S_0\) and \(P'_d\otimes T_d\) on \(g_d\). Multiplication is
\begin{equation}\label{eq:dualprod}
 (P'_d\otimes T_d)(P'_e\otimes T_e)=
 \xi_\beta(\bar d,\bar e)(\rho_\psi(\Delta_{d,e})\otimes1)
 (P'_{de}\otimes T_{de}).
\end{equation}
Together with covariance on \(S_0\) this defines a projective
representation of \(I_*\) with multiplier pulled back from \(L\).
Its restriction to \(I_*\cap S\) is genuine. It is precisely
the inducing representation for \(\rho_v^+\) in the internal
construction of Appendix~\ref{sec:const}. Indeed on \(E_\psi\) the
\(T_d\) are the original weight operators and \(P'_d\) gives the
comparison \eqref{eq:q} on the connected factor.

For clarity about this last choice, the comparison in Appendix~\ref{sec:fu-twists}
is made on the full group of arrows between connected labels.
On the stabilizer of \(\psi\), two product-preserving identifications
of the same one-dimensional lines differ by a character of that
stabilizer. If the identification used for \(F_0\) differs from
\eqref{eq:q}, multiply \(P'_d\) by the corresponding character
on all of \(D_*\) to recover its restriction on \(E_\psi\).
This leaves \eqref{eq:dualprod} unchanged. The same reasoning
applies when the comparison was chosen with the twist representatives
of Appendix~\ref{sec:fu-twists}, by restriction to the untwisted arrows.

Finally apply \eqref{eq:ind} to \(I_*\subset\wt S\), using
\eqref{eq:inertia}. Its restriction to \(S\) is the induction
from \(I_*\cap S\) giving the full enhancement with its original
multiplicities. Its implementing class is \([\xi_\beta]\), as
claimed.
\end{proof}

\section{The actual ambient normalizers}\label{sec:actual}

\paragraph{Removing the resolution.}
Return to \(M_1\to M\) with kernel \(T_0\) in Appendix~\ref{sec:ambient-res}.
The map of rigid transporters is onto in every relevant degree.
Indeed each degree has a lift of its class upstairs and
\(M_1(F)\to M(F)\) is onto. The kernel \(T_0(F)\) acts trivially
on the inflated inducing representation by Appendix~\ref{sec:centraldescent}.
Use an upstairs section and its projection. The operators and
the actions of the section defects in \eqref{eq:conv} are identical.

On the dual side use the old parameter inside the new group.
The lifting proposition of \cite[\S10]{Seed} and Lemma~\ref{lem:res}
give the product of the old covered centralizer with the new
preimage of the fixed centre. The new enhancement acts on the
same space, extended by the prescribed central character. In
particular restriction recovers the old irreducible representation.
Use the images of old returning lifts inside the new covered
transporter. They preserve the added central character by invariance
of the lifted rigid class. Their defects are images of the old
defects, so the same operators satisfy \eqref{eq:conv} in both
groups. This comparison takes place before passage to components, with
all representations inflated.

\paragraph{Changing the ambient sections.}
Choose the standard Levi on the quasi-split reference. For
\(a\in A\) take the Weyl representative preserving its positive
roots and the ambient Tits lift \(\dot a\). The Weyl representatives
form a subgroup and are Weil fixed by uniqueness in their cosets.
The lifts are Weil fixed and act by the based pinning on the Levi.
For the latter assertion, if \(a\alpha_i=\alpha_j\) for Levi simple
roots, length additivity gives \(\dot a\dot s_i=\dot s_j\dot a\).
The possible root-vector factor \(u\) therefore has
\(\alpha_j^\vee(u)=1\) in the simply connected derived cover.
The coroot there is primitive, so \(u=1\), and the result descends.

Sending a pinned rigid transporter \((g,a)\) to \(g\dot a\) in
the twisted coordinates gives the actual rational normalizer.
This follows from the rigid transporter equation and Weil invariance
of \(\dot a\). Products acquire the central factor
\(z(a,b)=\dot a\dot b(\dot{ab})^{-1}\).
Partition the positive absolute roots outside the Levi into
orbits \(O\) under the Levi Weyl group and the pinned Galois action.
The Levi Weyl group preserves positivity off the Levi, and \(A\)
permutes these orbits up to sign. Put
\[
 \lambda_O=\sum_{\alpha\in O}\alpha^\vee,\qquad
 \lambda_{-O}=-\lambda_O .
\]
The sum is a rational central cocharacter of the Levi by invariance
under its Weyl group and Galois. The Tits product formula is
\begin{equation}\label{eq:tits}
 z(a,b)=
 \prod_{\substack{O>0,\ a^{-1}O<0\\ (ab)^{-1}O>0}}
               \lambda_O(-1).
\end{equation}
To compute the product, multiply \(\dot a\) successively by the
simple Tits lifts in a reduced word for \(b\). At a length increase
the representatives multiply without a torus factor. At a decrease
from \(w\) to \(ws_i\), write \(w=(ws_i)s_i\) and use
\(\dot s_i^2=\alpha_i^\vee(-1)\). Moving this factor to the left
gives \((-w\alpha_i)^\vee(-1)\). The roots crossed by the reduced
word are distinct, and the decreases correspond exactly to the
positive roots \(\alpha\) with \(a^{-1}\alpha<0\) and
\((ab)^{-1}\alpha>0\). These roots lie outside the Levi because
\(a\) preserves its positive system. Both sign tests are constant on
each \(O\), so grouping the factors gives \eqref{eq:tits}.

On \(L\) the sign \(\omega_v(\lambda_O(-1))\) is invariant on
unoriented orbits by invariance of the central character of \(v\).
Let \(r(a)\) count the positive \(O\) with \(a^{-1}O<0\) and
negative sign. Then \(r(a)+r(b)-r(ab)\) counts the negative-sign
double inversions twice. Consequently
\[
  \omega_v(z(a,b))=\partial h(a,b),\qquad h(a)=\mathrm i^{\,r(a)} .
\]
In convention \eqref{eq:conv} the multiplier changes by the
\emph{inverse} of this coboundary.

Take the dual Tits lifts directly in \(\wh{J^*/Z}\).
The analogous sums of coroots are Weil-fixed central cocharacters
of the inverse-image Levi. Their entire images lie in the covered
parameter centralizer, so their values at \(-1\) die on components.
This proves that no ambient defect changes the dual class either.

\begin{corollary}[The residual class on the actual groups]\label{cor:ratio}
For any \(b_0\) satisfying \eqref{eq:internal}--\eqref{eq:mixed}, with the central
prescription for descent and the connected line comparison fixed
as above, the corresponding matched objects satisfy
\begin{equation}\label{eq:ratio}
  \boxed{\quad\cdl(v)\cp(v)^{-1}
             =\Res^{B}_{K_v}[\ds].\quad}
\end{equation}
\end{corollary}
\begin{proof}
Combine Propositions~\ref{prop:source} and~\ref{prop:dual} with
\eqref{eq:pre} and the two section comparisons just proved.
\end{proof}

For example, with sections \(s_a\) of \(B\) in \(\G\), changing
\(b_0\) to \(b_0\chi_0\) for a \(B\)-invariant character of
\(\GLin\) multiplies the representative of \(\ds\) by
\(\chi_0(s_as_bs_{ab}^{-1})\) if
\(\chi_0\) is extended as the cochain \(i s_a\mapsto\chi_0(i)\).
Indeed the coboundary of this extension evaluates to the inverse
of that factor.

\subsection{The simultaneous choice}\label{sec:full}

\begin{proof}[Proof of Theorem~\ref{thm:main}]
The primitive \(\bb\) of Proposition~\ref{prop:relative} satisfies
\(\alpha/\beta=\partial\bb\) on \(\Gamma^2\) and restricts to
the cochain \(b_0\) used to match the internal modules.
We can therefore take \(\ds=1\) in \eqref{eq:delta}.
Corollary~\ref{cor:ratio} gives \eqref{eq:last}.

More explicitly, choose \(\wt W\) at \(v\) and set
\(\wt X_j=\bb(j)\wt W_j\). Then \eqref{eq:ratprod} and
\eqref{eq:dualprod} have the same scalar \(\xi_\beta\).
On changing to the actual rational section, multiply its
implementing operators by \(h(a)\) to cancel the inverse
coboundary computed above. The two systems have equal multipliers, and their common class
can be nontrivial. The calculation applies to the full inverse image
of \(K_v\) in \(\Gamma\) at every point \(v\).
\end{proof}

\section{The correspondence at depth zero}\label{sec:depthzero}

Fix a pair of depth-zero blocks in \(J\) as in
Theorem~\ref{thm:orbits}\textup{(i)}. For \(t=t_v\) write
\[
 \cC_v=\cC(N_v,M(F),v),\qquad
 \cC^\vee_t=\cC(\wt S_v^+,S_v^+,\rho_v^+).
\]
After identifying degrees by \(\iota_0\), the two endpoint
algebras of Propositions~\ref{prop:pcorner} and~\ref{prop:dcorner}
are \(A^{\rm p}_v\simeq\cC_v^{\op}\) and
\(A^\vee_t\simeq\cC^\vee_t\). Consider the two sets
\begin{equation}\label{eq:extended}
 \begin{aligned}
 \Et_{\fs}
   &=\left(\coprod_{v\in\Tor_\fs}
        \{v\}\times\Irr_{\rm left}(A^{\rm p}_v)\right)\Big/W^\fs,\\
 \Et^\vee_{\sdual}
   &=\left(\coprod_{t\in\Tor_{\sdual}}
        \{t\}\times\Irr_{\rm right}(A^\vee_t)\right)\Big/W^{\sdual}.
 \end{aligned}
\end{equation}
These are the two twisted extended quotients, with transport
of the stabilizer labels understood. Let
\[
 b_\fs:\Src_\fs\xrightarrow{\sim}\Et_\fs,\qquad
 b^\vee_{\sdual}:\Par_{\sdual}\xrightarrow{\sim}\Et^\vee_{\sdual}
\]
be the parametrizations given by the endpoint of \cite[\S5]{DR}
and by \cite[\S\S3.4, 4.8, 5.2]{DS}, respectively. For Theorem~\ref{thm:A}
we choose \(b_\fs\) by Proposition~\ref{prop:tempered} on every block.
In the second parametrization we label a simple summand
\(\mathcal U\) of \(\cF_t\) by \(\Hom(\cF_t,\mathcal U)\) with
the right action by precomposition. Write \(q_{\rm p}^0,q_\vee^0\)
for the maps obtained by forgetting the simple labels in these
two parametrizations.

\begin{proposition}[Matching the simple labels]\label{prop:lower}
There are bijections
\(\Psi_\fs:\Et_\fs\to\Et^\vee_{\sdual}\) for which
\begin{equation}\label{eq:lower}
 \ell^0_\fs=(b^\vee_{\sdual})^{-1}\Psi_\fs b_\fs,\qquad
 q_\vee^0\ell^0_\fs=\overline F_0 q_{\rm p}^0 ,
\end{equation}
where \(\overline F_0\) is induced on the orbit spaces by
\eqref{eq:orbit0}. Their union gives a bijection \(\ell^0_J\)
from the entire depth-zero dual to the relevant rigid enhanced
depth-zero parameters. It restricts to \(\ell_J\) on supercuspidals.
\end{proposition}

\begin{proof}
Choose one \(v\) in each point orbit and take the implementing
bases \(R_a,R^\vee_a\) of the two commutants. By
Theorem~\ref{thm:main}, there is a normalized cochain \(\lambda_v\)
on \(K_v\) with
\(\partial\lambda_v=\xi_{\rm rat}/\xi_{\rm par}\).
The map
\[
 \theta_v:\cC_v\longrightarrow\cC^\vee_t,\qquad
           R_a\longmapsto\lambda_v(a)R^\vee_a
\]
is a graded algebra isomorphism, by the product rule in
Section~\ref{sec:endpoints}. If \(V\) is the simple left
\(A^{\rm p}_v\)-module of a representation at this point,
make the same vector space a right \(A^\vee_t\)-module \(V_r\) by
\begin{equation}\label{eq:right}
             u\cdot d=\big(\theta_v^{-1}(d)\big)^{\op}u.
\end{equation}
The opposite multiplication gives
\((u\cdot d_1)\cdot d_2=u\cdot(d_1d_2)\).
Thus \([v,V]\mapsto[t,V_r]\) is invertible at the chosen point.

To recover the enhanced parameter, decompose the semisimple
object \(\cF_t\) as a sum of its distinct simple summands tensored
with their multiplicity spaces. Its endomorphism algebra is the
product of the endomorphism algebras of these spaces. Consequently
there is a unique isomorphism class of summand \(\mathcal U\) with
\(\Hom(\cF_t,\mathcal U)\simeq V_r\). Equivalently,
\(\Hom(\mathcal U,\cF_t)\simeq V_r^*\) as a left module by the
composition pairing. The orbit and local system of \(\mathcal U\)
give the Deligne datum and the full enhancement with the given
Weil part. The central action on induction is the prescribed one,
since the ambient relevance group acts through the inducing
central character. Conversely that summand determines \(V_r\),
and \(\theta_v\) and \eqref{eq:right} recover \(V\).

Transport the comparison to conjugate points using the corner
transports of \cite[\S5]{DR} and \cite[Lem.~4.8.6]{DS}.
Two choices of transport differ by a return. Such a return
acts by conjugation by a homogeneous unit and hence acts trivially
on simple classes, on either side. This proves that \(\Psi_\fs\)
and its inverse are well defined on \eqref{eq:extended}.
The equality of projections in \eqref{eq:lower} follows directly.

Every relevant support Levi is represented among the marked
rational Levis by the rigid fibre description in
Section~\ref{sec:norm} and \cite[Prop.~5.2.4 and Thm.~5.2.5]{DS}.
Theorem~\ref{thm:orbits} pairs their inertial indices bijectively.
If \(M=J\), both stabilizers are trivial and the two classifications
can be taken to be the identity on the inducing orbits. We then
obtain exactly \(\ell_J\).
\end{proof}

\begin{remark}[Choice of the labels]
For fixed inducing data and bases, the possible rescalings
\(\lambda_v\) form a torsor under
\(\Hom(K_v,\C^\times)\). A change acts on right labels by
the corresponding inverse character in \eqref{eq:right}.
This ambiguity is distinct from changing the internal cochain,
which can change the obstruction itself by \eqref{eq:ratio}.

The comparison on non-singular blocks in Appendix~\ref{sec:ns}
uses its own source parametrization \(b_\fs^{\cmp}\), with
projection \(q_{\rm p}^{0,\cmp}\) given by \eqref{eq:g-real-projection}.
It uses \(b^\vee_{\sdual}\) on the series paired with \(\fs\) by
\(F_M\). Proposition~\ref{prop:sx} constructs the resulting bijection
of simple labels independently of the rescalings in \eqref{eq:right}.
\end{remark}

\subsection{Parameter removal and temperedness}\label{sec:tempered}

\begin{proposition}\label{prop:tempered}
One can choose \(b_\fs\) so that \(q_{\rm p}^0(\pi)\) is a unitary
orbit exactly when \(\pi\) is tempered. With this choice every
matching in Proposition~\ref{prop:lower} satisfies
\[
 \pi\text{ is tempered}\quad\Longleftrightarrow\quad
 \ell^0_\fs(\pi)\text{ has bounded Weil part}.
\]
\end{proposition}

\begin{proof}
Choose a unitary origin \(\tau\) of the inducing orbit. We use the
algebras \(B_\epsilon\) and the reductions of \cite[\S6]{DR}, with
one change on simple modules. In the positive graded presentation
of each connected factor \(H\) use
\[
             \Theta^\circ=\zeta'_H
          \qquad\text{in place of \cite[(6.40)]{DR}} .
\]
Thus we omit both Iwahori--Matsumoto involutions. We keep the
root rescalings and the sign change for negative parameters at
both ends. These fix the polynomial coordinates.

\newpart{The real exponent.}
After reduction at a unitary point \(u\), write the real Langlands
datum of a connected simple as \((P,\sigma,\lambda)\), with
\(\sigma\) tempered on the semisimple Levi and \(\lambda\) including
the independent real central coordinate. Let \(W'\) be the Weyl group of the subsystem with nonzero parameters and \(W'_P\) its parabolic subgroup.
By \cite[Thm.~6.2, Lem.~6.6 and Prop.~6.10]{SolSurvey}, replace the
Langlands quotient by
\[
 \Ind_{\mathcal O(\mathfrak t)\rtimes W'_P}
      ^{\mathcal O(\mathfrak t)\rtimes W'}
      \bigl(\C_\lambda\otimes\zeta_{H_P}(\sigma)\bigr).
\]
Here \(\mathfrak t\) is the space of polynomial characters and the finite type is
the distinguished constituent of \(\sigma|_{W'_P}\). The geometric
realizations in \cite[\S6.3]{DR} give the required parameter
hypothesis also in type \(F_4\). Since \(W'_\lambda=W'_P\), this is
simple. The inverse recovers the dominant \(\lambda\), then \(\sigma\)
and its Langlands quotient. The output orbit in the neutral torus
is represented by \(u\exp\lambda\). In particular it is unitary
exactly when \(\lambda=0\).

\newpart{Descent.}
We verify equivariance for the full action in \cite[\S\S6.4--6.5]{DR}. On a
tempered module with real central
character the distinguished finite type has multiplicity one.
Uniqueness of the triangular bijection makes it equivariant for
based automorphisms. Restriction to its isotypic space therefore
preserves products of intertwiners. For a general datum the
stabilizer fixes \(P,\lambda\) and the class of \(\sigma\).
Induce the intertwiners of \(\sigma\) and pass to the unique
quotient at the positive endpoint. At zero induce their restrictions.
The two systems have identical multipliers.

This argument applies in the finite central extension used for the
enlarged lattice, before taking the averaging corner. Indeed for
nested local complements \(E_0\triangleleft E\), apply restriction
also to the \(E_0\)-operators on the inducing module, retaining the
Clifford multiplicity space. If a connected constituent moves,
transport the distinguished space to each translate and take the
direct sum on the inducing data before inducing at either end.
For lifts \(r_g\) of returning quotient degrees the identity
\[
 T_gT_h=c(g,h)\,R(r_gr_hr_{gh}^{-1})T_{gh}
\]
retains the actual \(E_0\)-operator \(R(r_gr_hr_{gh}^{-1})\).
This preserves the prescribed character of the finite central
extension and the quotient multiplier. The covering corner in \cite[\S6.4]{DR}
identifies the same nonzero root data and residual units at each end.
The units \(n_{\ell_g}\) correcting the action \(\eta\) there
satisfy \(n_{\ell_g}\eta_g(n_{\ell_h})=n_{\ell_{gh}}\) at each
endpoint. Multiplying the intertwiners by these units and restricting
to the averaging corner leaves their multiplier unchanged. The
central defects evaluate identically since the independent toral
character is retained. Thus the Clifford assembly of \cite[\S6.5]{DR} applies,
including elements moving the special vertex.

\newpart{The unitary locus.}
Use the involution of \cite[Props.~3.11.6--7]{AFMOS} and rescale
the length-zero units \(u\) so that \(u^*u=1\), possible since the support
relations make \(u^*u\) a positive scalar. With compact volume one, the
normalized trace is the coefficient of the identity. In the notation
of Proposition~\ref{prop:pcorner}, \(T_n^*T_n=d_q(\bar n)^2\,1\).
Indeed \(T_n^*T_n\) is scalar by Schur's lemma.
Let \(f_{\bar n}\) be the support function for \(\bar n\). Writing
\(\operatorname{Tr}_0\) for the normalized Hecke trace, the affine basis norm gives
\[
 d_q(\bar n)^2=\operatorname{Tr}_0(f_{\bar n}^*f_{\bar n})
      =(\dim\delta)^{-1}\tr(T_n^*T_n),
\]
since the inverse square root of the double-coset index in
\cite[Lem.~3.5.26]{AFMOS} cancels the coset count after squaring. Thus \(d_q(\bar h)R_h\) is unitary on
\(\Hom_K(\delta,\tau)\). Hence the central translations \(z_c\) are unitary
multiples of normalized support units. The neutral algebra has its
standard trace and involution, and the translation
\(\xi_\tau\) in \cite[(6.17)--(6.18)]{DR} is unitary. Since the lattice
\(X\) there has finite index in \(X^\fs\), the point \(v\) is
unitary exactly when \(r_\tau(v)=\xi_\tau\cdot(v/\tau)|_X\) is.

By \cite[Thm.~B]{BHK} temperedness is equivalent to extension of
the type module to the reduced \(C^*\)-algebra. This can be tested
on any one neutral constituent. Indeed, with
\(A=\C[\Lambda_c]\otimes\mathcal H(W_{\rm aff},q)\) and
\(Q=\Omega/\Lambda_c\) as in \cite[\S6.3]{DR}, the trace gives
\(L^2(B_1)=\bigoplus_{g\in Q}u_g L^2(A)\) with unitary lifts.
Left multiplication embeds \(C_r^*(B_1)\) in
\(M_{|Q|}(C_r^*(A))\) and is isometric on \(A\).
Evaluating this matrix representation at a reduced constituent
\(V\) gives \(B_1\otimes_A V\), which surjects onto the given
simple. The converse follows by restriction.

For \(A\) the reduced simples are tempered by affine Plancherel
and every tempered simple is reduced
\cite[Thm.~3.2.2 and \S3.3]{SolPl}. Graded reduction preserves
temperedness \cite[Lem.~3.33]{SolSurvey}. In separating the zero
parameters, the dominant chamber for the nonzero subsystem is
the union of translates of the original chamber by the subgroup
generated by zero-parameter simple reflections. Indeed these
reflections preserve the positive nonzero roots and can make a
point dominant for the zero simple roots. They permute the weights
by the cross relations, so the inequalities testing temperedness
are equivalent. The remaining complement permutes the connected
constituents transitively and preserves the new chamber.
The sign change fixes weights. Now
\cite[Cor.~6.8(c)]{SolSurvey} gives the criterion \(\lambda=0\)
for the original representation.

Finally a supercuspidal representation is unitary exactly when its
central character is unitary. For its discrete inducing parameter
the hyperbolic part of Frobenius centralizes the parameter, since
a power centralizes the finite inertia image. By discreteness it
lies in the connected fixed centre, where the central character
detects it by the isogeny on split central directions. Apply
Theorem~\ref{thm:orbits}\textup{(i)} and \eqref{eq:lower}, since
unnormalized Springer induction retains the Weil part.
\end{proof}

\newpart{The split rank-one test.}
In the Iwahori block of \(\mathrm{SL}_2\) put \(k=\log q\).
The element \(q^{-1}T_0T_1\) has eigenvalues \(q,q^{-1}\) on
\(\mathbf1,\mathrm{St}\), respectively. In \(Xs+sX=2k\) these give
\((X,s)=(k,1),(-k,-1)\). The first has Langlands exponent \(k\)
and the second is tempered. Hence
\[
 q_{\rm p}^0(\mathbf1)=[q],\qquad q_{\rm p}^0(\mathrm{St})=[1].
\]
At \([q]\) the dual centralizer is a torus. At \([1]\) choose the
sign of the lift in \eqref{eq:right} so that Steinberg selects the
regular unipotent orbit. This is possible since the nontrivial character
of \(C_2\) interchanges the two Springer labels. The same calculation
applies to the first factor after taking the product with
\(\mathrm{SL}_1(D)\) for a quaternion division algebra \(D/F\),
carrying the trivial representation. Its full type contributes
only \(\C\) to the Hecke algebra.
Conjugating the removal by the two involutions would interchange
the base orbits themselves.

\section{Wild reduction and the marked blocks}\label{sec:wild}

\subsection{The rigid fibres of a wild restriction}
Use one representative \(\omega:\pf\to\wh G\) per extendible
wild class with Levi centralizer \(\wh H=C_{\wh G}(\omega)\).
Choose the quasi-split reference $H^*$ with dual $\wh H=C_{\wh G}(\omega)$
and a marked embedding $j_\omega:H^*\to G^*$ as in
\cite[Props.~2.1.5 and 2.2.3]{DF} and \cite[\S21]{Seed}. By
\cite[Lemma 2.2.5(i)]{DF} choose a section $\sigma_\omega$ preserving the
chosen pinning of $\wh H$ and restricting to $u\mapsto(\omega(u),u)$ on
$P_F$. The tame splitting of \cite[Lemma 2.2.4]{DF} restricts to
$u\mapsto(1,u)$. The ratio of the two sections is a central cocycle
for the pinned action.
Write \(H^*_\omega=H^*\) when the index is needed. Use the whole rigid fibre
\[
 \mathcal F_\omega(z)=
 \{\eta\in H^1(u\to W,Z\to H^*):j_{\omega,*}\eta=[z]\}.
\]
Here the band means the inverse image of \(Z\) in the marking.
Fix \(\eta\) and write \(H=H_{\omega,\eta}\), realized as the
twisted Levi in \(G\) given by this embedding class. Write
\(J_\omega(h,w)=h\sigma_\omega(w)\) for the parameter map and
\(\mathsf E_{\omega,\eta}\) for the equivalence of
\cite{DF} from the depth-zero category of \(H(F)\) to this wild
summand. For Theorem~\ref{thm:A} make the choices of
\cite[\S21]{Seed} on the summands meeting the supercuspidal
locus. For the comparison in \eqref{eq:ns-comparison},
Proposition~\ref{prop:packet-comparison} specifies compatible
choices in the exhaustion range. For trivial wild inertia the
reductions can be the identities.

When using \cite[\S\S2.2.6, 2.3.3, 2.4.5]{DF} we index the wild classes by
the character correspondence with the reciprocity convention of Section~\ref{sec:norm}.
In geometric coordinates the label of the same character is inverted
in the dual torus. This applies on wild units as well. Inverting the
given toral wild homomorphism and the associated central cocycles
preserves their centralizers, ramification jumps and rational
Levi-centre embeddings. With the change of reciprocity it leaves the
characters of the rational groups unchanged. The convention for
the rigid pairing is a separate choice, treated in
Appendix~\ref{sec:ns} for the whole tower.

The pinned action on \(\wh H\) is induced by \(\sigma_\omega\).
The preimage of \(\wh H\) in \(\wh{G^*/Z}\) is the common
cover \(\wh{H^*/Z}\) in this marking. Indeed its root datum
is that of the inverse-image Levi, and lifts of the action
through a central isogeny on a connected group are unique.
The lower groups split tamely because wild inertia acts
trivially on their based root data, and the underlying inner
twists split after an unramified extension as in \cite[\S21]{Seed}.
For brevity put \(L_\omega=\wh H\), and denote the set of
simple objects of the essentially tame category of \(G(F)\)
by \(\Irr^{\rm et}(G(F))\). We identify it with the locus of
tame supercuspidal support in Proposition~\ref{prop:tamesupport}.

\begin{proposition}[The two decompositions]\label{prop:slices}
There are bijections
\begin{align}
 \coprod_{[\omega]}\coprod_{\eta\in\mathcal F_\omega(z)}
       \Irr_0(H_{\omega,\eta}(F))
 &\ \xrightarrow[\sim]{\coprod\,\E_{\omega,\eta}}\
       \Irr^{\rm et}(G(F)),\label{eq:reps}\\
 \coprod_{[\omega]}\coprod_{\eta\in\mathcal F_\omega(z)}
       \Phi^{+,Z}_0(H^*_\omega;\chi_\eta)
 &\ \xrightarrow[\sim]{\coprod\,J_{\omega,*}}\
       \Phi^{+,Z}_{\tame}(G^*;\chi_z).\label{eq:pars}
\end{align}
Both maps carry whole blocks to whole blocks. In \eqref{eq:pars}
the enhancement is kept on exactly the same group.
\end{proposition}
\begin{proof}
For the first line put $S=Z(H^*_\omega)^\circ$. An embedding of $S$
in the prescribed class is $\xi\Ad(g)j_\omega|_S$. It is rational
precisely when, for $e$ over $\gamma$ in the rigid gerbe,
\[
 g^{-1}z(e)\gamma(g)\in C_{G^*}(j_\omega(S))=j_\omega(H^*_\omega).
\]
Applying $j_\omega^{-1}$ gives a cocycle in the required fibre.
Right multiplication by $j_\omega(h)$ changes it by a coboundary,
and left multiplication by a rational point of the twist leaves it
unchanged. Conversely the fibre equation supplies $g$, and two
choices for a fixed cocycle differ on the left by a rational point.
This also identifies the rational centralizer with $H_{\omega,\eta}$.
The fibre thus parametrizes conjugacy classes of marked embeddings.

By \cite[Prop.~2.2.3]{DF} this rational realizability is the relevance
test for the wild datum. Apply \cite[Main result, Take~2, (i)--(ii),
\S2.8]{DF} on these indices. The summands are orthogonal and their
sum is the essentially tame category. Over $\C$ they are
products of whole Bernstein blocks by \cite[\S21]{Seed}.
For the chosen equivalence the generator calculation in
Proposition~\ref{prop:df} below also gives this directly.
The same holds for the depth-zero categories. A category equivalence
identifies the centres and their primitive idempotents, hence matches
the factors. Passage to simples proves \eqref{eq:reps}.

For \eqref{eq:pars} arrange the actual restriction to be $\omega$.
Then $\varphi(w)\sigma_\omega(w)^{-1}\in L_\omega$ by conjugation
on wild inertia, and the Deligne group lies in $L_\omega$ too.
Thus $\lambda=J_\omega^{-1}\varphi$ has depth zero. This operation
preserves and reflects Frobenius semisimplicity. After a power killing
the two finite pinned actions, the coefficient of the section belongs
to $C_{\wh G}(L_\omega)=Z(L_\omega)$, so it is central semisimple in
$L_\omega$. Inertia is finite in both directions. Conjugators preserving
the actual restriction lie in $L_\omega$. In particular, for the
Weil parts and for the full parameters respectively,
\[
 C_{\wh G}(\varphi|_{\W})=C_{L_\omega}(\lambda|_{\W}),\qquad
 C_{\wh G}(\varphi)=C_{L_\omega}(\lambda).
\]
Their full inverse images, identity components and component groups
are equal. The central subgroup over $Z(L_\omega)^{\W}$ acts on the
enhancement through a single character. By rigid duality this gives
one $\eta$, and its restriction to the ambient relevance group says
$j_{\omega,*}\eta=[z]$. The map on relevance groups here comes from
the marked tori and their Weyl-invariant central subgroups, as in
\cite[\S12]{DR}. The reverse construction composes with $J_\omega$.

For the assertion on blocks, take quasi-cuspidal support in the common
covered Weil centralizer. The pair and its induction object are
identical. If $A$ is the connected central torus defining the
supporting Levi there, the two supporting $L$-Levis are obtained by
centralizing $A$ in the respective $L$-groups, using its image
downstairs. Their connected dual groups satisfy
$\wh M^0=L_\omega\cap\wh M$. The connected fixed centres of
$\wh M^0$ and $\wh M$ agree. Indeed the former centralizes the
cuspidal Weil and Deligne data in $\wh M$, hence lies in the latter
by discreteness in $\wh M$. The reverse inclusion follows since a
fixed central torus of $\wh M$ centralizes $\omega$ and is central
in $\wh M^0$. The connected unramified twist map is therefore an
isogeny by averaging on Lie algebras. Conjugacy with a twist on the
upper side is reflected downstairs, since a conjugator between such
representatives centralizes $\omega$. This identifies the effective
orbits and all their returns, as in \cite[\S\S11--12]{DR}. For this fixed wild
datum the section can equivalently be expressed
by its full central ratio relative to a tame splitting. The same induction object
identifies the entire series at each orbit point. This proves the
assertion for unnormalized support, which gives the same inertial
classes as normalized support \cite[\S\S4.6--4.8, 5.2]{DS}.
\end{proof}

\subsection{Transport in a marked pair of reductions}

Write \(M\subset G\) and \(M^0\subset H\) for the supporting
parabolic Levis at the two levels. Use the marked source
reduction \(\Sigma\) of \cite[\S7]{DR} and the dual reduction
\(\mathcal D\) of \cite[\S\S10--12]{DR}. First work with a single
pair whose lower groups, rigid form and supporting Levis agree.
Let \(\tau_0\) be the lower representation matched to \(\tau\)
by the Levi type equivalence, with the restriction of the
\emph{ambient} Fintzen--Kaletha--Spice character. Put
\(t_0=\ell_{M^0}(\tau_0)\) and take \(t\) to be its image under
the chosen Weil section. Use \(F_0,\iota_0\) for the comparison
of Section~\ref{sec:orbits} on these lower supports.
The only inputs from the lower correspondence used in this transport
are the equivariant isomorphism of inducing orbits and the
identification of normalizers. Thus on
the non-singular lower blocks in Appendix~\ref{sec:ns} one takes
\(t_0=F_{M^0}(\tau_0)\) and uses the restriction of \(F_{M^0}\)
to the inducing orbit in place of \(F_0\).

The vertical comparisons are
\[
\begin{array}{lll}
 f_\Sigma(x\tau)=r_p(x)\tau_0,
  & r_p(x)=x|_{M^0(F)}, &
    \iota_\Sigma:W^{\fs}\xrightarrow{\sim}W^{\fs_0},\\[2pt]
 f^\vee_{\mathcal D}(u t)=r_\vee(u)t_0,
  & r_\vee:U_{M^\vee}\to U_{(M^0)^\vee}, &
    \iota^\vee_{\mathcal D}:W^{\sdual}\xrightarrow{\sim}W^{\fs_0^\vee}.
\end{array}
\]
On the source the common type normalizer exhausts the two
inertial normalizers. Its Levi subgroup is the kernel in each
case \cite[\S7, Orbit and symmetry comparison]{DR}. On the
target a conjugator between two members of the upper orbit,
after adjustment in the supporting Levi, centralizes the
\emph{actual} wild restriction. It belongs to the lower dual
group. Intersecting the upper supporting dual Levi with this
group gives the lower supporting Levi. Conversely a lower
normalizer preserves the fixed connected centre defining the
upper Levi. These assertions give the quotient isomorphism
of \cite[Props.~11.1--11.2]{DR}, with the enhancement retained.

\begin{proposition}[Integral transport]\label{prop:transport}
For these matched data the isomorphisms in \eqref{eq:XW} are
\begin{align}
 F_{\fs}&=(f^\vee_{\mathcal D})^{-1}F_0 f_\Sigma,
        &\iota_{\fs}&=(\iota^\vee_{\mathcal D})^{-1}\iota_0\iota_\Sigma,
        \label{eq:up}\\
 X^{\fs}&\longrightarrow X^{\sdual},
        &\lambda&\longmapsto(F_{\fs}^{-1})^*\lambda
                     \pmod{\C^\times} .\label{eq:pull}
\end{align}
Under compatible root data the two raw restriction maps agree,
and the upper comparisons identify the same self-twist subgroups
and the same inertial subgroups in the common ambient groups.
\end{proposition}
\begin{proof}
The two vertical theorems identify the effective torsors
algebraically, including translations. Composition gives
\eqref{eq:up}. Taking units modulo constants gives
\eqref{eq:pull}, with the inverse because of contravariance.

For the integral assertion first observe that the raw maps
are isogenies. On the dual side this is the invariant-centre
lemma and \cite[Prop.~11.1]{DR}. On the rational side, the
restriction induces an isomorphism on effective orbits and
the two self-twist groups are finite. Thus its kernel is finite
and its image, a subtorus whose finitely many translates cover
the lower torus, is the whole torus. In particular
\begin{equation}\label{eq:vertical}
\begin{aligned}
 1&\longrightarrow\ker r_p\longrightarrow S_\tau
        \xrightarrow{r_p}S_{\tau_0}\longrightarrow1,\\
 1&\longrightarrow\ker r_\vee\longrightarrow S_t
        \xrightarrow{r_\vee}S_{t_0}\longrightarrow1 .
\end{aligned}
\end{equation}
Indeed the stabilizers upstairs are precisely the inverse images
of the lower ones, by the twist formulas and injectivity of
the respective orbit maps.

With compatible markings, \(r_p\) and \(r_\vee\) correspond under
unramified duality. To see this, test their differentials on
the one-parameter families \(|\chi|^s\) for rational algebraic
characters \(\chi\) of \(M\). These span the tangent space.
The dual central cocharacter of \(\chi\), viewed in the centre
of the lower dual Levi, is that of \(\chi|_{M^0}\) by restriction
to a common marked maximal torus. Corrections by the upper Levi
Weyl group fix this cocharacter. This proves equality of the
differentials in the same reciprocity convention, hence of the
homomorphisms of connected complex tori. Now \eqref{eq:vertical}
and the lower equality give equality of the upper self-twists.

Finally, under the common ambient identification, the elements
identified by \(\iota_{\fs}\) have the same linear action on
the tangent space by \eqref{eq:up} and agreement of the raw maps.
This action is faithful. On the rational side the split connected
centre \(A_M\) has centralizer \(M\), and rational characters
span its rational dual up to isogeny. The analogous dual
centralizer assertion is the Levi envelope calculation.
Thus the two elements coincide in the common normalizer.
Since the two restriction maps agree, \eqref{eq:up} sends
\(x\tau\) to \(z_x t\). Equivariance now gives
\eqref{eq:iff} in the upper Levi for \(a\) in the inertial
subgroup, and outside it both tests fail. Thus the orbit
bijection extends by transport to all conjugate supports
independently of the transporter on isomorphism classes.
\end{proof}

\begin{remark}[Self-twists and the effective lattice]
For the unramified quadratic induction in \cite[Ex.~16.3]{DR},
\(r(z)=z^2\), the lower self-twist group is trivial, and the
upper one is \(\mu_2\). Pullback identifies \(\mathbb Z\)
downstairs with \(2\mathbb Z\) upstairs. This is an isomorphism
of the effective lattices, even though the map between the
raw lattices has index two.
\end{remark}

\subsection{One equivalence for a whole wild summand}\label{sec:choosewild}
To apply Proposition~\ref{prop:transport} we must mark the
corresponding blocks. We do this by comparing the compact
generators under the equivalence \(\E_{\omega,\eta}\).

\begin{proposition}[The compact generator and the marked block]
\label{prop:df}
One can fix the above equivalence on the summand so that for
each depth-zero block of \(H(F)\) a matched pair of types of
\cite[\S4.1]{AFMO} realizes its image block. The restriction to
the supporting Levi uses the ambient quadratic twist.
\end{proposition}
\begin{proof}
Fix the Dat--Fintzen tower \(H=G^0\subset\cdots\subset G^d=G\),
characters and building embeddings for the summand.
Take a Heisenberg--Weil coefficient system constructed by
\cite[\S3.7]{DF}. The same system works at every point used below. Indeed
\cite[Prop.~3.7.10]{DF} gives the twisted Heisenberg--Weil
representation at each facet, and
\cite[Rem.~3.6.9 and Cor.~3.6.10]{DF} identify its complex model
with the twisted construction of \cite{AFMO} for these characters.
We use this system on every block in the summand.

For a depth-zero support \((M^0,\tau_0)\) in \(H\) let \(A_0\)
be the maximal split torus in \(Z(M^0)\), and put
\[
                 M^i=C_{G^i}(A_0),\qquad M=M^d .
\]
The split central torus of each \(M^i\) is \(A_0\). Indeed
\(A_0\) is central there, and every central torus of \(M^i\)
lies in \(M^0\) since it centralizes a common absolute maximal
torus. Thus the required ellipticity holds. Use a vertex for
\(\tau_0\) and a compact type on the full compact point
stabilizer in \(M^0(F)\), with cuspidal connected restriction.
This gives the single-block input of \cite[\S4.1.1]{DF} and
\cite[\S\S3, 7]{DR}.

For the building diagram use the common apartments and the
fixed horizontal twisted Levi embeddings. The embeddings of
the \(M^i\) may be taken compatibly by restriction to the
apartments for their centralizer buildings. In the usual
description of a Levi building in an enlarged building, the
image is the union of apartments for maximal split tori
containing \(A_0\). A maximal split torus of \(G^i\)
containing \(A_0\) is contained in \(M^i\), and its extension
in \(G^{i+1}\) still contains \(A_0\). This gives the commutative
diagram. Translate the images of the vertex in the \(G^i\)
jointly by \(v\in X_*(A_0)\otimes\mathbb R\), as in
\cite[\S\S3.5--3.6]{KY}. These translations respect the fixed
horizontal maps. At levels \(0,r_0/2,\ldots,r_{d-1}/2\) each
excluded affine root outside \(M^i\) restricts nontrivially to
this space. Avoiding the locally finite families of proper
hyperplanes gives a generic point \(x\) with the same compact
Levi datum.

The jumps and characters in \cite[\S\S2.3.4, 2.4.5 and
Lem.~2.5.7]{DF} supply the positive-depth data. At the last
step use the trivial final character when the last depths
coincide, and retain the terminal character when the depth
increases, as in \cite[Rem.~3.6.9]{DF}. A purely central
positive-depth datum is just the terminal twist. This gives
the type pair \((K_x^0,\rho_x^0)\), \((K_x,\rho_x)\) of
\cite[Def.~4.1.1 and (4.1.2)--(4.1.3)]{AFMO}. The
depth-zero type belongs to the chosen lower block.

We give the generator calculation of \cite[proof of
Cor.~4.1.2]{DF} in this direction. Let \(\bar x\) be the
corresponding point in the reduced ambient building. Write
\(B=G_{\iota,\bar x}\) for the stabilizer used in that paper,
\(P=K^\dagger_{\iota,\bar x}\), \(D=BP\), and \(\mathcal W_x\)
for the value of the chosen coefficient system. Thus
\[
 K_x^0\subset B,\qquad K_x=K_x^0 P,\qquad
 \rho_x=\mathcal W_x|_{K_x}\otimes\operatorname{inf}\rho_x^0 .
\]
The last identity uses the twisted construction on the
\emph{ambient} tower. Restriction from \(B\) to \(K_x^0\)
uses the same Heisenberg representation, symplectic action
and quadratic character. In particular the corresponding
Levi type uses the restriction specified in
\cite[Rem.~4.1.5 and Lem.~4.1.6]{AFMO}.

Put \(\rho=\CInd_{K_x^0}^{B}\rho_x^0\). It is trivial on the
lower positive radical, since that radical is normal in \(B\),
contained in \(K_x^0\), and killed by \(\rho_x^0\). The quotient
\(D/P=B/(B\cap P)\) identifies its inflation with
\(\CInd_{K_x}^{D}\operatorname{inf}\rho_x^0\). Induction in
stages, \cite[Cor.~3.4.14]{DF}, and the tensor identity give
\begin{align}
 \mathsf E_{\omega,\eta}
    \bigl(\CInd_{K_x^0}^{H(F)}\rho_x^0\bigr)
   &\simeq \CInd_D^{G(F)}
         (\mathcal W_x\otimes\operatorname{inf}\rho)\notag\\
   &\simeq \CInd_{K_x}^{G(F)}
          (\mathcal W_x|_{K_x}\otimes\operatorname{inf}\rho_x^0)
     \simeq \CInd_{K_x}^{G(F)}\rho_x .
       \label{eq:compact-generator}
\end{align}
The argument allows \(B\) to be noncompact. Both compact
generators determine single Bernstein blocks, so
\eqref{eq:compact-generator} identifies the image block.

It remains to identify the upper supporting Levi with \(M\).
The equivariant compact Levi algebra comparison of
\cite[\S7]{DR} applies before the choice of an upper simple.
The centre of the lower Levi algebra is a Laurent ring of
dimension \(\dim A_0\). Therefore the finite set of upper
Levi blocks selected by the Levi type has a single member,
since a nontrivial product would have a central idempotent.
Its centre has dimension \(\dim A_0=\dim A_M\), so its
supporting Levi in \(M\) is all of \(M\). A proper parabolic
Levi would have larger split central rank. Taking the image
of \(\tau_0\) by the inverse Levi equivalence now supplies
\(\tau\). The cover property gives \([M,\tau]_G\) as the
ambient block. This is the matched base point convention of
\cite[\S7, Orbit and symmetry comparison]{DR}.
\end{proof}

\begin{proof}[Conclusion of Theorem~\ref{thm:orbits}\textup{(ii)}]
Apply Proposition~\ref{prop:df} on each summand. The dual
construction in Proposition~\ref{prop:slices} uses the same
supporting torus. More explicitly, for \(M^0\subset H\) put
\(A_0=A_{M^0}\) and \(A^\vee_0=(Z(\wh M^0)^{W_F})^\circ\).
The upper supporting groups are \(C_G(A_0)\) on the rational
side and \(C_{{}^LG^*}(A^\vee_0)\) on the dual side.
The marking identifies their root subsystems. On a common
marked torus take a positive definite form invariant under the
absolute Weyl group and the finite based action. It identifies
the real central directions and their duals, sending root lines
to coroot lines. The two centralizer tests thus impose the
same vanishing conditions. This is the supporting torus argument
of \cite[\S13]{DR}. The lower block indices match by
Section~\ref{sec:orbits}, and Proposition~\ref{prop:transport}
now applies to the image blocks. Proposition~\ref{prop:slices}
gives all the indicated summands, including those for nonelliptic
\(\omega\).
\end{proof}
\begin{remark}
The argument at \eqref{eq:compact-generator} identifies a
block and supplies a marking for its orbit comparison. Agreement on individual
simple labels with a functor defined by
another support-preserving Hecke algebra map would require comparing
the two maps on morphisms. When a full marked
quotient-character tower is given, the comparison with its
specified Galois reduction uses \cite[\S13]{DR} in the range
there.
\end{remark}

\section{Tame supercuspidal support and proof of Theorem A}
\label{sec:global}

\begin{proposition}[The range on both sides]\label{prop:tamesupport}
A Bernstein block of \(G(F)\) belongs to the essentially tame
category if and only if its inducing supercuspidal representation
belongs to the essentially tame category of its supporting Levi.
On the parameter side the Levi centralizer test for the wild
restriction is equivalent to the same test in the supporting
dual Levi.
\end{proposition}

\begin{proof}
The non-torsion-prime hypotheses pass to a parabolic Levi and
its dual. Indeed the derived fundamental group of a Levi injects
into that of the ambient group, since the intersection of the
ambient coroot lattice with the Levi coroot span is the Levi
coroot lattice. Good primes remain good for the Levi subsystem.

Let \(\tau\) be a supercuspidal of \(M(F)\) in the summand
indexed by \((\omega_M,I_M)\) of \cite{DF}. Here \(I_M\)
denotes a rational conjugacy class of embeddings of the connected
central torus attached to the wild datum. The image of \(\omega_M\)
is abelian since its centralizer in \(\wh M\) is a Levi. Compose
with the dual Levi embedding to obtain \(\omega\). Its image
is again abelian, so \(C_{\wh G}(\omega)\) is a Levi by
\cite[Lem.~2.2.9(iii)]{DF}. The embedding class \(I_M\)
induces a class \(I\) for \(G\) by \cite[\S2.8.7]{DF}.
All ordinary unramified twists of \(\tau\) belong to the same
summand, since the defining pro-\(p\) characters are unchanged.
Theorem~2.8.7(i) of \cite{DF} puts their parabolic inductions
in the summand indexed by \((\omega,I)\). This also holds for
normalized induction since the modulus correction is unramified.
The summand is a Serre subcategory, hence contains every member
of \([M,\tau]_G\).

Conversely take a block in the summand \((\omega,I)\) and use
the marking of Proposition~\ref{prop:df}. Write
\(\iota:S_\omega\hookrightarrow G\) for the chosen embedding
with \(S_\omega=Z(H^*_\omega)^\circ\).
We explain how the marking produces the corresponding Levi pair
in \cite[\S2.8.7]{DF}. The upper dual supporting Levi is obtained by
centralizing \(A^\vee_0\), and the image of the lower \(L\)-Levi
under \(J_\omega\) lies in this centralizer. Thus \(\omega\)
factors through it and extends there by lifting a lower inducing
parameter. Denote the resulting restriction by \(\omega_M\).
Its centralizer in \(\wh M\) is \(\wh M\cap\wh H=\wh M^0\).
In these identifications
\[
 S_\omega\ \longrightarrow\ S_{\omega_M}
 \quad\text{is dual to}\quad
            (\wh M^0)_{\rm ab}\longrightarrow\wh H_{\rm ab}.
\]
The inclusion of the connected centre of \(H^*_\omega\) into
that of the marked lower Levi realizes this map. The rigid
realization of that Levi transports the latter centre to
\(Z(M^0)^\circ\subset M\). This gives an \(F\)-rational embedding
\(\iota_M\) extending \(\iota\), since the inner conjugation used
to realize the Levi fixes the centre of \(H\). On a common
marked absolute torus this embedding is dual to the projection
onto \((\wh M^0)_{\rm ab}\). Hence it belongs to the prescribed
class of Levi-centre embeddings for \(\omega_M\). In particular the
lower groups in these two realizations satisfy \(M^0=H\cap M\).

Use the common point \(x\) of the building diagram in
Proposition~\ref{prop:df}. By \cite[\S2.8.8 and the proof of
Lem.~2.8.9(i)]{DF} one has
\[
 K^+_{\iota_M,x}=M(F)\cap K^+_{\iota,x},\qquad
 \check\omega^+_{\iota_M,x}=
              \check\omega^+_{\iota,x}|_{K^+_{\iota_M,x}},
\]
where \(\check\omega^+_{\iota_M,x}\) denotes the character
attached to \(\omega_M\). The ambient type restricts to
\(K^+_{\iota,x}\) through \(\check\omega^+_{\iota,x}\) by
the Heisenberg construction. Since
\(K^+_{\iota_M,x}\subset K_x\cap M(F)=K_M\), the Levi restriction
of \cite[Lem.~4.1.6]{AFMO} gives the displayed character
on the compact Levi type. The depth-zero factor and the
quadratic twist are trivial on this pro-\(p\) group.
Consequently the idempotent \(e_{\iota_M,x}\) acts nontrivially
on \(\tau\). By irreducibility \(\tau\) belongs to that Levi
summand. This argument uses the character restriction in
the construction of the type and applies without the additional
Weyl-order hypothesis for the Jacquet functor in
\cite[Thm.~2.8.7(ii)]{DF}.

Finally the unnormalized quasi-cuspidal support retains the Weil
part, and the normalizing twist is unramified. In one direction
the abelian image argument above applies. In the other, intersect
the ambient centralizer with the supporting dual Levi. In the
common marking the intersection is the lower supporting Levi,
as in Proposition~\ref{prop:slices}.
\end{proof}

\begin{proof}[Proof of Theorem~\ref{thm:A}]
Propositions~\ref{prop:slices} and~\ref{prop:tamesupport} give
the two disjoint unions indexed by the same pairs \(([\omega],\eta)\).
On the summand with \(H=H_{\omega,\eta}\), take the parameter removal
of Proposition~\ref{prop:tempered} on every lower block. Apply
Proposition~\ref{prop:lower} and set
\begin{equation}\label{eq:global}
 \boxed{\quad\LL_z\big(\E_{\omega,\eta}\pi_0\big)
       =J_{\omega,*}\big(\ell^0_H(\pi_0)\big).\quad}
\end{equation}
For the inverse, conjugate the wild restriction to its chosen
representative. Read \(\eta\) from the character of the full
covered fixed centre of \(\wh H\), divide the Weil part by
\(\sigma_\omega\) and keep the enhancement. Apply
\((\ell^0_H)^{-1}\) and then \(\E_{\omega,\eta}\).
Changing the conjugator acts by \(\wh H\)-conjugacy and leaves
the resulting class unchanged. This proves bijectivity, the
assertion about the wild class and the square \eqref{eq:square}
on every paired block.

For the assertion on supercuspidals, in the marking of
Proposition~\ref{prop:df} the split connected central tori satisfy
\[
 A_G\subset A_H\subset A_0=A_{M^0},\qquad
 M=C_G(A_0),\qquad M^0=C_H(A_0).
\]
Hence \(M=G\) precisely when \(M^0=H\) and \(A_H=A_G\).
On the parameter side the common centralizer and the equality
of split central ranks give the identical discreteness test.
Cuspidality of the local system is tested in the same covered
Weil centralizer. On precisely these blocks the lower map is the
chosen supercuspidal map of \cite{Seed}. With the choices on
these summands fixed as in \cite[\S21]{Seed}, \eqref{eq:global}
therefore restricts to its tame supercuspidal correspondence.

The comparison of inducing orbits and their symmetries is
Theorem~\ref{thm:orbits}. To make the compatibility in (ii)
explicit, write a bar over an orbit isomorphism for the map
induced on the orbit spaces. For a fixed upper block put
\[
 q_{\rm p}=\bar f_\Sigma^{-1}\,q_{\rm p}^0\,\E_{\omega,\eta}^{-1},
 \qquad
 q_\vee=(\bar f^\vee_{\mathcal D})^{-1}\,q_\vee^0\,J_{\omega,*}^{-1}.
\]
Equations \eqref{eq:up}, \eqref{eq:lower} and \eqref{eq:global} give
\begin{equation}\label{eq:projection}
                q_\vee\LL_\fs=\overline F_\fs q_{\rm p}.
\end{equation}
The source projection here is transported from the parameter-one
algebra at depth zero. The target projection is the unnormalized
Springer projection in the common covered Weil centralizer.
All pointwise multiplier comparisons were made at depth zero.
For trivial wild restriction take the identity reductions and apply
Proposition~\ref{prop:tempered} for the assertion on temperedness.

Finally, when \(p\nmid |W_{\rm abs}(G)|\), the essentially tame
category exhausts the smooth representations by
\cite[Main result, Take~2, (iii)]{DF}. Every wild restriction
has Levi centralizer by \cite[Lem.~2.2.9(iv)]{DF}. This proves (iii).
\end{proof}

\begin{corollary}[The fibres over an ordinary parameter]
Fix the choices in Theorem~\ref{thm:A}. For a parameter
\(\varphi\) in the indicated range, the representations on \(G(F)\)
sent to \(\varphi\) after forgetting the enhancement are indexed by
\[
       \{\rho^+\in\Irr S^+_\varphi:
             \rho^+(c)=\chi_z(c)\operatorname{Id}
                        \text{ for all } c\in C_G^Z\},
\]
where \(c\) acts by its image in \(S_\varphi^+\).
\end{corollary}
\begin{proof}
Conjugators fixing the chosen parameter act on its covered
component group by inner automorphisms. Thus passing to enhanced
conjugacy classes imposes no further identification on these
irreducible classes. Apply the inverse in \eqref{eq:global}.
\end{proof}

\paragraph{Character twists and the number of labels.}
Fix the reductions, the two endpoint parametrizations and the
correspondence of inducing orbits used for Theorem~\ref{thm:A}.
At a lower point \(v\) with
\(K_v=1\), the projection in \eqref{eq:projection} determines
the image uniquely. For a cyclic stabilizer of order \(m\) the
two implementing classes are automatically trivial, since a lift
of a generator can be rescaled to have \(m\)-th power one. There
are \(m\) simple labels on each side. The \(m\) choices of that
rescaling act simply transitively on the labels. For instance,
when \(m=2\) changing the sign of the lift interchanges the two
summands.

For a general stabilizer \(L=K_v\), one can count the labels
directly. For a representative \(\xi\) of the common implementing
class, the cardinality of either fibre of the projections over
the matched orbits is
\[
 \#\{[a]\text{ in }L:\ \xi(a,b)=\xi(b,a)
                            \text{ for every }b\in C_L(a)\}.
\]
Indeed conjugation by the homogeneous units preserves the sum
of the lines on a conjugacy class. The invariant subspace of
this sum has dimension one precisely when the centralizer acts
trivially on the line at \(a\), and otherwise has dimension zero.
This computes the dimension of the centre, hence the number of
simple modules by semisimplicity. Inversion of the multiplier
leaves the count unchanged. The graded comparison of
Section~\ref{sec:depthzero} supplies the correspondence of the
individual labels in addition to this count.

\clearpage
\appendix
\renewcommand{\thesection}{\Alph{section}}
\section{An ambient resolution and the marked return group}
\label{sec:resolution}

Appendices~\ref{sec:resolution}--\ref{sec:assembly} give the
geometric and scalar calculations for Sections~\ref{sec:norm}
and~\ref{sec:class}--\ref{sec:actual}. They use the connected
correspondence, the wall calculation and recovery from
\cite[\S\S10--11, 20--21]{Seed}, the genuine pinned operators of
\cite[Prop.~6.2]{JD}, and the adjoint reference and simply
connected equivariance of \cite{Fuj}. In these appendices \(H\)
denotes the unramified unipotent auxiliary group of one seed,
independently of the wild reduction in Section~\ref{sec:wild}.
\subsection{Resolving before passing to a Levi}\label{sec:ambient-res}

Apply \cite[\S10]{Seed} to \(J^*\). Thus, if
\(P_J=\pi_1(J^*)_I\), take a Frobenius permutation lattice
\(P'_J\to P_J\) surjective both on groups and on Frobenius
invariants. On based cocharacter lattices take the fibre
product over \(P_J\), keeping the old coroots with extra coordinate
zero. This gives
\[
 1\longrightarrow T_0\longrightarrow J_1^*
       \longrightarrow J^*\longrightarrow1 .
\]
The kernel is an unramified central torus. Lift the ambient
rigid class and the band as in that section, with
\(Z_1\to Z\) onto. Take the inverse-image Levi \(M_1^*\).
The ambient normalizer fixes \(Z_1\) and \(T_0\) pointwise.
The parabolic occurs on the lifted twist since the adjoint
group and its inner twist have not changed. Applying
Section~\ref{sec:parabolic-fibre} to \((J_1^*,M_1^*,Z_1)\) gives
a unique rigid Levi class above the lifted ambient class, invariant
under \(A\). Its image on \(M^*\) is the original Levi class by the
same uniqueness for \((J^*,M^*,Z)\).

\begin{lemma}\label{lem:res}
Put \(P=\pi_1(M_1^*)_I\), \(P_{\rm old}=\pi_1(M^*)_I\).
Then \(P=P_{\rm old}\times_{P_J}P'_J\) is a Frobenius
permutation lattice, and \(P^f\to P_{\rm old}^f\) is onto.
The inertia coinvariants of the cocharacter lattice of a
maximally unramified marked torus in \(M_1^*\) are free. The
resolution and lifting conclusions of \cite[\S10]{Seed} apply to
this Levi with the chosen ambient enlargement.
\end{lemma}
\begin{proof}
Write \(B\) for the inertia coinvariants of
\(Q_J^\vee/Q_M^\vee\), with \(Q^\vee\) denoting absolute
coroot lattices. This is a permutation lattice on the inertia
orbits of omitted simple coroots. Its map to \(P_{\rm old}\)
is injective by rational exactness and freeness. The same holds
upstairs. Taking inertia differences in the fibre product
produces exactly the old differences with second coordinate
zero, since every old cocharacter lifts. This gives the asserted
fibre product and the exact sequence
\[
               0\to B\to P\to P'_J\to0 .
\]
For each permutation generator of \(P'_J\) its stabilizer in
the finite Frobenius action has vanishing \(H^1\) on \(B\)
by the permutation description and Shapiro. Lift the generator
invariants first and then its translates. This splits the
sequence. Surjectivity on fixed lattices follows directly from
the fibre product. The simple-coroot coinvariants inject as
before with quotient \(P\), proving freeness of the marked
lattice. A maximally unramified marking changes the Frobenius,
keeping the same based inertia action. The parahoric and
centralizer proofs of \cite[\S10]{Seed} use precisely the
unramified kernel, the surjection on fixed lattices and the
surjections on cocharacters before and after the band quotients.
The last two also hold for \(M_1^*\), since the maximal tori
and the ambient bands have not changed.
\end{proof}

Until descent denote the resolved Levi by \(M\), and suppress
the subscript on its band. Use the pinned \(A\)-action on
the quasi-split group with its full rigid transporter extension
\(\widetilde M_z\). Its fibre over \(a\in A\) consists of the
elements \(g a\) fixed under descent twisted by the rigid
cocycle. This makes sense since \(A\) fixes the band pointwise.

\subsection{The common starting datum}

Use the paired realization of \cite[\S11]{Seed}. We give
details on the extra arrows. Write \(Y\) for the absolute
cocharacter lattice of the marked maximal torus \(T\),
\(Y^+=X_*(T/Z)\), \(\sigma\) for pinned inertia and \(I\)
for the inertia group. Use a tame generator with full inertial
element \(\mathfrak t=t\rtimes\sigma\) in the dual group with
finite Weil action. Put
\[
 K=C_{\wh M}(\mathfrak t)^\circ,\qquad
 A_T=\wh T^\sigma,\qquad
 T_+=p_+^{-1}A_T,\qquad
 L=X^*(T_+)=Y^+/(\sigma-1)Y ,
\]
where \(p_+:\wh M^+\to\wh M\) is the dual covering. Thus
\(A_T\) is connected by Lemma~\ref{lem:res}, and
\(Y_I\subset L\) with quotient \(Y^+/Y\).
Keep also the Frobenius coset \(K n\), where \(n\) preserves
a pinning of \(K\) and \(n\mathfrak t n^{-1}=\mathfrak t^q\).
The auxiliary unramified group \(H\) has dual \(K\) with
pinned action \(\Theta=\Ad(n)\). The full parameter has
Frobenius \(h n\), \(h\in K\). The connected unipotent
parameter uses \(h\) and the original Deligne group.

Before choosing its full coefficient, keep the auxiliary rigid
form, vertex and connected cuspidal unipotent label. On the
finite side let \(\mathbf N\) be the connected reductive
quotient at the corresponding vertex and let \(N=\mathbf N(\kk)\).
Keep the rational semisimple label \(s\in\mathbf N^*(\kk)\)
and connected cuspidal unipotent label \(v\) on
\(\mathbf C=C_{\mathbf N^*}(s)^\circ\). This is a packet of
constituents for \(N\), with the finite component orbit of
\(v\) understood. We call this datum before the full coefficient
a seed. Work up to the full fixer, and take the vertex up to
conjugacy. The existence, surjectivity and inversion of the
underlying marked seed correspondence are the orbit lemma and
the proposition starting from a cuspidal parahoric constituent in
\cite[\S\S20--21]{Seed}. We use also the fixed-centre equality
\[
             (Z(K)^\Theta)^\circ=(Z(\wh M)^{W_F})^\circ .
\]
The full covered centre on the auxiliary side is retained.
On the connected cover \((p_+^{-1}K)^\circ\) its character is
the auxiliary one and on the ambient fixed central preimage it
is the original rigid character. Their agreement on the
intersection is the marked rigid torus identity of
\cite[Lem.~11.1]{Seed}.

\paragraph{A chamber chosen after the seed.}
First take a supporting torus as in the seed correspondence.
At the common marked point \(x\) let \(W_y\) denote the local
auxiliary reflection group. It identifies with the Weyl group
of \(\mathbf C\) by \cite[Prop.~11.3]{Seed}. Change the
marking by a local Weyl twist so that the affine descent
preserves a chosen positive half for \(W_y\). This amounts on
the finite dual side to choosing a maximally split torus in
\(\mathbf C\). This torus need not support the unipotent type.
The paired change of \cite[\S11, Paired changes of torus]{Seed}
uses connected parahoric Lang lifting on both sides. It does
not change the vertex, seed, rational series or Frobenius
component. Concretely the correction for a local Weyl element
\(u\) has translation \(x-u x\) in the common apartment.
It has zero ambient and auxiliary Kottwitz degree. The two
new torus cocycles after projection to the auxiliary torus
differ by a unit killed by Lang. The corresponding connected
change of finite dual torus preserves the rational lift of \(s\)
to a regular embedding, by \cite[\S16]{Seed}. We use this chamber in the subsequent
calculations.

Denote the resulting linear Frobenius by \(f\), so that
\(f\sigma f^{-1}=\sigma^q\). Choose the marked torus
representative \(m\in Y^+\) of its rigid class, in the torsion
of
\[
        Y^+/\big((\sigma-1)Y+(f-1)Y\big).
\]
Write \(\mu\) for its image in \(L\), also writing \(\mu\) for
the real image when computing points. We take translations in
the positive Kottwitz convention, using the corresponding sign
for the apartment coordinates. The affine descent
\(\delta=t_\mu f\) fixes \(x\). To see that the integral
representative may be used, the image of the rigid torus class
on \(T/Z\) is the class of the modulo-band cocycle. Over the
completed maximal unramified extension this latter cocycle
can be represented on Frobenius alone. Its Kottwitz value and
the image of \(m\) in \((Y^+)_I\) differ by a Frobenius
difference. Change the reference by a torus point of that
degree and then by an integral point by Lang. We may thus use
any chosen lift of the specified degree for this descent.
The point and both markings change together under this operation.
The full class \(\mu\) is retained for evaluation on \(T_+\),
including points of the covering kernel.

\begin{lemma}[Simultaneous torus representatives]\label{lem:synch}
Let \(q_T:T\to T_H\) be the marked quotient to the auxiliary
unramified torus, with cocharacter map \(Y\to Y_I\), and put
\(Z_H=q_T(Z)\), \(Q=T_H/Z_H\). Let \(m_Q\) be the image of \(m\)
in \(X_*(Q)\). The ambient toral rigid cocycle can be chosen so that
\begin{enumerate}
\item its pushforward to \(T_H\) is the toral rigid cocycle of
\cite[App.~A]{Fuj} for \(m_Q\), at a common sufficiently large level,
\item modulo \(Z\) it is unramified and has Frobenius degree
\([m]\) in \((Y^+)_I\), including its torsion coordinate.
\end{enumerate}
\end{lemma}
\begin{proof}
The map \((Y^+)_I\to X_*(Q)\) becomes an isomorphism over \(\mathbb Q\). We remove
the fixed directions in the
quotient temporarily. Let \(d\) be a multiple of the splitting
degree of \(Q\) such that \(\sum_{i=0}^{d-1}f^i m_Q=0\).
It exists by the toral torsion condition. Let \(U\) be the
unramified torus with lattice
\[
  X_*(U)=\mathbb Z[C_d]\big/\mathbb Z\Big(\sum_{i=0}^{d-1}f^i\Big),
  \qquad v=[1],
\]
where \(C_d\) is generated by Frobenius. The map \(v\mapsto m_Q\)
defines \(U\to Q\), and \(X_*(U)^f=0\). Form
\[
  P'=(T/Z)\times_Q U,\qquad
  V'=(T_H\times_Q U)^\circ,\qquad T'=T\times_{T_H} V'.
\]
Both \(q_T\) and \(\bar q_T:T/Z\to Q\) have connected kernel.
Indeed \(Y\to Y_I\) is onto a free lattice and the second kernel
is the image of the first. Thus \(P'\) and \(T'\) are tori,
and \(V'\to U\) is an isogeny of unramified tori.
The natural map \(T'\to P'\) is an isogeny with kernel \(Z'\)
mapping injectively to \(Z\). To see surjectivity, lift the
\(U\)-coordinate to \(V'\), then adjust a lift in \(T\) by an
element of \(Z\) using \(Z\to Z_H\). The same argument gives
\(Z'\to\ker(V'\to U)\) onto.

The cocharacter \((m,v)\) of \(P'\) has norm zero over a common
splitting extension. For \(m\) this follows from its class being
torsion in the indicated coinvariants, and for \(v\) it is the
defining relation. Take the rigid class for \(Z'\to T'\) represented
by this cocharacter, using the torus form of rigid duality as
in \cite[\S11]{Seed}. It projects to the prescribed class for
\(Z\to T\) and to the class of \(v\) for
\(\ker(V'\to U)\to V'\). Lift a correcting point under
\(T'(\bar F)\to V'(\bar F)\) to make the latter cocycle the
toral one of \cite[App.~A]{Fuj}. Its projection to \(U\) is
unramified of degree \(v\), by the fundamental-class computation
in \cite[Prop.~4.13]{Fuj}. More explicitly, one can use a
fundamental cocycle for the unramified level of degree \(n\)
whose valuation on \(f^i,f^j\), for \(0\le i,j<n\), is
\(\lfloor(i+j)/n\rfloor\). In the cup product at \(f\)
only \(j=n-1\) contributes, giving \(v\) itself.
By functoriality at the same finite
level its image on \(T_H\) is the stated cocycle for \(m_Q\).

Inertia for the ordinary cocycle on \(P'\) now has values in
\(\ker\bar q_T\). Kill it by Steinberg vanishing over \(F^{\rm nr}\),
lifting the correction through \(\ker q_T\to\ker\bar q_T\)
over \(\bar F\). This keeps the cocycle on \(V'\) unchanged.
The resulting Frobenius degree differs from \([(m,v)]\) by
\((f-1)u'\) in \(X_*(P')_I\), by the ordinary torus
coinvariant description. Its projection to \(X_*(U)\) is
exactly \(v\), so the image of \(u'\) is fixed and therefore
zero. By right exactness \(u'\) comes from \(X_*(\ker\bar q_T)_I\).
Realize this correcting degree over \(F^{\rm nr}\) in that kernel
by a norm of a cocharacter on a uniformizer, as in
\eqref{eq:tame-S}, using the inverse if needed. Lift again through
\(\ker q_T\). This changes the degree by the desired Frobenius
difference with no change to the \(V'\)-cocycle. Projection
to \(T\) gives both assertions.
\end{proof}

Use this lemma on the actual rigid torus class after the paired
chamber change. Under the change by \(u\) the translation on
the ordinary auxiliary quotient is the transform of the old
translation by \(u\), plus \(x-u x\), by the paired Lang formula.
The full rigid character on the covering kernel is retained by
taking the new torus class itself. A change of reference between
two choices unramified modulo the band has, modulo the band,
an inertia-fixed correcting point. For degree \(\ell\in(Y^+)_I\)
of this point, take the corresponding coordinates on both
apartments. In the inverse conjugation convention these are
\(x\mapsto x-\ell\) and
\(\lambda_j\mapsto\lambda_j+(w_j-1)\ell\) for a linear return
\(w_j\). The latter difference lies in \(Y_I\) since the
acting degree fixes the band. This follows also by conjugating
the affine actions by the translation. The auxiliary translation
is the projection of the same \(\ell\).
The unit adjustment on the ambient torus for the calculation in
Appendix~\ref{sec:monomials} has zero degree. It can be used on
that side alone, keeping the auxiliary toral cocycle above.

\subsection{Keeping the external degree}\label{sec:external}

Let \(W\) be the absolute Weyl group of the Levi, with
\(W_K=W(K,A_T)\). Define
\[
 \mathcal W=\{w\in W^\sigma\rtimes A:
              w[t]=[t]\text{ in }\wh T/(1-\sigma)\wh T\}.
\]
The based part of an element of this group is retained as a
formal degree even in case of an action kernel. In the notation
\(t_\lambda w\), \(t_\lambda\) denotes translation. Take
\begin{equation}\label{eq:degree-group}
 \left\{t_\lambda w:\ \lambda\in Y_I,\ w\in\mathcal W,\quad
       \lambda+w x-x\in V_M\right\}
       \big/ W_y ,
\end{equation}
where \(V_M\) is the ambient real central space in the
inertia apartment and \(W_y\) acts by the local affine lifts
fixing \(x\). Take the classes fixed under conjugation by
\(\delta\) and returning the connected label. Call this group
\(\Gamma\). The chamber representatives give actual
multiplicative affine maps \(t_{\lambda_j}w_j\), \(j\in\Gamma\),
commuting with \(\delta\). Indeed the local lifts are normal in
the group in \eqref{eq:degree-group} by the wall identification.
Each coset has a unique representative returning the chamber,
and \(\delta\) preserves it as well. Thus
\begin{equation}\label{eq:cross}
 \lambda_{jk}=\lambda_j+w_j\lambda_k,\quad
 (f-1)\lambda_j=(w_j-1)\mu,\quad fw_j=w_jf .
\end{equation}
The last equality holds on the absolute lattice, since the
Weyl difference fixing the invariant apartment is trivial by a
regular invariant interior vector. The middle identity first
holds over the reals. The right side lies in \(Y_I\), since
\(w_j\) fixes the band pointwise and Weyl elements act
trivially on it. Freeness makes this an identity in \(L\).

Put \(D=\gamma(\Gamma)\) with \(\gamma(j)=w_jW_K\), let
\(A_b\) be the image in \(A\), and set
\[
 \Gamma_0=\ker(\Gamma\to A_b),\qquad
 R_0=\ker\gamma,\qquad E=\gamma(\Gamma_0).
\]
Thus \(\Gamma_0/R_0=E\) and \(D/E=A_b\).
Write \(k(j)\in P\) for the image of \(\lambda_j\). On
\(\Gamma_0\) this is a homomorphism to \(P^f\), whereas on
\(\Gamma\) it is crossed with the actual action on \(P\).

\begin{proposition}\label{prop:returns}
The same \(\Gamma\) computes both of the following groups.
\begin{enumerate}
\item On the rational side take the rigid transporter returning
the vertex, together with the finite dual transporter returning
\((s,v)\), modulo the connected parahoric and \(\mathbf C(\kk)\)
in their respective coordinates.
\item On the auxiliary side take the rigid transporters with
components in \(\mathcal W/W_K\) fixed by the adapted
Frobenius and returning the auxiliary rigid seed, modulo its
connected parahoric.
\end{enumerate}
In particular \(A_b\) is the stabilizer of the common seed orbit.
The subgroup \(R_0\) injects by Kottwitz into
\(\pi_1(H)^f\). The kernel of \(k\) on \(\Gamma_0\) is the
internal finite component stabilizer of \(v\).
\end{proposition}

\begin{proof}
Over the completed maximal unramified extension the ambient
normalizer modulo connected torus units has translations \(Y_I\)
and finite Weyl part \(W^\sigma\). A representative of a based
external automorphism has zero translation at the pinned origin.
If the torus is transported by \(g\), use the conjugate of the
entire semidirect product, so the element above \(a\) in that
frame is \(g\,a(g)^{-1}a\). The same observation applies to the
reference auxiliary torus. The stabilizer of the reduced point
is described by displacement in \(V_M\). For fixed ambient
degree and external part its linear parts form one coset of the
local ambient Weyl group. Indeed the quotient of two such
elements belongs to the affine Weyl group and fixes \(x\), hence
is generated by reflections in the walls through \(x\).

Now impose the finite semisimple transporter condition.
Conjugate the image torus back by the connected finite dual
centralizer. By the unit identity \cite[Lem.~11.2]{Seed} the
remaining linear condition is \(w[t]=[t]\). Its ambiguity is
exactly \(W_y\), with local lifts as above. The action on the
chamber identifies the induced action on the connected labels
by the common Coxeter comparison of \cite[Prop.~9.2(i) and
\S11]{Seed}. This argument uses the full coset of the ambient
Weyl group with based coordinate \(a\).

On the dual side a pinned Tits lift of the Weyl coordinate of
\(w\) commutes with pinned inertia. Together with the external
coordinate it admits a torus correction centralizing
\(\mathfrak t\) precisely when \(w[t]=[t]\). The kernel on the
torus is \(A_T\), connected after resolution. Any conjugator
of the inertial element takes \(A_T\) to another maximal torus
of \(K\) and can be corrected by \(K\). It then normalizes
\(\wh T=C_{\wh M}(A_T)\). This proves that the component group
with external coordinates included is \(\mathcal W/W_K\).
Returning the pinning of \(K\) uses an additional connected
correction. A component preserves \(K n\) if and only if it is
fixed by conjugation by \(n\). The action on the corresponding
auxiliary root datum is then defined over the unramified base
field with its Frobenius. On \(H\) the connected affine
normalizer has translation group \(Y_I\) and Weyl group \(W_K\).
It therefore gives the same cosets with the specified component.
Modulo the connected parahoric it suffices to use these
normalizers by the parahoric double-coset argument in
\cite[\S11]{Seed}. Initially one allows central displacement in
the larger real central space \(V_H\) of \(H\).

In both descriptions the affine descent on arrows is
\[
 t_\lambda w\longmapsto
       t_{f\lambda+(1-fwf^{-1})\mu}\,fwf^{-1}.
\]
For the rational description this is conjugation by the actual
descent, including the factor from applying the external action
to the rigid cocycle. Modulo the band, the connecting difference
\(1-w'\), \(w'=fwf^{-1}\), is a genuine morphism from the
quotient torus to the original torus, since \(w'\) fixes the band.
On the auxiliary side this is the same calculation for the
pushed torus class. On the finite dual transporter the dual
Frobenius action can equivalently be read as the inverse on the
linear part. In the chamber coordinates, a fixed linear part
commutes with \(f\). The translation at a given ambient degree
and linear part is unique if it exists, by freeness and the
rational direct sum of central and coroot spaces. The degree
itself transforms by the displayed affine formula, including
the term involving \(\mu\). Thus a rational ambient degree and
a fixed finite transporter component give a fixed affine class,
and conversely. If a class with displacement in \(V_H\) is
fixed, its displacement is \(f\)-fixed. The fixed-centre
equality gives \(V_H^f=V_M^f\), so the two displacement tests
agree on the fixed classes.

For realization, Lang lifting on a connected parahoric solves
the descent equation for a fixed coset, successively on the
residue group and the positive congruence quotients. In a
rigid transporter this uses pointwise fixation of the original
band. The auxiliary band is the image of that band by the
marked torus quotient and is fixed as well. On the finite
side use Lang in \(\mathbf C\) for the remaining rational
transporter component. In particular the equations already
enforce the rigid test. Alternatively, on the auxiliary rigid
lattice the second identity of \eqref{eq:cross} says that the
two classes differ by an ordinary Frobenius difference.
The kernel statements are the degree-zero parahoric criterion
for a connected group on the auxiliary side, and the quotient
of the finite stabilizer by \(\mathbf C(\kk)\) at trivial
ambient and external degree on the other side.

Finally the construction is compatible with transporting a
seed to a different seed. Apply the based action to both torus
markings, the inertial element and the Frobenius transporter.
The unit pairing, pushforward of the embedding cocycle and
local reflections are functorial on these markings. Any two
choices of reference differ by the paired changes in
\cite[\S11]{Seed}, with the old rigid class translated by
the inverse reference offset. Thus taking seed orbits gives
the same \(A\)-action. The preceding calculation identifies
the full group over the stabilizer of each orbit.
\end{proof}

\subsection{The representatives used to compute products}
\label{sec:monomials}

We fix the remaining coordinates explicitly. In the ambient
pinned model over the completed maximal unramified field use
the standard torus and a positive half stable under inertia.
A based Weyl coordinate of \(f\) has an inertia-fixed Tits
representative. The untwisted torus reference at the special
origin can use this representative times pinned Frobenius.
Indeed the Tits representative lifts to the inertia-fixed
normalizer in the simply connected group, has Kottwitz degree
zero and fixes the pinned origin, as can be seen over a tame
splitting field. Thus it belongs to the special parahoric.
Two such lifts of the same Weyl coordinate differ by an
integral torus element. The required change by a torus
unit is possible by Lang on the connected integral torus and
its congruence kernels. Here \(Y_I\) is free. Equivalently
construct the reference by solving Lang for that Tits element
in the special parahoric. This works for the chamber-corrected
\(f\) too. Any change in the marked embedding translates the
rigid representative as in the paired formula. Use the norm
section \(S\) of \eqref{eq:tame-S} below on \(Y^+\) for the
remaining Frobenius translation \(m\). The preceding choice on
\(T/Z\) is possible even if \((Y^+)_I\) has torsion, because
the norm section has the specified \emph{integral} Kottwitz
degree and the difference is in the connected integral group.
The degree assertion follows by norm functoriality from the
totally ramified splitting extension over the unramified base.
Thus the primal descent operator is represented modulo the band
by \(S(m)\) times the indicated constant Tits and field operator.
On a transporter the difference of two lifts of \(S(m)\)
is invisible since the band is fixed. More precisely, its
torus contribution to conjugation by the descent at a commuting
linear degree \(j\) is \(S((1-w_j)m)\in T\).

All these choices may be made over the completion. They compute
the actual rational groups. After the change of coordinates,
the Frobenius-fixed elements are those for the original descent
by inverse conjugation. On the original unramified model the
fixed field of the completed unramified extension is the base
field. The internal inertia equation is unaffected because the
rigid cocycle is central on inertia in these coordinates.
The same statements hold on the parahoric quotients. This
explains why the rational lifts in Appendix~\ref{sec:tp-primal}
can be computed using these monomials.

For the dual calculation fix a pinning of \(K\) at \(A_T\)
and choose \(n\) adapted to it in the given coset. For each
\(d\in D\) take a representative \(r_d\) of the inertial
component preserving the pinning, with the external part
included. Choose lifts \(r_d^+,n^+\) in the ambient plus
group with the corresponding actions. Normalize the identity
representative to one. Write
\begin{equation}\label{eq:zzvv}
 z_{d,e}=r_d^+r_e^+(r_{de}^+)^{-1},\qquad
 v_d^+=r_d^+ n^+(r_d^+)^{-1}(n^+)^{-1},\qquad v_d=p_+(v_d^+).
\end{equation}
Both \(z_{d,e}\) and \(v_d^+\) lie in \(p_+^{-1}Z(K)\),
since the projected products are in \(K\) and preserve the
pinning. In particular they centralize \(p_+^{-1}K\), whose
identity component surjects onto \(K\) and whose other factors
are central. The actual action on the connected Frobenius
coefficient is \(h\mapsto v_d\,d(h)\), with the transported
Deligne map. Products of covered conjugators include \(z_{d,e}\).
These formulas follow by multiplying \(r_d(hn)r_d^{-1}\)
and the lifted representatives, respectively.

\section{A sign calculation for nonsplit groups}
\label{sec:tits-canc}

We compute the scalar contribution of both systems of Tits
representatives to the covered dual product. In a group of
degrees \(F\) denotes the Frobenius generator.

\subsection{The cup product and its restriction to commuting degrees}

Let \(\Gamma\) be a group, \(\Omega=\Gamma\times\langle F\rangle\)
with \(\langle F\rangle=\mathbb Z\), \(L\) a finitely generated abelian
\(\Omega\)-module and \(T=\operatorname{Hom}(L,\mathbb C^\times)\)
with the contragredient action. Write \(f\) for the action of \(F\) on
\(L\). Let \(t:\Omega\to L\) be a crossed homomorphism, with
\(t_j=\lambda_j\) and \(t_F=\mu\). Thus
\[
 (j-1)\mu=(f-1)\lambda_j,\qquad
 \lambda_{jk}=\lambda_j+j\lambda_k .
\]
For a normalized \(2\)-cocycle \(z\) of \(\Omega\) in \(T\) put
\begin{align}
 C_z(h,k,l)&=z(k,l)(fh^{-1}t_h),\label{eq:tc-cup}\\
 M_z(j,k)&=z(j,k)(\mu)\,
     \left(\frac{z(k,F)}{z(F,k)}\right)(f j^{-1}\lambda_j).
                       \label{eq:tc-slant}
\end{align}
These are scalar \(3\)- and \(2\)-cocycles, respectively. Indeed
\(C_z\) is the evaluated cup product \(ft\smile z\), and
\[
 M_z(j,k)= C_z(F,j,k) C_z(j,F,k)^{-1} C_z(j,k,F).
\]
This is the restriction of the slant product with the oriented generator
of \(\mathbb Z\), equivalently the three shuffles with this generator
in the bar resolution. In particular \( [M_z]=1\) if \( [C_z]\)
is inflated from \(\Gamma\). Explicitly, a normalized inflated
\(3\)-cocycle gives \(1\) in the shuffle formula, and replacing
\(C_z\) by \(C_z\partial B\) changes it by the coboundary of
\(j\mapsto B(j,F)/B(F,j)\).

For later use a section change \(z'=z\partial b\) gives the precise formula
\begin{equation}\label{eq:tc-change}
  M_{z'}/M_z=\partial c_b,\qquad
  c_b(j)=\frac{b(j)(\mu)}{b(F)(f j^{-1}\lambda_j)} .
\end{equation}
In fact for \(B(h,k)=b(k)(fh^{-1}t_h)\) one has
\(C_{\partial b}=(\partial B)^{-1}\).

\begin{lemma}[The Tits calculation]\label{lem:tc-sign}
Suppose \(\Omega\) acts on a finite set of oriented roots with
opposition \(\alpha\mapsto-\alpha\) and a positive half. Let
\(a_\alpha:L\to\mathbb Z\) be equivariant integral linear forms
with \(a_{-\alpha}=-a_\alpha\). Suppose there is an
\(x\in L\otimes\mathbb R\) such that every \(t_h-(1-h)x\), in
\(L\otimes\mathbb R\), is killed by all \(a_\alpha\). For the cocycle
\[
 z(k,l)(u)=
 \prod_{\substack{\alpha>0,\ k^{-1}\alpha<0\\
                            (kl)^{-1}\alpha>0}}
                  (-1)^{a_\alpha(u)}
\]
one has \( [M_z]=1 \). If a normal subgroup of \(\Gamma\) acts
trivially on the roots and on \(L\) and its translations are killed
by the forms, the trivialization can be taken inflated from the
quotient by that subgroup.
\end{lemma}

\begin{proof}
Treat one orbit of unoriented root lines at a time. Let \(B\subset
\Omega\) stabilize the line through \(\alpha\) and let \(\epsilon:B\to
\mathbb Z/2\) record the sign of its action. Put \(s=(-1)^\epsilon\).
The root contribution is the image of the \(2\)-cocycle in the
permutation module over \(\mathbb Z/2\) on the lines whose component
at a positive representative \(\beta\) records the two reversals
in the product. Indeed that cocycle is the cup square of the vector
of orientation changes. Under Shapiro's isomorphism evaluation at
\(\alpha\) gives \(\epsilon\smile\epsilon\). The map to \(T\)
sends the basis vector at \(\beta\) to \(u\mapsto(-1)^{a_\beta(u)}\).
By the projection formula for transfer, the contribution to
\([C_z]\) is corestriction from \(B\) of the class of
\[
 (h,k,l)\longmapsto
 (-1)^{a_\alpha(fh^{-1}t_h)\epsilon(k)\epsilon(l)}.
\]
Equivalently, cup with \(ft\) in the permutation module, evaluate
on the chosen line and then use the sum over the lines, which
implements corestriction. Since \(F\) commutes with \(B\), the
integer \(a_\alpha(fh^{-1}t_h)\) is zero for a sign preserving
element and equals \(-2a_{F^{-1}\alpha}(x)\) for a reversing
element. If there is a reversing element this last quantity is
automatically integral. The displayed class is therefore a power
of \(s\smile\partial_{\exp}s\), where \(\partial_{\exp}\) denotes
the connecting homomorphism for
\(\mathbb Z\to\mathbb C\to\mathbb C^\times\).
Indeed the lift \(\epsilon/2\) gives the integral cocycle
\(\epsilon(k)\epsilon(l)\), using representatives \(0,1\).

Let \(B'\) be the projection of \(B\) to \(\Gamma\), and let
\(B\cap\langle F\rangle=\langle F^r\rangle\). Choose a character
\(\nu\) of the infinite cyclic factor with
\(\nu(F^r)=s(F^r)^{-1}\). It has an additive logarithm.
Thus \(\partial_{\exp}\nu=0\) and
\(\nu\smile\partial_{\exp}s=0\) on \(B\). For the latter identity
lift \(\nu\) to an additive character and use that the integral
Bockstein of \(s\) is torsion, whereas cohomology with complex
additive coefficients is a vector space. Consequently
\[
 s\smile\partial_{\exp}s
       =(s\nu)\smile\partial_{\exp}(s\nu).
\]
The right side is inflated from \(B'\). Transferring first to
\(B'\times\langle F\rangle\) multiplies this inflated class by
\(r\), by restriction followed by corestriction. Transferring
then to \(\Omega\) preserves inflation from the first factor, as
one can take coset representatives inside \(\Gamma\). Hence
\([C_z]\) is inflated from \(\Gamma\). This argument also covers
the case when \(B\to B'\) has no group section.

For the last assertion pass first to the quotient of \(L\) by the
common kernel of the forms and then to the stated quotient of
\(\Gamma\). The cocycle and both displayed evaluations descend.
\end{proof}

\subsection{The simultaneous geometric representatives}

Apply the lemma to the chamber representatives of
Appendix~\ref{sec:resolution}. With \(L=Y^+/(\sigma-1)Y\),
\(\Omega=\Gamma\times\langle F\rangle\), \(t_j=\lambda_j\) and
\(t_F=\mu\), equations~\eqref{eq:cross} give the crossed
homomorphism on the full lattice. For all \(h\in\Omega\)
the difference \(t_h-(1-h)x\) lies in the ambient real centre.

Use the connected dual inertial centralizer \(K\) and its inherited
connected cover \(R=(p_+^{-1}K)^\circ\). Write \(D\) for the pinned
component group acting on \(K\) and \(\gamma:\Gamma\to D\) for the
component homomorphism. By Proposition~\ref{prop:returns} the lifted components
centralize the inertial element downstairs, and the components
are fixed by adapted Frobenius. Take the actual pinned
representatives and the two defects in \eqref{eq:zzvv}.
Conjugation on \(R\) preserves its induced pinning by
uniqueness of lifting through a central isogeny.

Modulo \(W_K=W(K,A_T)\), the linear part of \(j\) is the action of
\(r_{\gamma(j)}^+\), and that of \(F\) is the action of \(n^+\).
For \(h=jF^i\) put
\[
 R^0_h=r_{\gamma(j)}^+(n^+)^i,\qquad
 w_h=u_h\,\overline R^0_h,\quad u_h\in W_K,\qquad
 R_h=\dot u_h R_h^0 ,
\]
where bars denote linear actions, and \(\dot u_h\) is the Tits
representative in \(R\). In the second formula use the action on
\(A_T\), with the corresponding normalizer action on \(\widehat T\).
Here \(C_{\widehat M}(A_T)=\widehat T\) ensures that torus normalizers
in \(K\) act on this full torus. The lifted Weyl action is
unambiguous. Indeed a torus-normalizing inner element fixing
\(A_T\) pointwise belongs to \(\widehat T\). In particular \(u_F\)
can be nontrivial, even after correcting the local chamber.

The defect \(z^0(h,k)=R_h^0 R_k^0(R_{hk}^0)^{-1}\) takes values in
\(p_+^{-1}Z(K)\), which centralizes \(R\). The Weyl corrections
\(u_h\) are crossed with respect to the pinned action. Thus
\[
 z^R(h,k)=R_h R_k(R_{hk})^{-1}
    =z_K(h,k) z^0(h,k),\quad
 z_K(h,k)=\dot u_h\,{}^{R_h^0}\dot u_k\,\dot u_{hk}^{-1}.
\]
This is the Tits cocycle for \(K\) with pinned automorphisms included.
Its sign coordinates pair by roots of \(H\), the group dual to
\(K\), on the connected cover, and vanish on the ambient real
centre. Formally each coroot of \(R\) is a cocharacter of \(T_+\)
and hence gives an integral form on \(L\). Lemma~\ref{lem:tc-sign}
applies. In particular
\begin{equation}\label{eq:tc-matched}
 [M_{z^R}]=[M_{z^0}],\qquad
 M_{z^0}(j,k)=z_{\gamma(j),\gamma(k)}(\mu)\,
                  v_{\gamma(k)}^+(f j^{-1}\lambda_j).
\end{equation}
The evaluation in the second factor uses an element of \(Y_I\)
and so depends only on the projection of \(v^+\). The first factor
uses the full rigid class. On \(L\) the linear part of Frobenius differs from the adapted
action by the Weyl factor \(u_F\). The two actions agree on the centre of \(K\)
and on its character lattice because \(W_K\) acts trivially there.

\subsection{Ambient signs, pinning correction and the remaining inertia term}

For the same linear actions take the ambient Tits representatives
\(N_h\) in the covered ambient group, composed with their pinned
external and Weil actions. The kernel of the map on linear actions
can be retained as formal degrees. Denote the Tits defect by
\(z_M(h,k)\). With a \(\sigma\)-stable positive half the Weyl parts
of \(N_h\) commute with \(\sigma\), since the full linear actions
normalize inertia with the same exponent as their based parts.
The inversion sets in the Tits product are therefore unions of
\(\sigma\)-orbits, including when \(F\sigma F^{-1}=\sigma^q\).
For an orbit \(O\) of absolute positive roots of the primal group
the corresponding form is
\[
             a_O=\sum_{\alpha\in O}\alpha .
\]
It is integral on \(Y^+\) by centrality of the band and vanishes on
\((\sigma-1)Y\). Apply the reduced-word calculation of
\eqref{eq:tits} to the Weyl parts in the covered dual group.
A pinned automorphism permutes the simple Tits lifts, so the same
calculation applies to products with a based external or Weil part.
For a double inversion on \(O\), the product of the dual coroots
at \(-1\) evaluates on \(y\in Y^+\) as \((-1)^{a_O(y)}\).
Multiplication over the double-inversion orbits gives the
\(T_+\)-valued sign factor of \(z_M\).
Using the signed orbits as the oriented roots in
Lemma~\ref{lem:tc-sign} gives \([M_{z_M}]=1\).

The representatives \(R_h,N_h\) differ by \(a_h=R_hN_h^{-1}\in\widehat T^+\),
where \(\widehat T^+=p_+^{-1}\widehat T\). Although
\(\partial a\) takes values in \(T_+\), the cochain \(a\) itself
need not do so. Equations~\eqref{eq:tc-change} and
\eqref{eq:tc-matched} give
\begin{equation}\label{eq:tc-residue}
      [M_{z^0}]=[M_{\partial a}].
\end{equation}
In particular any change of \(a\) by a \(T_+\)-valued cochain
contributes only the explicit coboundary \eqref{eq:tc-change}. This
includes the torus correction to the simple root vectors of \(K\).
Indeed correcting a based action on \(K\) to a pinned one can be
done in \(A_T\), and the lift is in \(T_+\). To account for corrections outside the
centre of \(K\), we use
the full translation lattice before passing to \(\pi_1(H)\). If
\(a_h\) is \(T_+\)-valued, the class in \eqref{eq:tc-residue} is
trivial. This holds in particular for unramified ambient inertia
on the based datum.

More explicitly, write the inertial element as \(t\rtimes\sigma\)
downstairs. For \(h=jF^i\), let \(t_i\rtimes\sigma^{q^i}\) denote
its \(q^i\)-th power, with inverse powers in the finite cyclic
image when \(i<0\). Then
\[
 (1-\sigma^{q^i})p_+(a_h)= t_i\, w_h(t)^{-1},
 \qquad (1-\theta)y:=y\,\theta(y)^{-1}.
\]
This follows by conjugating the inertial element, since the ambient
Tits lift of the Weyl part is fixed by \(\sigma\). These equations
determine the classes of \(a_h\) modulo \(T_+\). For ramified inertia the right
hand side can be nontrivial.

If a subgroup of translations acts trivially on all linear and
component coordinates and has displacements in the ambient centre,
the two Tits trivializations can be inflated from its quotient.
For a translation \(\lambda\) of this kind with \(a_\lambda=1\),
a \(T_+\)-valued correction \(a\) contributes on it the value
\(a_F(f\lambda)^{-1}\) by \eqref{eq:tc-change}. Appendix~\ref{sec:tame-torus} computes these values for the
prescribed central scalars.

\section{The inertia term and a norm section of the torus}
\label{sec:tame-torus}

The class in \eqref{eq:tc-residue} is
the finite torus character of a product of rationally corrected
translation lifts. The comparison below identifies the cochain
as well as its values on toral translations. In this section \(F\)
denotes the arithmetic Frobenius generator in the group of degrees.
The base field is denoted by \(F_0\). Use positive Kottwitz degrees,
so a cocharacter evaluated at a uniformizer has its own degree.
If the apartment uses negative valuations for translations, negate
all apartment coordinates when passing to these degree coordinates.

\subsection{Arithmetic reciprocity and the norm section}

Let \(Y\) be the lattice of a tamely split torus \(T\). Write
\(\sigma,f\) for inertia and Frobenius on \(Y\), with
\(f\sigma f^{-1}=\sigma^q\), and choose an integer \(e\) prime to
\(p\) divisible by the inertia order. We use
\[
 D=1-\sigma^{-1},\qquad D_q=1-\sigma^{-q},\qquad
 N_q=\sum_{i=0}^{q-1}\sigma^{-i},\qquad
 \bar y=e^{-1}\sum_{i=0}^{e-1}\sigma^i y .
\]
Here \(D\) is a lattice operator local to this calculation.
Choose compatible prime-to-\(p\) roots \(\varpi_n\) of a uniformizer
and roots of unity \(\zeta_n\), with
\(\sigma(\varpi_n)=\zeta_n\varpi_n\) and \(F(\varpi_n)=\varpi_n\).
Use \(\exp\) for the map on lattice vectors defined by
\(y/n\mapsto y(\zeta_n)\). All its arguments have denominators
prime to \(p\). Write dual torus coordinates additively as homomorphisms
into \(\mathbb C/\mathbb Z\), via the exponential of \(2\pi i\)
times the argument. In particular the sum of scalars below denotes
the product in multiplicative notation.

Over the completed maximal unramified extension take
\[
 S(y)=\prod_{i=0}^{e-1}(\sigma^i y)(-\zeta_e^i\varpi_e).
\]
This is the norm of \(y(-\varpi_e)\). Its degree is \([y]\in Y_I\)
by norm functoriality of the Kottwitz map. When \(Y_I\) is free
one can also read this from the averaged valuation. The section is
additive on \(Y\) and has the identities
\begin{equation}\label{eq:tame-S}
 F S(y)=S(f y),\qquad
 S(D r)=\exp(-\bar r),\qquad
 j S(y)=S(j y)
\end{equation}
for a linear return \(j\) commuting with inertia. For Frobenius,
reindex by \(i\mapsto qi\) modulo \(e\). For the second formula
compare \(S(\sigma^{-1}r)\) with \(S(r)\) by shifting the index
by one. These formulas hold also on an isogenous lattice \(Y^+\).

A toral parameter with inertia \(t\rtimes\sigma\) and Frobenius
\(B\rtimes f\) satisfies
\begin{equation}\label{eq:tame-B}
                 B D_q=t(N_q-f^{-1}).
\end{equation}
In particular \(t f^{-1}=q t\) on \(Y^\sigma\).
Write \(\theta_t\) for the character of the rational reduced torus
given by the inertial label. For \(V\in Y^\sigma\otimes\mathbb Z_{(p)}\)
with \((qf-1)V\in Y^\sigma\),
\begin{equation}\label{eq:tame-finite}
                 \theta_t(\exp V)=-t\big((qf-1)V\big).
\end{equation}
Here \(\mathbb Z_{(p)}\) consists of fractions with denominator
prime to \(p\). To check the sign, in a field of residue size \(Q\)
take \(n=Q-1\). Arithmetic reciprocity sends \(-\varpi\) to the
chosen Frobenius in the tame abelianization. Indeed
\(-\varpi\) is the norm of \(-\varpi_n\) in the cyclic extension
generated by \(\varpi_n\), and the tame inertia in the abelianization
has order \(n\). For a Teichm\"uller unit \(u\), choose an unramified
\(v\) with \(v^n=u\). Likewise \(-u\varpi\) is the norm of
\(-v\varpi_n\). Its reciprocity image fixes \(v\varpi_n\) and
takes \(v\) to \(v^Q=u v\), so the image of \(u\) acts on
\(\varpi_n\) by \(u^{-1}\). This proves the formula over a
splitting field of the unramified subtorus. Over the base take
\(d\) with \(f^d=1\) on \(Y^\sigma\). The unramified norm of
\(\exp((qf-1)V/(q^d-1))\) is \(\exp V\), proving
\eqref{eq:tame-finite} by functoriality.

\begin{lemma}[Value of a tame torus character]\label{lem:tame-toral-value}
Suppose \(D r=(f-1)y\), and put \(U=(qf-1)^{-1}\bar r\).
The point \(s=S(y)\exp U\) is rational and the character
corresponding to \((t,B)\) has value
\begin{equation}\label{eq:tame-toral-value}
                         B(f y)-t(r)
\end{equation}
on \(s\).
\end{lemma}
\begin{proof}
The inverse \( (qf-1)^{-1}\) on the invariant space exists and
preserves denominators prime to \(p\), by the determinant modulo
\(p\). Rationality follows from \eqref{eq:tame-S}. A coboundary
on the parameter adds \(bD,b(1-f^{-1})\) to \(t,B\), respectively,
which cancels in the displayed formula. Replacing \(r\) by
\(r+r_0\), \(r_0\in Y^\sigma\), gives exactly the change of value
in \eqref{eq:tame-finite}. Replacing \(y\) by \(y+D v\), and \(r\)
by \(r+(N_q f-1)v\), leaves both \(s\) and its asserted value
unchanged. Indeed the change of \(U\) is \(\bar v\), and
\(B(fD v)=B(D_q f v)=t((N_q f-1)v)\).

Choose a tame Galois splitting field \(E=F_{0,d}(\varpi_e)\),
where the unramified part has sufficiently divisible degree \(d\)
and contains \(\zeta_e\). First take the induced torus
\(\operatorname{Res}_{E/F_0}\mathbb G_m\). If \(y_0\) is the
basis element at the identity embedding, then
\(y=\sum_{i=0}^{d-1} f^i y_0\) represents a generator of
\((Y_I)^f\), and we can take \(r=0\). Its norm section corresponds
to \(-\varpi_e\in E^\times\). The chosen \(F^d\) fixes the
compatible roots of \(\varpi_e\). By the preceding reciprocity
calculation and Shapiro, the character value is
\(\sum_{i=0}^{d-1}B(f^{-i}y_0)=B(f y)\). The two changes already
checked prove the assertion on arbitrary representatives.

For the general torus the corresponding character is trivial
on the positive radical. Indeed over \(E\) the restricted
parameter is tame. The norm onto the positive radical is
surjective. For the totally ramified step use \(e\)-th powers
on the lower pro-\(p\) group. For the unramified step solve
\(x^{-1}F^d(x)=u\) for the given rational positive unit \(u\),
by Lang on the connected positive congruence quotients over
the completed unramified base. Then \(x^{-1}F(x)\) is fixed by
\(F^d\) and has norm \(u\). Norm compatibility proves the claim.

Finally embed \(T\) into a product of these induced tori, using
the lattice injection \(y\mapsto(g^{-1}y)_g\) indexed by
\(g\in\operatorname{Gal}(E/F_0)\). Its cokernel is free since
projection onto one slot splits the lattice injection. The
intersection with the upper positive radical is the lower
positive radical, as may be tested on all geometric characters
over \(E\). Extend the character trivial on the lower positive
radical to the upper group modulo its positive radical, using
divisibility of \(\mathbb C^\times\). Its parameter is tame by
the induced case and local class field theory. Functoriality of
the torus correspondence projects it to \((t,B)\) up to the
coboundary already treated. The formulas for \(S,U\) commute
with the embedding, which proves the result.
\end{proof}

\subsection{A cochain on the full group of returns}

Use the affine degrees of Appendix~\ref{sec:tits-canc} after the
local chamber correction. Thus \(j\) denotes also its linear
action on the full lattice, commutes with \(\sigma,f\), and
\(f\) is the corrected linear Frobenius. Commutativity on
the full lattice follows from that on the inertia-fixed apartment
when the based coordinates already commute. Indeed a remaining
Weyl element fixing the invariant torus pointwise is trivial, as
the torus contains a regular element by the pinned inertia action.
Let \(m\in Y^+\) lift \(\mu\), let \(y_j\in Y\) lift \(\lambda_j\),
and write \(y'_j=j^{-1}y_j\). The crossed and mixed relations in
\(Y^+/D Y\) give \(r_j,c_{j,k}\in Y\) such that
\begin{equation}\label{eq:tame-lifts}
 \begin{split}
 D r_j&=(f-1)y'_j+(j^{-1}-1)m,\\
 D c_{j,k}&=k^{-1}y'_j+y'_k-y'_{jk}.
 \end{split}
\end{equation}
Normalize the identity lifts by zero and define
\[
 U_j=(qf-1)^{-1}\bar r_j,\qquad
 R^{\rm tor}_j=S(y_j)\exp(jU_j),\qquad
 V_{j,k}=(jk)\big(k^{-1}U_j+U_k-U_{jk}-\bar c_{j,k}\big).
\]
The monomials \(R^{\rm tor}_j\) are torus factors only. The
other normalizer factors are treated separately. Their torus law is
\begin{equation}\label{eq:tame-monomial}
 \begin{split}
 F(R^{\rm tor}_j)/R^{\rm tor}_j&=S((j-1)m),\\
 R^{\rm tor}_j\,j(R^{\rm tor}_k)/(R^{\rm tor}_{jk})&=\exp V_{j,k}.
 \end{split}
\end{equation}
Indeed \((j-1)m\in Y\) by the band condition,
\((f-1)y_j-(j-1)m=D j r_j\), and
\(y_j+j y_k-y_{jk}=D jk c_{j,k}\). Apply \eqref{eq:tame-S}.
The first identity is exactly cancellation of the torus part of
the commutator with descent \(S(m)F\), interpreting its action
through the difference of the two band classes.

Use \(a_h\) from \eqref{eq:tc-residue} and \(B=a_F|_Y\).
In additive notation the inertial equations there say
\begin{equation}\label{eq:tame-inertia}
 a_j D=t(1-j^{-1}),\qquad B D_q=t(N_q-f^{-1}) .
\end{equation}
The right hand side of the first equation is zero on \(Y^\sigma\),
so the finite character \(\theta_t\) is invariant under all \(j\).

\begin{proposition}\label{prop:tame-comp}
The units \(\exp V_{j,k}\) are rational. With
\begin{equation}\label{eq:tame-C}
 C(j)=a_j(m)-B(f y'_j)+t(r_j)
\end{equation}
one has the equality of additive cocycles
\begin{equation}\label{eq:tame-cohomology}
 \boxed{\displaystyle M_{\partial a}(j,k)
      =\partial C(j,k)+\theta_t(\exp V_{j,k}).}
\end{equation}
The term \(a_j(m)\) uses the actual lift in the plus cover.
\end{proposition}
\begin{proof}
Put
\[
 d_{j,k}=k^{-1}r_j+r_k-r_{jk}-(N_q f-1)c_{j,k}.
\]
Then \(D d_{j,k}=0\) by \eqref{eq:tame-lifts}, since
\(D(N_q f-1)=(f-1)D\). Taking inertia averages gives
\[
 d_{j,k}=(qf-1)(k^{-1}U_j+U_k-U_{jk}-\bar c_{j,k}).
\]
Thus \((qf-1)V_{j,k}=jk\,d_{j,k}\in Y^\sigma\), and
\eqref{eq:tame-finite} gives
\(\theta_t(\exp V_{j,k})=-t(d_{j,k})\).

For the other side, the ratio of the mixed defects for \(k,F\)
in additive notation is \((1-f)a_k+(k-1)a_F\), with the actions
on characters contragredient. Expanding \eqref{eq:tc-slant}
and subtracting \(\partial(j\mapsto a_j(m))\) gives
\[
 a_k\big((j^{-1}-1)m+(f-1)y'_j\big)
       +B\big((k^{-1}-1)f y'_j\big).
\]
The first term is \(t((1-k^{-1})r_j)\). Adding
\(\partial(j\mapsto B(f y'_j))\) changes the second term to
\(B(fD c_{j,k})=t((N_q f-1)c_{j,k})\).
The sum is \(\partial(j\mapsto t(r_j))-t(d_{j,k})\), as in
\eqref{eq:tame-cohomology}.
\end{proof}

The cochain is independent of the integral representative if one
keeps the same norm section. More precisely, replacing \(y'_j\)
by \(y'_j+D v\) and \(r_j\) by \(r_j+(N_q f-1)v\)
changes neither \(R^{\rm tor}_j\) nor \(C(j)\).
Changing \(r_j\) by \(r_0\in Y^\sigma\) changes \(C(j)\) by
\(t(r_0)\), the negative of the value of \(\theta_t\) on the
resulting unit change. These are the relative cochain identities
needed for a fixed toral prescription.

\subsection{The relative value on every toral translation}

For a toral translation \(j=d_\lambda\) the linear part and
the component part are both trivial. Normalize \(a_j=0\). Then
\(D r_j=(f-1)y_j\) and Lemma~\ref{lem:tame-toral-value} shows
that \(-C(j)\) is the value of the torus character of \((t,B)\)
on \(R^{\rm tor}_j\). Here the torus is taken with the corrected
linear Frobenius.

\begin{corollary}\label{cor:tame-central}
Use the central pushout \(M^\sharp=M\times_{Z(M)}U\) and the
fixed finite lift \(s^\sharp\) of \cite[\S\S16--17]{Seed}. Let
\(\lambda\in Y_I\) be fixed by \(f\) and lie in the real ambient
central space. Choose \(u_\lambda\in U(F_0)\) of the same degree
as \(\lambda\) in the enlarged torus. Write \(\Omega_0\) for the
character obtained by projecting the lifted adapted Weil
homomorphism to the dual of \(U\). Then
\begin{equation}\label{eq:tame-centre}
 \boxed{\displaystyle
 -C(d_\lambda)
  -\theta_{t^\sharp}\!\left(\overline{R^{\rm tor}_{d_\lambda}
                                            u_\lambda^{-1}}\right)
       =\Omega_0(u_\lambda).}
\end{equation}
The bar inside the character denotes reduction of a connected
torus unit. In particular one can take \(u_\lambda=s_\lambda\)
for an actual rational central representative \(s_\lambda\).
\end{corollary}
\begin{proof}
The dual of the corrected torus uses \(\sigma,f\). On enlarging
the group the degree of \(\lambda\) comes from \(X_*(U)_I\)
uniquely by the exact sequence of inertia coinvariants in
\cite[\S16]{Seed}. Indeed the adjoint lattice is a permutation
lattice under inertia, so a degree vanishing in the real
adjoint apartment vanishes in its integral coinvariants. The
map from \(X_*(U)_I\) is injective because it is injective
rationally and the source is torsion free. Frobenius fixes the
unique preimage independently of the local Weyl correction.
Thus \(R^{\rm tor}_{d_\lambda}u_\lambda^{-1}\) is a connected
torus unit.

Choose \(t^\sharp,n^\sharp\) as in \cite[\S17]{Seed} with the
given residual label. In the notation of
Appendix~\ref{sec:tits-canc}, lift the auxiliary Weyl correction
\(\dot u_F\) to the derived group of the connected enlarged
inertial centralizer. The lift exists by the surjection on derived
groups and the chosen factor is a product of root group elements.
Lift also the ambient Tits part of \(N_F\) by the pinned root
groups. We obtain
\[
 R_F^\sharp=\dot u_F^\sharp n^\sharp,\qquad
 B^\sharp=R_F^\sharp(N_F^\sharp)^{-1}.
\]
The quotient is a torus element. Indeed both factors normalize
the inverse-image torus with the same Weyl and outer coordinates.
The first carries the actual inertial element to its \(q\)-th
power. The Weyl part of the second commutes with pinned inertia,
by equivariance of the Tits section. Thus
\((t^\sharp,B^\sharp)\) satisfies \eqref{eq:tame-B} for the
enlarged torus, and restricts in dual coordinates to \((t,B)\).
Under projection to the dual of \(U\) both Weyl representatives
have trivial group coordinate, since both lie in the ambient
derived group. The projected parameter is the one defining
\(\Omega_0\). By functoriality its character evaluates on
\(R^{\rm tor}_{d_\lambda}\) as \(-C(d_\lambda)\) and on
\(u_\lambda\) as \(\Omega_0(u_\lambda)\). Its value on their
quotient is exactly the residual character by
\eqref{eq:tame-finite}. The common finite lift remains valid
under the local chamber correction since the connected local
centralizer fixes the lifted semisimple element, by the
commutator argument of \cite[\S16]{Seed}. This proves
\eqref{eq:tame-centre}.
\end{proof}

\begin{remark}[A ramified quadratic check]
Take \(T=\operatorname{Res}_{E/F_0}\mathbb G_m\) for
\(E=F_0(\varpi_2)\), \(\varpi_2^2=\varpi\). Inertia exchanges
\(e_1,e_2\), and \(f=1\). In additive coordinates take
\[
                 t=(1/(q-1),0),\qquad B=(1/2,0).
\]
Both sides of \eqref{eq:tame-B} equal \((1/2,1/2)\) modulo
integers. On the generator of \(Y_I\) we can take \(r=0\)
with either lattice lift. In the identity embedding
\(S(e_1)=-\varpi_2\) and \(S(e_2)=\varpi_2\).
Thus \(-C\) takes the two respective values \(1/2\) and \(0\).
For the prescribed point \(u=-\varpi_2\) the second lift
has unit ratio \(-1\). By \eqref{eq:tame-finite} its character
has additive value \(1/2\). Subtracting this gives \(1/2\)
modulo integers again. The finite unit in \eqref{eq:tame-centre}
is necessary even in this torus example.
\end{remark}

Thus, when the finite calculation uses a corrected section with
monomial-to-section unit \(R^{\rm tor}_{d_\lambda}u_\lambda^{-1}\),
the relative cochain on that section has precisely the required
value \(\Omega_0(u_\lambda)\) in the convention that the finite
multiplicity operator is the cochain times the auxiliary one.
On ordinary central units the comparison is already
\eqref{eq:tame-finite}.

\section{The rational product on the full finite coefficient}
\label{sec:tp-primal}

We compare the finite intertwining product with a torus product.
There are two systems of Tits signs on this side. One comes from
rationalizing monomials of the ambient group. The other occurs on
passing from the actual normalizer of a residual torus to the
pinned action used for finite Jordan decomposition.

\subsection{A finite torus calculation}

In this subsection \(F\) denotes the arithmetic Frobenius
generator. Use additive notation for a geometric residue torus
\(\mathbf S\) with cocharacter lattice \(L\). Its geometric points
are \(L\otimes(\mathbb Q/\mathbb Z)_{p'}\) after choosing a system
of roots of unity. Let \(\Gamma\times\langle F\rangle\) act through
a finite group on \(L\), writing \(j\) and \(f\) for the actions
of \(j\in\Gamma\) and \(F\). The rational points are the kernel
of \(D=qf-1\) on the geometric points. Take \(q\) odd. For
\(x\in L^*_{\mathbb Q}\) with \((qf^{-1}-1)x\) integral, the
associated character of this kernel is
\[
             \theta_x(U)={\bf e}(-x(D\widetilde U)),
             \qquad {\bf e}(a)=\exp(2\pi i a),
\]
where tildes on points indicate rational vector lifts. This is
the finite-torus character formula in the arithmetic normalization
of the unit pairing. Reversing this pairing inverts both character
factors below.

Suppose the same group acts on a finite set of oriented lines
with opposition, and that \(l\mapsto a_l\in L\) is equivariant
with \(a_{-l}=-a_l\). For a choice of positive half, take the
Tits product in additive notation
\[
 z(h,k)=
 \sum_{\substack{l>0,\ h^{-1}l<0\\(hk)^{-1}l>0}}\frac{a_l}{2}
            \pmod L .
\]
Frobenius on these signs is \(f\), since \(q\) is odd.
Let \(B\subseteq\mathbf S\) be a stable subtorus containing all
the cocharacters \(a_l\). Suppose for each \(j\in\Gamma\) the
class of \((j-1)x\) admits a representative \(\nu_j\) vanishing
on \(X_*(B)\), taken in the rational characters of
\(\mathbf S/B\). This representative determines a character
\(\theta_{\nu_j}\) there since \((qf^{-1}-1)\nu_j\) is integral
and the quotient lattice is free. In particular \(x(a_l)\)
is invariant modulo integers under the \(\Gamma\)-action on the
oriented lines.

\begin{lemma}\label{lem:tp-torus}
Choose \(U_j\in\mathbf S(\bar{\mathbb F}_q)\), \(U_1=0\), with
\[
  D U_j=z(j,F)-z(F,j).
\]
Then \(d(j,k)=z(j,k)+U_j+jU_k-U_{jk}\) is rational. The images
\(\bar U_j\) in \(\mathbf S/B\) are rational too. There is a
cochain \(b\) with
\begin{equation}\label{eq:tp-torus}
     \theta_x(d(j,k))\,\theta_{\nu_j}(j\bar U_k)
                  =b(j)b(k)b(jk)^{-1}.
\end{equation}
If \(c\) acts trivially on the lattice and on the oriented lines,
one may arrange \(b(c)=\theta_x(U_c)\) simultaneously for all
such \(c\). In particular if the action and the \(U_j\) factor
through a quotient of \(\Gamma\), one may use an inflated cochain.
\end{lemma}

\begin{proof}
The torus Lang map gives the \(U_j\). The relation for \(D U_j\)
implies rationality by the cocycle identity for \(z\), or by
commuting the corrected lifts with the lift of \(F\). Also every
right hand side belongs to \(B\).

Changes of positive half can be made independently on orbits of
unoriented lines. To check this, the vector of orientation changes
is a \(1\)-cocycle in the binary permutation module on the lines.
Its cup square, with coordinatewise multiplication, maps to \(z\)
under the homomorphism sending a basis vector to \(a_l/2\).
Changing orientation changes the \(1\)-cocycle by a coboundary,
so changes \(z\) by \(\partial e\) for a normalized sign cochain
\(e\) with values in \(B\). If a subgroup of \(\Gamma\) acts
trivially on all the data of the sign cocycle, do this on the
quotient from the start. Choose \(t\in B(\bar{\mathbb F}_q)\)
with \(D t=e_F\). Replacing \(U_j\) by
\(U_j-e_j+(j-1)t\) solves the new Lang equations, leaves
\(d(j,k)\) and \(\bar U_k\) unchanged, and keeps \(U_c\) on
the indicated kernel.

Write \(E_j=\nu_j-(j-1)x\in L^*\). Apart from the coboundary
of \(j\mapsto{\bf e}(-x(D\widetilde U_j))\), the left hand
side of \eqref{eq:tp-torus} has exponent
\begin{equation}\label{eq:tp-sign}
 -((qf^{-1}-1)x)(z(j,k))
       -(j^{-1}E_j)\big(z(k,F)-z(F,k)\big)
              \pmod{\mathbb Z}.
\end{equation}
Indeed the terms involving \(j\widetilde U_k\) combine by
\(x+\nu_j=jx+E_j\), and \(E_j\) is integral. We use the
contragredient action on characters. All entries in the
displayed exponent are evaluations of integral characters on
signs, so the minus signs are immaterial.

On an orbit of unoriented lines under \(\Gamma\times\langle F\rangle\),
suppose no member of \(\Gamma\) reverses a line that it fixes.
Choose a \(\Gamma\)-invariant orientation there. This makes the
contribution of this orbit zero, since a double reversal in any
of the three products is impossible. On any remaining orbit
one has \(x(a_l)=0\) or \(1/2\) modulo integers, by invariance
under the reversing member. The same one of these values holds
throughout the orbit since \(f\) changes the value by a power
prime to two. Replacing \(qf^{-1}-1\) by \(f^{-1}-1\) in
\eqref{eq:tp-sign} thus changes the first sign by the
coboundary of \(j\mapsto i^{m r(j)}\). Here \(m=0\) on the
zero orbit and \(m=(q-1)/2\) on the other kind of orbit,
\(i^2=-1\), and \(r(j)\) counts the lines on this orbit whose
chosen orientation is reversed by \(j\). Indeed
\(r(j)+r(k)-r(jk)\) is twice the number of double reversals.

To treat the remaining signs use the lattice of integral odd
functions on the oriented lines of this orbit. Put \(X(l)=x(a_l)\)
and take the crossed translation
\[
                     t_h=(1-h)f^{-1}X .
\]
It is integral because all entries of \(X\) have the same
fractional part, equal to \(0\) or \(1/2\).
On these coordinates \(t_F=(f^{-1}-1)X\) and
\(f j^{-1}t_j=j^{-1}(1-j)X\). The latter is precisely
\(j^{-1}E_j\) evaluated on the indicated vectors, as
\(\nu_j\) vanishes there. Thus the remaining signs form the
cocycle of Lemma~\ref{lem:tc-sign}, with the coordinate evaluations
as its integral linear forms. The real base point is \(f^{-1}X\).
That lemma gives a coboundary on the quotient by the kernel
of the actions. Multiplying the primitives on all orbits and
restoring the first cochain proves the claim, including its
values on the kernel.
\end{proof}

\subsection{The two applications to the marked torus}

Use a marked geometric return group \(\Gamma\) with its component
and translation degrees, as above. Choose the representatives
preserving a chamber of the local connected auxiliary roots.
Write \(j\) for such a linear action and \(f\) for the chamber
representative of descent. They commute, with corresponding
commutation of affine actions. On the primal side use the
rational marked torus for this descent. Its connected reduction
is \(\mathbf S\), with \(L=Y^I\) for the absolute cocharacter
lattice \(Y\). On \(\mathbf S\) the rational structure is \(qf\).
Its character \(\theta\) corresponds to the rational semisimple
label \(s\) by the marked unit formula of
\cite[Lem.~11.2]{Seed}. Each \(j\) fixes this label in these
torus coordinates.

Use the monomials consisting of a toral lift of each translation,
followed by the absolute pinned Tits representative of the Weyl
part and the indicated external based automorphism. For the
descent monomial use the corresponding lift of the rigid
translation and the based field action. Separate the toral
calculation, in which the Weyl and based coordinates act on
the torus strictly, from the Tits signs. Denote by \(D^T(j,k)\)
the rational unit defect in the first calculation, including
its toral Lang corrections. In particular only the Tits products
of the constant Weyl representatives are omitted from this
definition. More explicitly the toral factors are
\(R^{\rm tor}_j\) of \eqref{eq:tame-monomial}, and
\(D^T(j,k)\) is the reduction of \(\exp V_{j,k}\) there.
The toral factors have the prescribed affine degrees, their
mixed descent equation holds in the actual torus and the
toral products reduce in \(\mathbf S\). Below \(D=qf-1\)
always denotes the operator of Lemma~\ref{lem:tp-torus}.

On the connected parahoric quotient let \(\mathbf N\subset\mathbf Y\)
be the equivariant regular embedding of \cite[\S6]{JD}, with
finite groups \(N,\mathbf Y(\mathbb F_q)\). We use the finite
image of the based actions for this embedding. The actual
fixer or transporter extension is taken modulo the positive
radical. Its quotient degrees \(b\) include the external actions
and the ambient degree. Choose a section \(n_b\), and write
\(p'_b=y_b^{-1}n_b\) for the corrected pinned representative
in the enlarged extension, with \(y_b\in\mathbf Y(\mathbb F_q)\).
Write \(\sigma_b\) for its pinned action, \(z_{b,b'}=p'_bp'_{b'}
(p'_{bb'})^{-1}\) for its central defect, and \(\omega\) for
the central character of the lifted finite series. The products
of the genuine pinned operators of \cite[Prop.~6.2(1)]{JD} give
the coefficient multiplier \(a_s^{-1}\) in the Hom convention,
with
\begin{equation}\label{eq:tp-as}
             a_s(j,k)=
       \frac{\eta_j(\sigma_b y_{b'})}{\omega(z_{b,b'})},
              \qquad j\mapsto b,\quad k\mapsto b'.
\end{equation}
Here \(\eta_j\) is the character of \(\mathbf Y(\mathbb F_q)/N\)
corresponding to the central ratio of the transported semisimple
lift to the initial one. Formula \eqref{eq:tp-as} is precisely
the product calculation of \cite[(6.9)]{JD}. It applies also
before dividing by a central valuation lattice. Indeed its proof
multiplies the actual section operators for each pair of degrees,
using only the finite based action and the finite twist group to
supply the genuine operators.

\begin{proposition}\label{prop:tp-primary}
With these data the rational monomials \(R_j\) can be chosen
by adding the Lang corrections for the Tits signs to the toral
Lang corrections. Their product defect \(d(j,k)=R_jR_k R_{jk}^{-1}\)
belongs on reduction to \(\mathbf S(\mathbb F_q)\).
There is a scalar cochain \(b_{\rm fin}\) such that
\begin{equation}\label{eq:tp-primary}
                a_s(j,k)^{-1}
                 =(\partial b_{\rm fin})(j,k)\,\theta(D^T(j,k)).
\end{equation}
For a pure translation \(c\) with trivial linear and external
parts use the identity based action on the enlargement. In
the decomposition \(R_c=Q_c p'_{b_c}\), the factor \(Q_c\)
lies in the marked upstairs torus \(\widetilde{\mathbf S}\).
With \(\widetilde\theta\) the character of that torus determined
by the lifted semisimple label, the cochain may be taken with
\[
                  b_{\rm fin}(c)=\widetilde\theta(Q_c)^{-1}.
\]
In particular if \(p'_{b_c}=s_c\) is an actual central element
of that degree, this value is \(\theta(R_c/s_c)^{-1}\).
\end{proposition}

\begin{proof}
\emph{The ambient Tits signs.}
Use the absolute pinned section with an inertia-stable system
of positive roots. The Weyl parts commute with inertia and
the based parts normalize it. The Tits representatives of the
Weyl parts are inertia fixed by pinned equivariance. The ordinary
inversion-set formula for their products therefore groups the
signs by inertia orbits \(O\), with cocharacter
\[
                     a_O=\sum_{\alpha\in O}\alpha^\vee\in Y^I .
\]
Keep the orbits as separate indices even in a nonreduced relative
root system. These signs reduce in \(\mathbf S\). They occur
for both the ordinary and mixed products, since the based part
transports Tits representatives to Tits representatives.
The difference between the actual and the toral mixed Lang
equations is thus exactly \(D U_j=z(j,F)-z(F,j)\) from
Lemma~\ref{lem:tp-torus} for this set of lines. Lifting the
additional units to the integral torus gives rational monomials
modulo the positive radical. If actual rational points are needed,
Lang on the successive connected positive torus quotients removes
the remaining discrepancy. This does not change their reductions.

Every return normalizes the marked residue torus. Multiplying the
lifted monomials gives on reduction
\[
        d(j,k)=D^T(j,k)+z(j,k)+U_j+jU_k-U_{jk}
\]
in additive torus notation. The toral and sign terms add without
cross terms, because the full monomials act on units by their
linear parts alone. Apply Lemma~\ref{lem:tp-torus} to
\(B=\mathbf S\), \(\nu_j=0\), using the invariance of \(s\).
The correction units for the signs can be chosen through the
finite linear image, with zero on its kernel. This gives
\begin{equation}\label{eq:tp-amb}
        \theta(d(j,k))=(\partial b_{\rm amb})(j,k)\,
                        \theta(D^T(j,k)),
\end{equation}
with \(b_{\rm amb}\) inflated from the same image.

\smallskip\noindent
\emph{The residual Tits signs.}
In the enlarged extension write \(R_j=Q_jp'_b\). Then
\(Q_j\in Ny_b\) and \(Q_j\sigma_b\) normalizes the marked
upstairs torus \(\widetilde{\mathbf S}\), since this torus is
generated by \(\mathbf S\) and the connected centre upstairs.
Its action on \(\widetilde{\mathbf S}\) is again denoted \(j\).
These actions multiply because the actual product defects and
the pinned section defects belong to the torus. They commute
with the rational Frobenius, whose linear part upstairs we again
denote \(f\). Put
\[
 d^0(j,k)=Q_j\sigma_b(Q_k)Q_{jk}^{-1}
             \in\widetilde{\mathbf S}(\mathbb F_q).
\]
Indeed \(d^0(j,k)z_{b,b'}=d(j,k)\).
Since \(\widetilde\theta|_{\mathbf S}=\theta\) and the
restriction of \(\widetilde\theta\) to the centre equals \(\omega\),
formula \eqref{eq:tp-as} gives
\begin{equation}\label{eq:tp-finite}
       \theta(d(j,k))a_s(j,k)=
             \widetilde\theta(d^0(j,k))\eta_j(\sigma_b Q_k).
\end{equation}

We check the self-twist in these coordinates. Take a rational lift
\(\widetilde s\) in the upstairs dual torus. Such a lift exists
by Lang on the connected torus kernel. The finite dual transporter
for the marked degree may be calculated by the geometric torus
normalizer with total action \(j\). Its ratio on
\(\widetilde s\) is \(j(\widetilde s)\widetilde s^{-1}\).
Indeed the based action is \(\sigma_b\) on both root data and
the inner Weyl part acts on the two paired tori by duality.
Changing the normalizing representative by the local connected
centralizer does not change the ratio. The connected centralizer
upstairs maps onto that connected group with torus kernel, or
equivalently its commutator into the finite intersection of
the derived group and the kernel torus is constant. Thus this
torus ratio is the actual rational dual point defining
\(\eta_j\), including for different components over the same
external degree. This is the finite marked calculation of
\cite[\S13]{Seed}. Take \(x\) representing \(\widetilde s\)
and let \(\nu_j\) represent the ratio in the dual of
\(\widetilde{\mathbf S}/\mathbf S=\mathbf Y/\mathbf N\).
These are exactly the character data of Lemma~\ref{lem:tp-torus}
with ambient torus \(\widetilde{\mathbf S}\) and \(B=\mathbf S\).

For precision, identify the marked upstairs torus with the
pinned torus by conjugation by \(g\in\mathbf N_{\rm der}(\bar{\mathbb F}_q)\).
The geometric rational structure in these coordinates is obtained
from the pinned Frobenius by a Weyl representative. We can take
the latter to be its Tits representative by adjusting \(g\) in
the derived torus, using Lang for the resulting twisted Frobenius.
Write the conjugated operator as
\[
        g^{-1} Q_j\sigma_b(g)\,\sigma_b
                    = U_j\,\dot w_j\,\sigma_b ,
\]
where \(U_j\) is in the geometric pinned torus and
\(\dot w_j\) is the residual Tits representative.
The two sides are normalized by the same Frobenius. Thus in
these coordinates the rationality of \(Q_j\sigma_b\) reads
\(D U_j=z(j,F)-z(F,j)\), now with the Tits signs of the
residual coroots. In particular \(d^0(j,k)\) is exactly the
rationalized Tits product of Lemma~\ref{lem:tp-torus}. On the
quotient by \(\mathbf N\) the class of \(Q_k\) is \(\bar U_k\),
and the action of \(j\) is that of \(\sigma_b\).
Consequently the right side of \eqref{eq:tp-finite} equals
\((\partial b_{\rm res})(j,k)\) by that lemma.

For a pure translation as in the statement the based action,
the Weyl coordinate and the action on the enlarged torus are
trivial. Hence \(b_{\rm res}(c)=\widetilde\theta(Q_c)\).
The sign primitives themselves are inflated, and this last value
records only the chosen change from actual to pinned sections.
Combining \eqref{eq:tp-amb} and \eqref{eq:tp-finite} gives
\eqref{eq:tp-primary} with
\(b_{\rm fin}=b_{\rm amb}/b_{\rm res}\).
\end{proof}

For clarity, the corrected units of \cite[\S18]{Seed} may be
used on all toral degrees at once. Take the intermediate
embedding from the pushout with the torus of the pinned Borel,
which carries the based external action. Complete it to an
equivariant regular embedding as in \cite[\S6]{JD}. On
\(c=d_\lambda\) choose the actual section \(R_c\) and use
as correction \(y_{b_c}\) the reduction of
\(R^{\rm tor}_c u_\lambda^{-1}\) in the enlarged torus.
This is unambiguous since \(k\) is injective on central
translations by the direct sum of the rational central and
coroot spaces and freeness of \(Y_I\).
The sign corrections are zero here. The element \(u_\lambda\)
is central in the pushout, so this is a valid correction with
identity based action. Equivalently the conjugation of the
connected quotient by \(R_c\) equals that of the indicated
unit. Then \(Q_c=y_{b_c}\) and the value in the proposition
is the inverse of the finite unit character in
\eqref{eq:tame-centre}. Only that unit is being reduced.
For the narrower prescription on actual central translations
one can instead take the central section directly.

\section{The auxiliary multiplier with the full rigid centre}
\label{sec:affine-fujii}

Here the unipotent auxiliary group \(H\) is unramified even when
the ambient group is ramified. We allow the components to change
the Frobenius lift by arbitrary points of the dual centre. This
requires keeping the geometric Kottwitz degrees before taking
Frobenius fixed points. We use the connected correspondence of
\cite[Cor.~4.2]{Fuj} with the adjoint and simply connected
normalizations there. All actions on dual groups are covariant,
and Frobenius is arithmetic.

\subsection{The geometric degrees and the cover}\label{sec:geodeg}

Put \(K=\widehat H\), \(N=\pi_1(H)=X^*(Z(K))\) and let \(f\) act
by adapted Frobenius. For the ambient dual cover write
\[
  \mathcal K=p_+^{-1}K,\qquad
  \mathcal Z=p_+^{-1}Z(K),\qquad
  \mathcal N=X^*(\mathcal Z),\qquad
  \kappa=\ker p_+ .
\]
The projection to \(K\) is denoted by \(p_+\) also on these
subgroups. Write \(R=\mathcal K^\circ\), so that
\(\mathcal K=R\kappa\), \(\mathcal Z=Z(R)\kappa\) and
\(N\subset\mathcal N\). In fact the projection on \(R\) is
surjective, and a lift in \(R\) of a central point commutes with
\(R\) by connectedness. We use the ambient case in which \(\kappa\)
is central. A finite group \(D\) of component degrees acts on
\(K\) preserving a pinning and commuting with \(f\), as well as
on \(\mathcal K\) by the lifted actions. The action on \(H\)
preserves an \(F\)-splitting. A kernel is permitted. In this
section \(D\) has already been restricted to the stabilizer of
the auxiliary rigid class, the character on \(\kappa\), and the
orbit of a connected unipotent parahoric seed at \(y\).

Use the geometric degree group of the returning seed
\[
  1\longrightarrow R_0\longrightarrow\Gamma
       \xrightarrow{\gamma}D\longrightarrow1 ,
\]
computed modulo the connected parahoric. The connected return
group \(R_0\) embeds in \(N^f\) by Kottwitz. Let
\(\mu\in\mathcal N\) and \(n_j\in N\) for \(j\in\Gamma\) satisfy
\begin{equation}\label{eq:fu-degree}
 n_{jk}=n_j+d n_k,\qquad (d-1)\mu=(f-1)n_j,\qquad
 n_r=r\quad(r\in R_0),\qquad d=\gamma(j).
\end{equation}
Here \(\mu\) restricts on the preimage of the fixed centre to
the prescribed auxiliary and ambient characters. In particular
its restriction to the connected cover represents the actual
auxiliary rigid class. The \(n_j\) are the Kottwitz degrees of
the geometric coordinates of the rigid transporters in that
same reference. The adjoint projection of \(n_j\) is the degree
of their adjoint coordinate.

In the application use \(L=Y^+/(\sigma-1)Y\) and denote the
full degree of Appendix~\ref{sec:resolution} by \(\mu_L\).
Use \(Z_H=q_T(Z)\) and the simultaneous representatives of
Lemma~\ref{lem:synch}. The degree on \(T_H/Z_H\) is the
projection of \(\mu_L\). Distinguish the marked linear
Frobenius \(f_T\) of that section from the adapted action \(f\)
used here.

Restrict \(\mu_L\) to \(\mathcal Z\) and project the affine
translations \(\lambda_j\in Y_I=X_*(T_H)\) to \(N\). These
give \(\mu,n_j\). Restriction retains the full character on
\(\kappa\) by the product description of the torus rigid
character in \cite[Lem.~11.1]{Seed}. In the adjoint group the
projection of \(\mu\) is exactly the Kottwitz degree of the
adjoint Frobenius cocycle, since the quotient torus maps to
the adjoint auxiliary torus. The geometric transporter degrees
are their translation classes since the reference based
actions and the normalizers at the unramified origin have degree
zero. The two linear parts can differ from the pinned actions
by elements of the auxiliary Weyl group, which act trivially
on \(\mathcal Z\) and on \(N\). The local affine reflections
have translations in the auxiliary coroot lattice. Thus the
affine product gives the first identity of \eqref{eq:fu-degree}.
For the mixed relation one can first use representatives preserving
a local positive system, so that the two affine products agree
before taking the quotient. The difference of the translates
of \(\mu_L\) belongs to \(Y_I\) since the acting degrees fix the
original band pointwise. This lattice injects in
\((Y^+)_I\otimes\mathbb Q\) by freeness. Hence the affine
equality gives the mixed relation
in the integral lattice, and projection yields \eqref{eq:fu-degree}.

For pinned representatives \(r_d^+\) in the covered normalizer
and an adapted Frobenius lift \(n^+\) set
\[
 z_{d,e}=r_d^+ r_e^+ (r_{de}^+)^{-1}\in\mathcal Z,\qquad
 v_d=p_+\big(r_d^+ n^+(r_d^+)^{-1}(n^+)^{-1}\big)\in Z(K).
\]
We use the component law with these actual lifts. In particular
\(z\) is a normalized \(2\)-cocycle and
\begin{equation}\label{eq:fu-defect}
 v_{de}=v_d\,{}^d v_e\, f(p_+z_{d,e})/(p_+z_{d,e}).
\end{equation}
The first identity follows from associativity, the second by
conjugating \(n^+\) by \(r_d^+r_e^+\). The action on an auxiliary
Frobenius coefficient \(h\) is \(h\mapsto v_d\,d(h)\), retaining
the pinned action on the Deligne image. The composition of
these actions differs from the one in degree \(de\) by
conjugation of the parameter by \(p_+z_{d,e}\).

\begin{lemma}[Auxiliary multiplier]\label{lem:fu-multiplier}
The formal multiplicity operators on the returning degrees may
be chosen with product \(L_jL_k=m(j,k)L_{jk}\), where
\begin{equation}\label{eq:fu-m}
 \boxed{\displaystyle
 m(j,k)=z_{d,e}(\mu)\ v_e(f d^{-1}n_j),
 \qquad d=\gamma(j),\quad e=\gamma(k).}
\end{equation}
This means that the indicated projective systems on \(\Gamma\)
give the same transport of connected labels and the same graded
Clifford classes at their stabilizers as the covered parameter
transport. The labels are characters \(\psi\) of \(R_0\) in the
genuine reference coordinates of the proof below. The action is
\[
                     \psi'(dr)=\psi(r)v_d(dr) .
\]
We use \(P_dP_e=a(d,e)\rho(\widetilde d\widetilde e
\widetilde{de}^{-1})P_{de}\) for implementing operators. Thus
the operators on the complementary multiplicity space use the
inverse multiplier.
\end{lemma}

\begin{proof}
For a third degree \(l\) write \(b=\gamma(l)\).
The quotient \(m(j,k)m(jk,l)/(m(k,l)m(j,kl))\)
has the following contribution from the \(v\)-terms
\[
  \left(\frac{{}^e v_b\,v_e}{v_{eb}}\right)(f d^{-1}n_j)
     = z_{e,b}(\mu-d^{-1}\mu)
\]
by \eqref{eq:fu-degree}--\eqref{eq:fu-defect}. The \(z\)-terms
give \(z_{e,b}(d^{-1}\mu-\mu)\), as required.

\smallskip\noindent\emph{The adjoint reference.}
The adjoint weak inertial orbit is fixed under \(D\) because
the transporters return the parahoric seed. Use
\cite[Lem.~5.4, Rem.~5.5 and \S5.1]{Fuj} for an invariant adjoint
base representation \(\pi_O\) with a genuine extension, and
write \((\lambda_O,\rho_O)\) for its parameter in
\(K_{\rm sc}=\widehat{H_{\rm ad}}\) with its enhancement.
Take the genuine extension \(\widetilde\rho_O\) across the pinned
parameter transporters provided there. Equivalently the graded
comparison of \cite[Cor.~5.10]{Fuj} applied to this adjoint object
gives trivial implementing class because the group-side object
extends. For each degree choose a representative \(l_d\in K_{\rm sc}\rtimes D\)
centralizing \(\lambda_O\) and preserving \(\rho_O\).

Restrict the adjoint reference to the actual seed inertia, taking
the given vertex. The restriction facts of \cite[Lem.~3.2 and
\S5.2]{Fuj} give the connected base point \(\pi_0\) and the
corresponding simply connected constituent \(\pi_{\rm sc}\).
More explicitly one uses the restriction of the adjoint extended
coefficient at \(y\), then compact induction on \(H\) and on
\(H_{\rm sc}\), respectively. In particular the adjoint images
of the chosen transporters preserve \(\pi_{\rm sc}\). Any other
connected coefficient over this seed differs by a character
\(\psi\) of \(R_0\), using the genuine reference on the entire
seed stabilizer. Since \(\mathbb C^\times\) is divisible, choose
\(\chi\in Z(K)=N^\vee\) extending \(\psi\). Thus the representation
is \(\pi_0\) twisted by the weakly unramified character with
value \(\chi\). Conditions 2.A and 2.B of \cite{Fuj} give the
parameter with Frobenius coefficient \(\widehat r(\lambda_O(\mathrm{Fr}))
\chi\), where \(\widehat r:K_{\rm sc}\to K\) is dual to the
adjoint projection and we suppress the Weil coordinate. The enhancement is unchanged by
the twist.

\smallskip\noindent\emph{A common space for the intertwiners.}
Let \(Z_H\) be the band of the connected cover \(R\to K\).
For this step enlarge it to a finite stable band \(Z'\)
containing \(Z(H_{\rm der})\). Denote the enlarged dual group
by \(K^+=\widehat{H/Z'}\), with projection \(p':K^+\to K\)
through \(R\). Write \(T_c=Z(H)^\circ\),
\(P_{\rm ad}=\pi_1(H_{\rm ad})\),
\(L_c=X_*(T_c/(Z'\cap T_c))\), and
\(A_c=\widehat{T_c/(Z'\cap T_c)}\). Then
\[
 K^+=K_{\rm sc}\times A_c,\qquad
 X^*(Z(K^+))=P_{\rm ad}\oplus L_c.
\]
Indeed \(H/Z'=H_{\rm ad}\times T_c/(Z'\cap T_c)\).
Pullback of \(\mu\) to \(Z(K^+)\) gives
\(\mu'=(p,c)\). In particular it kills the kernel of
\(K^+\to R\). The image of \(\mu'\) in
\((P_{\rm ad}\oplus L_c)/(f-1)N\) is torsion.

We choose the rigidifications as follows. Put
\(Z_{\rm sc}=Z(H_{\rm sc})\) and assume \(p_F\nmid |Z_{\rm sc}|\),
where \(p_F\) is the residue characteristic. On the marked
unramified torus \(T_H\) the rigid degree in \(X_*(T_H/Z_H)\)
is the projection of \(\mu_L\) to the connected covering torus.
After mapping to \(X_*(T_H/Z')\) it has coordinates
\((\lambda,c)\) for the adjoint image torus and
\(T_c/(Z'\cap T_c)\), with \([\lambda]=p\).
Both have zero norm over a sufficiently large unramified
splitting extension by the toral torsion condition. For
\(H_{\rm sc}\times T_c\to H\) the preimage of \(Z'\) is
\(Z_{\rm sc}\times(Z'\cap T_c)\). Use the toral cocycles
\(z_\lambda,z_c\) on these two factors constructed in
\cite[App.~A, pp.~48--49]{Fuj} with one common finite level.
Their product projects to the marked rigid cocycle, by
functoriality of the cochain formula there. Here the cocycle on
the original auxiliary torus is the canonical cocycle for the
projected degree in \(X_*(T_H/Z_H)\). Its ordinary projection
has precisely that degree, by the unramified fundamental-class
calculation in the proof of \cite[Prop.~4.13]{Fuj}.

\smallskip\noindent\emph{Calibration with the adjoint calculation.}
By the chamber choice the corrected linear descent preserves
a positive system in the connected reductive quotient at \(y\).
Consequently the marked torus on the inner form is maximally
split in that quotient. It is also maximally split in the inner
form. Indeed a maximal split torus whose apartment contains
\(y\) reduces to a split torus of the same dimension there.
Conversely the marked torus is unramified, so its split rank
equals that of its reduction. Its quasi-split reference has
apartment through the pinned hyperspecial origin on the
unramified auxiliary side, by the choice in
Appendix~\ref{sec:monomials} applied to \(H\). We may therefore
use this very adjoint torus in the proof of
\cite[Prop.~4.13]{Fuj}. In these coordinates the change of
reference there is the identity and the adjoint cocycle is the
projection of \(z_\lambda\) with the prescribed degree
\(\lambda\). Thus one can take the integral correction to be
one. Parts (1) and (2) of that proposition give the central
character and the pairing with unramified connecting cocycles
in this reference. This retains the actual simply connected
constituent at \(y\).

Write \(F_O=\operatorname{Ad}(\lambda_O(\mathrm{Fr}))\) including the
Weil action. Let
\[
 \begin{split}
 S&=C_{K_{\rm sc}}(\lambda_O),\\
 J&=\{x\in K_{\rm sc}: x\text{ centralizes the Deligne image},
                     \ \delta(x)=x^{-1}F_O(x)\in Z(K_{\rm sc})\},\\
 B&=J_{\rho_O},\qquad
 \delta(x,s)=(\delta(x),f(s)/s)\quad ((x,s)\in J\times A_c).
 \end{split}
\]
Here \(J\) is the plus centralizer for the simply connected
group and \(S\) is the kernel of its central homomorphism
\(\delta\). Inflate component group representations throughout.
The enhancement \(\rho_{\rm sc}\) for \(\pi_{\rm sc}\) contains
\(\rho_O\) once upon restriction to \(S\), by
\cite[Lem.~3.3 and \S3.1]{Fuj}. Its \(\rho_O\)-space therefore
gives a genuine extension \(\tau_{\rm sc}\) of \(\rho_O\) to
\(B\). On \(B\times A_c\) use the representation
\[
                \tau(x,s)=\tau_{\rm sc}(x)s(c).
\]
In particular \(\tau(z)=z(\mu')\) for \(z\in Z(K^+)\).
On the enlarged cover the plus centralizer and its \(\rho_O\)-inertia are
\[
 J_H=\ker(p'\delta:J\times A_c\to Z(K)),\qquad
 B_H=J_H\cap (B\times A_c).
\]
The enhancement \(\rho\) of the connected representation above
is induced from \(\tau|_{B_H}\) to \(J_H\). Indeed the
compatibility with the central covering and direct products
in \cite[\S\S2--3 and \S5.3]{Fuj} puts \(\rho\) in the restriction
of \(\rho_{\rm sc}\boxtimes c\) and singles out the constituent
containing \(\rho_O\) over \(S\). For this restriction the
second factor is the preimage in \(A_c\) of the fixed dual
torus, which contains the projection of \(J_H\).
The \(\rho_O\)-space occurs just once,
so Clifford theory gives the stated description. Here
\(\tau\) is allowed on the entire torus \(A_c\). Only on
\(B_H\) do we need the component quotient, on which this
restriction is defined by the rigid central character.

The map \(K^+\times\kappa\to\mathcal K\), by multiplication
after projection, is onto. Its kernel is central. The product
of \(\tau\) with the prescribed character on \(\kappa\) is
trivial on this kernel since the restrictions of the two
characters come from \(\mu\). It therefore descends to the
image of \((B\times A_c)\times\kappa\). Continue to write
\(\tau\) for that extension and use the images of \(J_H,B_H\)
times \(\kappa\) for the actual covered groups. On
\(\mathcal Z\) its scalar is precisely \(z\mapsto z(\mu)\).
Conjugation by \(l_d\) below denotes the action of its connected
coordinate together with the lifted component action. This
preserves the character on \(\kappa\).

\smallskip\noindent\emph{The equivariance scalar.}
For \(d=\gamma(j)\) the essential identity on \(B\times A_c\) is
\begin{equation}\label{eq:fu-equivariance}
 \tau(l_d X l_d^{-1})=
 \delta(X)(f d^{-1}n_j)\,
 \widetilde\rho_O(l_d)\tau(X)\widetilde\rho_O(l_d)^{-1}.
\end{equation}
In this expression \(N\) is included in \(\mathcal N\) and mapped to \(P_{\rm ad}\oplus L_c\).
On the torus this is just
\[
 s(d^{-1}c-c)=(f(s)/s)(f d^{-1}n_j),
\]
where on the right the lattice argument is projected to \(L_c\).
This follows from
\((1-f)d^{-1}n_j=d^{-1}\mu-\mu\).

For the simply connected factor let \(\bar g_j\) be the geometric
adjoint coordinate of the transporter. Pullback by
\(\operatorname{Ad}(\bar g_j)d\) fixes \(\pi_{\rm sc}\). Apply
Condition 3.B and \cite[Prop.~4.13(2)]{Fuj}. Writing \(l_d=b_d\rtimes d\),
the identification of the pullback parameter with the original
one amounts to pulling back along conjugation by \(d^{-1}(b_d)\),
since \(b_d\,d(\lambda_O)b_d^{-1}=\lambda_O\). The resulting
representation equivalent to \(\rho_{\rm sc}\) is
\[
 x\longmapsto
   \bigl\langle d^{-1}\kappa_{\rm ad}(\bar g_j),
                   \delta_{\lambda}(x)(\mathrm{Fr}^{-1})\bigr\rangle\,
                   \rho_{\rm sc}(l_d x l_d^{-1}) .
\]
Here \(\delta_{\lambda}(x)\) denotes the connecting cocycle for
the projected simply connected parameter. In these conventions
\(\delta_{\lambda}(x)(\mathrm{Fr}^{-1})=
 f^{-1}(\delta(x))^{-1}\).
The prefactor is thus \(\delta(x)(f d^{-1}n_j)^{-1}\).
It is one on \(S\). The intertwiner from \(\rho_{\rm sc}\)
to the displayed representation preserves its unique
\(\rho_O\)-space, on which it is proportional to
\(\widetilde\rho_O(l_d)\) by Schur's lemma. Restriction to that
space and transposition of the prefactor prove
\eqref{eq:fu-equivariance}. In particular the scalar is one for
\(X\in B_H\).

\smallskip\noindent\emph{Transport and the parameter multiplier.}
By the adjoint reference and weak twist equivariance, the affine
transport on labels is
\begin{equation}\label{eq:fu-label}
        \psi'(d r)=\psi(r)v_d(d r),\qquad r\in R_0 .
\end{equation}
Put \(w_d=v_d\,d(\chi)/\chi\). The stabilizer \(D_\psi\) consists
of \(d\) such that \(w_d|_{R_0}=1\). In degree \(d\in D_\psi\)
take a returning parameter conjugator with pinned coordinate
\(X_d l_d\). The Deligne and Frobenius equations say
\[
 X_d\in J\times A_c,\qquad p'\delta(X_d)=w_d .
\]
We may take \(X_d\in B\times A_c\). In fact any returning
conjugator preserving \(\rho\) permutes the \(S\)-constituents of
\(\rho\), and they form a single \(J_H\)-orbit. Left multiplying
by a suitable member of \(J_H\) makes it preserve \(\rho_O\).
The factor \(l_d\) already preserves \(\rho_O\).

Choose \(j_d\) over \(d\) and write \(n_d=n_{j_d}\).
On the \(\rho_O\)-space the implementing operator is
\(P_d=\tau(X_d)\widetilde\rho_O(l_d)\), by
\eqref{eq:fu-equivariance} on \(B_H\). The section defect is
\[
 X_d(l_d X_e l_d^{-1})(l_dl_el_{de}^{-1})
          X_{de}^{-1}z_{d,e}\ \in B_H .
\]
The central factor must be retained even when it is not
individually in \(B_H\). Using \(\tau\) on the larger group and
\eqref{eq:fu-equivariance} on \(X_e\), we obtain the implementing
multiplier
\begin{equation}\label{eq:fu-parameter}
   a_\lambda(d,e)=w_e(f d^{-1} n_d)^{-1}z_{d,e}(\mu)^{-1}.
\end{equation}
Here \(X_d\) is taken in the connected enlarged model after
absorbing any factor of \(\kappa\) by a neutral conjugator.
Each product containing \(z_{d,e}\) is read in \(\mathcal K\).
The same multiplier works on all of \(\rho\). To see this, extend
the operator on the chosen space by the rule
\(P_d(\rho(h)u)=\rho({}^{\widetilde d}h)P_d(u)\) for \(h\in J_H\)
and \(u\) on that space, with \(\widetilde d\) the chosen
conjugator. The \(B_H\)-intertwining property makes this
well-defined by the induced model, and the multiplication identity
can be tested on the chosen space.

\smallskip\noindent\emph{Comparison with the multiplicity system.}
Write \(L_jL_k=m(j,k)L_{jk}\). Since
\(m(j,r)=1\) and \(m({}^jr,j)=v_d(dr)\), the action on
\(R_0\)-eigenspaces is exactly \eqref{eq:fu-label}. Let
\(r_{d,e}=j_dj_e j_{de}^{-1}\), identified in \(N^f\) with
\(n_d+d n_e-n_{de}\). On the \(\psi\)-space we have
\[
 L_{j_d}L_{j_e}=
 m(j_d,j_e)\,v_{de}(r_{d,e})^{-1}\psi(r_{d,e})L_{j_{de}} .
\]
Thus the corresponding implementing multiplier is
\(a_m(d,e)=m(j_d,j_e)^{-1}v_{de}(r_{d,e})\psi(r_{d,e})^{-1}\).
Dividing \eqref{eq:fu-parameter} by this expression gives
\[
 a_\lambda/a_m=\partial q,\qquad
 q(d)=\chi(f d^{-1}n_d).
\]
Indeed \(\chi((de)^{-1}r)=\psi(r)/v_{de}(r)\) for \(r\in R_0\)
by stabilization, and \(fr=r\). This proves the assertion on a
stabilizer. To extend the graded comparison to its orbit, fix a
base label \(\psi_*\) and write \(\iota_*\) for the product-preserving
identification of the stabilizer lines given by the cochain \(q\).
For each label \(b\) choose a transporter from \(\psi_*\) to \(b\)
and units \(R_b,S_b\) on its lines in the two systems, taking the
identity units at \(\psi_*\). For an arrow \(U:b\to b'\) in the first
system put
\[
       \iota(U)=S_{b'}\,\iota_*(R_{b'}^{-1} U R_b)\,S_b^{-1}.
\]
The argument of \(\iota_*\) is a loop at \(\psi_*\). For composable
arrows the intermediate units cancel in both systems, so this
identification preserves degrees and products on the whole orbit.
\end{proof}

\subsection{Comparison on a normal subgroup and ordinary unramified twists}
\label{sec:fu-twists}

First, \eqref{eq:fu-m} is the scalar \(M_{z^0}\) of the
geometric slant calculation. Indeed, on \(\mathcal Z\) one
may discard the auxiliary Weyl factors both in \(w_j\) and
in \(f_T\). The restriction of \(z_{d,e}\) is evaluated
against \(\mu_L\), and the Frobenius commutator is evaluated
against \(f_T w_j^{-1}\lambda_j\in Y_I\). The latter evaluation
uses only the projected commutator \(v_e\). In particular the
commutator occurs with a positive exponent in \eqref{eq:fu-m}.
When the \(v_d\) are a homomorphism into the ambient central
torus fixed by the acting degrees, moving the mixed factor to
the opposite order by the cochain below gives the inverse sign
used in the permutation torus coordinates of \cite[\S14]{Seed}.

Let \(E\triangleleft D\) denote the internal degrees, with
\(\Gamma_E=\gamma^{-1}(E)\). We compare the graded intertwining lines before choosing a simple
module over this subgroup.
Use the product-preserving identification on each orbit constructed
in the proof of Lemma~\ref{lem:fu-multiplier}.

Restricting the resulting system to the \(E\)-arrows gives a
bijection of simple multiplicity modules over the internal
orbits. On the parameter side these are precisely the full
enhancements above the given data, by Clifford theory applied
first to the rigid central character and then to the connected
enhancement. On the degree side these are simple modules of the
twisted degree algebra of \(\Gamma_E\), by restriction to
\(R_0\) followed by induction from character inertia. One may
fix the central lattice scalars throughout and work on the
resulting finite orbits. To see the external action on these simples, write a module
as a family of spaces on one internal orbit with its internal
line actions. For a single degree outside \(E\), conjugate each
internal line by an arrow in that degree. The result is again
internal by normality. The chosen arrow and its inverse occur
together, so its scalar normalization cancels. The preceding
identification of lines respects this operation. Changing the
representative of the external degree by an internal arrow
gives an isomorphic internal module. This proves equivariance
even when the external action permutes the connected labels.

Here are details ensuring that unramified twists are included
in this choice. By Lemma~\ref{lem:res}, \(P=\pi_1(M)_I\) is
free. Consequently
\(D_P=\operatorname{Hom}(P,\mathbb C^\times)=Z(\wh M)^I\)
is connected, lies in \(K\), and is central there. Restriction
of characters along \(D_P\subset Z(K)\) gives \(N\to P\),
compatible with the two maps from \(Y_I\). Thus \(k(j)\)
is the image of \(n_j\). The action of \(D\) on \(P\) factors
through the external group because an internal conjugator fixes
the ambient centre. For \(i\in\Gamma_E\),
\(k(i)\) belongs to \(P^f\), as follows by projection of the
degree relation to the ambient lattice. Indeed a purely internal
component acts by an ambient inner automorphism and fixes the
ambient cocharacter degree of \(\mu_L\) modulo ambient coroots.
In the mixed equation the difference consequently projects to
zero in \(P\). There is no fixed-point condition on \(k(j)\)
for a general external return.

Let \(\widetilde U\subset D_P\) be the full inverse image of
the desired group of unramified characters on \(P^f\). Use
\[
        D'=\widetilde U\rtimes D,\qquad
        \Gamma'=\widetilde U\rtimes\Gamma .
\]
The full inverse image supplies representatives of all character classes. We let \((u,d)\)
act by the inverse character twist after the based action.
Pull back \(z,n_j\) to these groups and set
\(v'_{(u,d)}=u^{-1}v_d\). The relations
\eqref{eq:fu-degree} and \eqref{eq:fu-defect} are unchanged in
form by the crossed product law. The multiplier proof applies
verbatim to these formal degrees, since the based actions still
factor through the original finite group. The induction arguments involve the
internal subgroup and the untwisted external point stabilizers.

For \(J=(u,j),\,J'=(u',j')\) put \(d=\gamma(j)\) and
\(b(J)=u(f k(j))\). The new product factor is
\[
 \begin{aligned}
 m'(J,J')
    &=m(j,j')\,u'(f d^{-1}k(j))^{-1}\\
    &=m(j,j')\,(\partial b)(J,J')\,u(f d k(j')) .
 \end{aligned}
\]
The second equality uses \(k(jj')=k(j)+d k(j')\) and
\(fd=df\) on \(P\). Divide the multiplicity operators by
\(b(J)\), which is one on all untwisted degrees. The remaining
extra factor on a second degree \(j'\in\Gamma_E\) is
\(u(d k(j'))\). Thus a pure twist transports an internal
module to the module obtained by multiplying its operator at
\(i\) by \(u(k(i))^{-1}\), exactly the ordinary twist in
this convention. The action is independent of the representative
also on the parameter side. Indeed the annihilator of \(P^f\)
is \((f-1)D_P\), by extending a character from \((f-1)P\).
For \(u=f(t)/t\), a conjugator for the inverse twist is
\(t^{-1}\), which lifts to the ambient covered centre and hence
acts trivially on every internal enhancement. Transport all
choices using the enlarged system and restrict back to untwisted
degrees. This proves equivariance on objects even for combined
returns up to twist.

\paragraph{Toral values.}
On the central translation \(d_\lambda\) of \cite[\S15]{Seed},
the adjoint reference is one since the translation is a central
cocharacter of \(H\) evaluated at the uniformizer. Thus
\(\psi(d_\lambda)=\lambda(h)\) for the connected parameter with
Frobenius coefficient \(h\). Indeed the adjoint parameter
contributes one and the weak twist contributes
\(\chi(n_{d_\lambda})\), using \cite[Prop.~9.2(ii)]{Seed}.
The cochain \(b\) above has value one on \(d_\lambda\).
Hence the toral scalar required of a cochain taking these
multiplicity operators to the finite ones is still precisely
the full toral prescription of \cite[\S\S15--19]{Seed} in
the same finite frame. For example, in the corrected-unit
coordinates there it is \(\Omega_0(u_\lambda)\). A change
of frame on either side must be included in this formula.
The calculation determines the auxiliary multiplier and its
toral coordinates. Comparing it with the finite multiplier
requires a cochain having those prescribed values.

\section{The full cochain and the two cuspidal objects}\label{sec:assembly}

We now assemble the two products. In the preceding sections the
letter \(m\) was used for a lift of \(\mu\) in the torus
calculation and for a multiplier in the auxiliary calculation.
Here we denote the latter by \(m_{\rm aux}\). The linear and
component projections of a degree \(j\) are \(w_j\) and
\(d=\gamma(j)\), respectively. The internal group \(\Gamma_E\)
of Appendix~\ref{sec:fu-twists} is \(\Gamma_0\).

\begin{proposition}[Comparison on the full group of returns]\label{prop:relative}
Let \(\alpha=a_s^{-1}\) and \(\beta=m_{\rm aux}\) on the group
\(\Gamma\) of a resolved seed. With the simultaneous choices
above one has, for every ordered pair \(j,k\in\Gamma\),
\begin{equation}\label{eq:full}
 \frac{\alpha(j,k)}{\beta(j,k)}
       =\partial\bb(j,k),\qquad
 \bb(j)=\frac{b_{\fin}(j)}
               {\epsilon(j)\exp(2\pi\mathrm i C(j))},
 \qquad \bb|_{\GLin}=b_0.
\end{equation}

In the corrected-unit section on toral degrees
\(\bb(d_\lambda)=\Omega_0(u_\lambda)\).
In particular \(b_0\) satisfies \eqref{eq:internal} and
\eqref{eq:mixed}.
\end{proposition}
\begin{proof}
The root system used for the two products is that of the
resolved Levi with its external based automorphisms. The
additional roots of \(J\) enter only in \eqref{eq:tits}.

\newpart{The two sign systems.}
Use \(\G\times\langle F\rangle\) and \(M_z\) of \eqref{eq:tc-slant}.
The chamber representatives satisfy \eqref{eq:cross} on \(\G\), so
\(t_j=\lambda_j,\ t_F=\mu_L\) give the crossed translation there.
Here \(\mu_L\) denotes the lattice element of Appendix~\ref{sec:geodeg}.
For every element \(h\) the displacement \(t_h-(1-h)x\) is
central in the real Levi apartment. Consequently both the Levi
and auxiliary root forms kill it. The two decompositions of
the same section defect in Appendix~\ref{sec:tits-canc} yield
\[
     M_{z_K}M_{z^0}=M_{z_M}M_{\partial a},\qquad
     M_{z^0}=\beta .
\]

The second identity follows from \eqref{eq:tc-matched} and
\eqref{eq:fu-m}, including the commutator with the Frobenius lift
in the second slot. Use Lemma~\ref{lem:tc-sign} on the
two sign systems to choose
\(\partial\epsilon=M_{z_M}/M_{z_K}\) on \(\G\).
Both primitives can be chosen on the quotient by pure central
translations of trivial linear and component degrees. Those
translations act trivially and are annihilated by the forms.
Hence \(\epsilon(d_\lambda)=1\). This argument leaves the torus
cochain \(a\) of \eqref{eq:tc-residue} inside \(M_{\partial a}\),
as required when inertia acts nontrivially. The representatives
are normalized with \(a_{d_\lambda}=1\).

\newpart{The common torus product.}
Use the lifts of \eqref{eq:tame-lifts} and the same
\(D^T(j,k)=\exp V_{j,k}\) of \eqref{eq:tame-monomial}
in both calculations. Proposition~\ref{prop:tame-comp} applies
to any two returns. In particular it uses the ordered expression
\(k^{-1}y'_j+y'_k-y'_{jk}\) and the commutation of the linear
actions with \(f\) and inertia. With \(c_{\rm tor}(j)=\exp(2\pi\mathrm i C(j))\)
we obtain from \eqref{eq:tame-cohomology}
\[
              \beta=\partial(\epsilon c_{\rm tor})\,\theta(D^T).
\]

\newpart{The finite product.}
For these same lifts, the two applications of
Lemma~\ref{lem:tp-torus} in Proposition~\ref{prop:tp-primary}
give
\begin{align*}
 \theta(d(j,k))&=(\partial b_{\rm amb})(j,k)\theta(D^T(j,k)),\\
 \theta(d(j,k))a_s(j,k)&=(\partial b_{\rm res})(j,k).
\end{align*}
For the first application each return fixes the marked semisimple
point. For the second, the ratio on the regular-embedding lift is
\(j(\wt s)\wt s^{-1}\), a character of the quotient torus,
including when \(j\) has external degree. The resulting character
factor on the second representative is \(\eta_j(\sigma_{b_j}Q_k)\)
in \eqref{eq:tp-finite}. Thus both applications use the full
group, and \eqref{eq:tp-as} uses the genuine operators for its
finite pinned image. It follows that
\(\alpha=(\partial b_{\fin})\theta(D^T)\) with
\(b_{\fin}=b_{\rm amb}/b_{\rm res}\). Division gives
\eqref{eq:full}. Restrict to internal pairs for
\eqref{eq:internal}. For \(i\in\Gamma_0\) and \(j\in\Gamma\)
take the ratio at \((j,i)\) and \((jij^{-1},j)\). The values
at \(j\) and \(ji\) cancel, giving \eqref{eq:mixed}.

On \(d_\lambda\) the numerator of \eqref{eq:b0} is the
inverse of the lifted finite character on the reduction of
\(R^{\rm tor}_{d_\lambda}u_\lambda^{-1}\). The denominator
is \(c_{\rm tor}(d_\lambda)\). Identity
\eqref{eq:tame-centre} gives exactly the stated value. This
also proves that a change of the integrated torus unit on
such a degree cancels in the ratio.
\end{proof}

\subsection{From the cochain to the two sets of constituents}\label{sec:const}

We apply Clifford theory to the two systems of operators and use
the cochain on the full group of returns to compare their transport. A
\(\beta\)-module below means that the
operators multiply by \(\beta\). We use the actual central
scalars on the valuation lattice. After fixing them the
internal calculation is finite, by the central descent in
\cite[\S9]{Seed}. Equivalently one can retain the entire lattice
and work with all finite-dimensional simple coefficients.

\paragraph{Rational side.}
Here \(L_i\) denotes the rational multiplicity operator \(X_i\)
of Section~\ref{sec:class}. Let \(\Pi\) be the cuspidal character of the finite regular
embedding lifting the chosen connected packet. Put
\(A_0=\ker(k|_{\Gamma_0})\). The finite ratio construction
identifies \(A_0\) with the self-twists of \(\Pi\) trivial on
\(N\). Indeed a geometric transporter yields its ratio in
the dual of \(\mathbf Y/\mathbf N\) and fixes the connected
label. Conversely a self-twist returns the lifted series and
the connected label. Its rational conjugator projects to a
transporter downstairs, unique modulo \(\mathbf C(\kk)\) by
connectedness of the upstairs centralizer and Lang for the
kernel torus. The same reasoning over any prescribed ambient
and external degree gives the finite transporter used in
Appendix~\ref{sec:tp-primal}. By \cite[Prop.~6.2]{JD} the finite
operators \(S_j\) multiply genuinely and the \(S_i\),
\(i\in A_0\), span \(\End_N(V_\Pi)\). The latter assertion
also follows by decomposing the endomorphisms according to
the finite quotient characters and applying Schur's lemma.

On a full vertex coefficient \(V\) over the seed take its
packet part and the space \(\Hom_N(V_\Pi,V)\). If \(b_j\)
is the ambient degree including the external part, set
\(U_j=\Pi(y_{b_j})S_j\) in the notation of \eqref{eq:tp-as}.
For \(j\in\Gamma_0\) the operator is
\[
                  L_j(\xi)=V(n_{b_j})\,\xi\, U_j^{-1}.
\]
It has multiplier \(a_s^{-1}\). The formula uses the packet
inertia group first if the full fixer moves the packet.
The inverse takes diagonal \(A_0\)-invariants in the tensor
product with \(V_\Pi\), using \(S_i\) and \(L_i\) on the
two factors, and then induces from packet inertia. Indeed
evaluation is invariant under \(S_i\otimes L_i\), and
the eigenspace decomposition of \(V_\Pi\) with distinct
\(N\)-constituents makes evaluation an isomorphism onto the
packet part. For a lift of an ambient degree use
\(U_j\otimes L_j\) on the invariants. A change of lift
inserts an internal diagonal operator and multiplication
restores the original section defect. This is the source
equivalence of \cite[Prop.~6.5]{JD}. Thus we have all simple
\(a_s^{-1}\)-modules of \(\Gamma_0\), with their original
multiplicity spaces.

For an external degree \(j\) transport the inducing
representation by the chosen representative \(n_{b_j}\)
and the source of the Hom space by \(U_j\). Compare this
transport followed by an internal arrow of degree \(i\)
with the internal arrow \(jij^{-1}\) followed by transport,
using \(ji=(jij^{-1})j\). In the two products the section
defects act by the actual neutral representation. Cancelling
them in the Hom formula gives precisely the conjugation
ratio \(a_s(j,i)^{-1}/a_s(jij^{-1},j)^{-1}\). Equivalently,
use the transport map \(D_j\) on the Hom spaces, given by
the transport of the target followed by composition with
\(U_j^{-1}\). Then
\[
 D_j L_i D_j^{-1}
     =\frac{a_s(j,i)^{-1}}{a_s(jij^{-1},j)^{-1}}\,
                L_{jij^{-1}}^{\rm transported}.
\]
A scalar in \(D_j\) disappears here. Packet induction commutes
with this transport by conjugating the coset variable.
The same change of variables applies to compact induction
to \(M(F)\), with uniqueness of the full type as in
\cite[\S9]{Seed}.

\paragraph{Parameter side.}
For a fixed connected parameter, the saturated neutral group in
the covered centralizer is generated by the inverse image in
the connected cover of its \(K\)-centralizer and by the
ambient fixed central preimage. We pass to components throughout.
Fix its simple representation in the prescribed rigid sector.
The internal Clifford correspondence first retains the
stabilizer of the sector, then of the connected class and
enhancement. On returning the connected seed this is precisely
the stabilizer of \(\psi\) in \(E\) for \eqref{eq:fu-label}.
In fact a returning conjugator must preserve the inertial
element and Frobenius component. Its action on the connected
parameter is \(h\mapsto v_d d(h)\), followed by \(K\)-conjugacy.
Its action on the enhancement is by the same conjugator in
the plus group. Conversely a return of that enhanced connected
class gives such a conjugator. All elements outside the sector
or seed stabilizer are accounted for by induction over the
corresponding orbit, exactly as in \cite[\S\S11,20]{Seed}.
The product description with the ambient centre determines the central character.

By Lemma~\ref{lem:fu-multiplier}, restriction to the
\(E\)-arrows gives the full enhancements as the simple
\(m_{\rm aux}\)-modules of \(\Gamma_0\). More explicitly a
simple module restricts to \(R_0\) with one \(E\)-orbit of
characters. Above \(\psi\) its space is a projective module
for \(E_\psi\) with multiplier the inverse of the implementing
multiplier of the saturated neutral constituent. Tensor with
that constituent and induce to obtain the enhancement. The
inverse is its actual Hom multiplicity. This also proves
exhaustivity, since every connected coefficient above the
seed is represented by a character of \(R_0\), and the
connected bijection preserves cuspidality. The connected
cuspidality test is unchanged on induction over components.
On restriction to the connected Weil centralizer the
constituents are precisely translates of those in the original
test, with multiplicity. This is the component criterion of
\cite[Def.~2.6.1]{DS}.

The line comparison of Appendix~\ref{sec:fu-twists} gives
the same transport description with conjugation ratio
\(m_{\rm aux}(j,i)/m_{\rm aux}(jij^{-1},j)\). Indeed the
internal algebra uses the \(E\)-arrows and conjugating by a
single \(D\)-arrow is precisely the operation on the internal
orbit of connected enhancements used there.

\paragraph{The choice on the orbit.}
Pass from the auxiliary to the finite multiplicity operators by
\(L_i=b_0(i)W_i\) for \(i\in\Gamma_0\). By
Proposition~\ref{prop:relative} and Lemma~\ref{lem:mixed}
this identifies all internal simples and their transport by
each external degree.

An ordinary character \(x\) of the unramified orbit acts on
the rational coefficient at \(i\in\Gamma_0\) by
\(x(k(i))\). It commutes with this rescaling. On the dual side
Appendix~\ref{sec:fu-twists} gives the identical action, using
the inverse of the twist there for this convention. The
representative group of twists in that argument ensures that
one comparison is used even when a twist permutes the
connected characters inside an internal orbit. Thus we have
equivariance on the full seed orbit. Choose one such comparison
per \(A\)-orbit of seeds and transport to the others. A change
of the transporting arrow is a return, already compared on
the full internal simple modules. Hence the assignment is
independent of that change on isomorphism classes.

\subsection{Central values and removal of the resolution}\label{sec:centraldescent}

For a toral translation the two scalar coordinates are related
by Proposition~\ref{prop:relative} and the final calculation in
Appendix~\ref{sec:fu-twists}. Thus the corrected finite coordinate
on a connected character space is
\(\Omega_0(u_\lambda)\lambda(h)\). In particular for an actual
central element \(s_\lambda\) of degree \(\lambda\), the
ratio \(s_\lambda/u_\lambda\) is in \(U(F)_0\) by equality
of integral degrees. In the Hom formula the operator for the
actual central element therefore inserts the lifted unit value
\(\Omega_0(s_\lambda/u_\lambda)\). Its scalar is
\(\Omega_0(s_\lambda)\lambda(h)\). Equivalently one may
choose \(u_\lambda=s_\lambda\) for this one calculation.
The resulting scalar is the full parameter
central character by projection of the lifted Weil map to the
dual of the centre of \(M^\sharp\), as in \cite[\S\S17,20]{Seed}.

The projection of a lift of \(h\) evaluates by \(\lambda(h)\)
because the two toral degrees in the enlarged lattice agree.
Changing that lift gives a quotient character trivial on the
original centre. An actual central element of zero degree
acts by the finite character on units, already matched. All
central elements are covered, including those outside the
connected centre, since each belongs to the marked torus and
has real central degree. In this paragraph a translation uses
only the lattice \((Y_I\cap V_M)^f\). The whole fixed lattice
of the chamber-corrected torus can be larger.

Return to the notation \(M_1\to M\) of Appendix~\ref{sec:resolution}.
Inflation identifies the desired representations with those
trivial on \(T_0(F)\). By the central calculation the matched
parameter projects to the trivial class in the dual torus of
\(T_0\). Conjugate to make this projection identically one,
by lifting a torus coboundary, so the parameter factors through
the old dual Levi. Equivalence, relevance, enhancement and
cuspidality are reflected by \cite[\S10]{Seed}. We check
transport also. On the rational side a rigid transporter
downstairs lifts to one upstairs. There is an upstairs element
in each external degree by invariance of the lifted rigid Levi
class, and surjectivity on the neutral groups then gives the
assertion for every element of that degree. The kernel acts
trivially. On the dual side we can use the old conjugators
inside the new plus group. The old neutral group is enlarged
by the covered fixed centre, acting by the prescribed character.
This is the centralizer product in the lifting proposition of
\cite[\S10]{Seed}. That character is invariant under the
external action because the lifted rigid class is fixed.
Consequently transport of the extended enhancement restricts
to transport of the original one.
Ordinary unramified characters inflate to ordinary unramified
characters and equivalence is reflected after each twist.

\subsection{The choice for a supercuspidal block}\label{sec:superchoice}

For \(M=J\) we have no external normalizer to compare.
We construct a twist-equivariant normalization of the supercuspidal
map in \eqref{eq:global} directly from the supercuspidal datum.
In this subsection \(E\) denotes the internal component group of
that construction. We use the permutation torus coordinates of
\cite[\S14]{Seed}.

\begin{proposition}[An equivariant choice for the seed]\label{prop:twist}
The choices in \cite[Thm.~9.1]{Seed} can be made so that
\begin{equation}\label{eq:twist}
 \ell_J(x\otimes\pi)=z_x\,\ell_J(\pi)
   \quad (x\in X_{\rm wnr}(J)).
\end{equation}
Here \(X_{\rm wnr}\) denotes weakly unramified characters.
For the main theorem we use its identity component.
\end{proposition}
\begin{proof}
Work first on the resolution of \cite[\S10]{Seed},
suppressing the subscript $1$. There $P=\pi_1(J)_I$ is a
permutation lattice, $f$ denotes Frobenius,
$X_{\rm wnr}(J)=\Hom(P^f,\C^\times)$ and
$D_P=\Hom(P,\C^\times)\subset Z(K)$, where $K$ is the connected
inertial centralizer. In the auxiliary unramified group \(H\)
with dual \(K\) the dual of \(D_P\hookrightarrow K\) is
\(a:H\to S_P\) with \(X_*(S_P)=P\). Write \(\Theta\) for the
adapted Frobenius action. Put
\[
 X=\ker\big(X_{\rm wnr}(J)\longrightarrow
                  \Hom(Z(J)(F),\C^\times)\big).
\]
It is finite. The central cocharacters span the rational valuation
space by the central isogeny from the connected centre to the
abelianization and averaging. Thus their degrees have finite index
in $P^f$. Since $P^f$ is primitive in $P$, a retraction of lattices
gives a multiplicative lift $x\mapsto\widetilde x$ of $X$ to $D_P$.

Fix the frame and rigid stabilizer of \cite[\S\S11--14]{Seed}.
In these coordinates the section correction \(v_e\) takes
values in the fixed torus for the \(E\)-action on \(D_P\).
Use \(k\) and \(\gamma\) for the valuation and component maps
of this internal group, and \(c\) for the fixed comparison
cochain on its valuation image in \cite[\S\S15--20]{Seed}.
Twisting the Frobenius coefficient $h$ by $\widetilde x$ leaves
inertia, $Kn$, the connected centralizer and the covered centralizer
equations unchanged. The auxiliary connected representation changes
by the character evaluating $x$ on the degree of $a:H\to S_P$,
by Condition~2.B of \cite{Fuj}. This character is trivial on
connected parahorics. Consequently we work on the same connected
parahoric seed orbit, allowing the connected full character to vary.
A twist may return the full character up to an $E$-arrow. We include
these returns in the component action below.

\smallskip\noindent
\emph{The component action on finite returns.}
Use $D=E\times X$ and
\[
 v'_{(e,x)}=v_e\widetilde x,\qquad
 H'=\{(h_0,(s_i)_{i\in D}):a(h_0)=\textstyle\prod_i s_i\}
       \ \subset H\times S_P^D.
\]
Here $E$ acts on $H$ as in \cite[Prop.~14.1]{Seed}, $X$ acts
trivially on $H$, and $D$ permutes the slots on the left. This
preserves an $F$-splitting, since the action on $H$ does and $a$
is invariant. The $v'_d$ form a homomorphism into the fixed central
torus for this component action. On the dual
\[
 K'=(K\times D_P^D)/\{(s^{-1},(s)_i):s\in D_P\}
\]
take the central Frobenius coordinate $\xi_i=(v'_i)^{-1}$. Then
$(d\xi)_i/\xi_i=v'_d$. The equation between parameters in component
$d=(e,x)$ is consequently
\[
 h'=y\,e(h)\Theta(y)^{-1}v_e\widetilde x,\qquad y\in K,
\]
together with the transported Deligne equation. To see this between
distinct objects, split off the complementary torus by omitting the
identity slot. Its conjugating coordinate must be Frobenius fixed,
and the displayed equation is the remaining $K$-coordinate.

The rigid lift in \cite[Prop.~14.1]{Seed} works with $l=|D|$.
Explicitly take a diagonal $l$-th root of $a(z_H)$ after enlarging
the finite band of the auxiliary torus. Such a root exists in the
direct limit by divisibility of
$\ker(\operatorname{av}_f:P_\Q\to P_\Q^f)/(1-f)P$, where
$P_\Q=P\otimes\Q$. Correct the representing coboundary by an
$l$-th root over $\bar F$. The lifted band consists of
$(z,(s)_i)$ with $z\in Z_H$ and $s^l=a(z)$. Every original rigid
transporter lifts by putting its rational $S_P$-coordinate in one
slot. In particular $(1,x)$ has a lift with connected coordinate
one. The connected cover in the original problem embeds in the new
one, since the map after dividing by these bands has connected torus
kernel. The extra fixed central preimage acts by the lifted rigid
character, with the original character on the intersection. Restriction
undoes this enlargement. The old section defects and their primitive
$t_0$ on $E$ are unchanged, and conjugation by the pure $X$-arrows
fixes the $E$-lifts on the dual side. Thus on restriction to $E$ the
dual action of $x$ is precisely the central twist with its original
enhancement.

\smallskip\noindent
\emph{The action on coefficients.}
In the enlarged group the degrees over the original returns are
$(g,x)$ with component $(\gamma(g),x)$ and valuation $k(g)$.
The extra pure $X$-arrows have valuation zero. In the permutation
coordinates choose the lift putting $k(g)$ in the identity slot.
The sum-zero kernel acts by $\prod_i(v'_i(m_i))^{-1}$. Evaluating
the section defect $d\,j(k(h))-j(k(h))$, with $j$ the identity-slot
inclusion, gives the product
\begin{equation}\label{eq:mx}
 W_{g,x}W_{h,y}=
       v_{\gamma(g)}(k(h))^{-1}x(k(h))^{-1}W_{gh,xy}.
\end{equation}
This product applies to arrows between connected representations
as well as to arrows fixing one. Transport of an $E$-coefficient by $(1,x)$ uses
inverse conjugation, so
\[
 W_{1,x}^{-1}W_{g,1}W_{1,x}=x(k(g))W_{g,1}.
\]

Apply the graded comparison of \cite[Prop.~5.9, Cor.~5.10]{Fuj}
to the stabilizer of one connected object on each enlarged orbit,
using \cite[Prop.~9.2(ii)]{Seed}. Its hypotheses apply to $H'$
and the finite splitting-preserving group $D$. Conditions~2.A and
2.B identify the connected objects by pullback and the twist $\xi$.
The restriction argument in Appendix~\ref{sec:fu-twists} gives comparisons on the $E$-orbits
intertwining these $X$-transports, including loops. Restricting
\eqref{eq:mx} to $x=y=1$ gives exactly the old multiplier. Therefore
removal of the extra torus by the inverse formula of
\cite[(20.1)]{Seed} gives an allowed choice of the original graded
maps. All subsequent finite operators are multiplied by $x(k(g))$,
since the same $c$ works before and after this change. The ratio in
\cite[(17.3)]{Seed} is unchanged, as the numerator and connected
full-character denominator both acquire $x(i(\lambda))$.
The connected finite character is unchanged. The full-type formula
and compact induction now give \eqref{eq:twist} for $X$.

\smallskip\noindent
\emph{Extension from the finite kernel.}
On each orbit of occurring full central characters take a
representative fibre. On it use the $X$-equivariant comparison just
constructed. Transport this comparison to the other fibres by
\eqref{eq:twist}. The two actions on central characters agree by
central-character functoriality. Two transports to the same fibre
differ by $X$, so the definition is independent of transport.
It is bijective since each fibre map is. Equivalently one transports
the graded map for the connected full character, keeping $c$ fixed
as above.

Finally inflate weakly unramified characters through the original
resolution. By Kottwitz functoriality they remain weakly unramified
and their central cocycles map to the inflated ones under the dual
inclusion. They are trivial on the kernel of the resolution.
Faithful lifting, full central-character descent and surjectivity
in \cite[Lemma~10.1, Prop.~10.2 and \S20.4]{Seed} therefore give
\eqref{eq:twist} downstairs.

\end{proof}

\section{Comparison on non-singular blocks and supercuspidals}\label{sec:ns}

\begin{lemma}\label{lem:nonsingular}
The depth-zero cuspidal bijection in Theorem~\ref{thm:orbits}\textup{(i)} matches
the non-singular subsets of \cite{SX}. This also holds for
the choice on the supercuspidal locus in Section~\ref{sec:norm}.
\end{lemma}
\begin{proof}
First start with a non-singular cuspidal parameter. Its Deligne
\(\mathrm{SL}_2\) is trivial. This condition and discreteness
are preserved in the central resolution, by \cite[\S10]{Seed}.
The connected centralizer \(K=C_{\wh M}(\mathfrak t)^\circ\)
on the resolution is a torus. Indeed if \(K_{\der}\) had
positive rank, its semisimple Frobenius automorphism would
stabilize a Borel pair. The sum of the simple coroots in a
single orbit would give a nonzero fixed cocharacter in the
derived group, contradicting discreteness. Conversely, if \(K\)
is toral then the connected Deligne image in it is trivial.

The torus in the matched representation datum is maximally
unramified and elliptic modulo the centre by the fixed-centre
equality. We verify non-singularity on its parahoric units.
For a ray of restricted roots write \(\lambda_O\) for the
sum of the absolute coroots on the corresponding inertia
orbit, using the short orbit in the multipliable case. Set
\(z_O=\lambda_O(t)\). The \emph{global} calculation of
\cite[Prop.~11.3]{Seed} gives
\[
 \begin{array}{c|c|c}
 \text{configuration}&\text{restricted coroots on the ray}
             &\text{condition from torality of }K\\ \hline
 \text{single nodes}&\lambda_O&z_O\ne1\\
 \text{\(A_2\) edges}&\lambda_O,\ 2\lambda_O&z_O\ne1,-1 .
 \end{array}
\]
Here in an edge the coroot of the sum is the sum of the two
coroots. The factor two for the shorter restricted root follows
by pairing with that root. In particular every restricted coroot
has nontrivial evaluation. By the marked unit
pairing \cite[Lem.~11.2]{Seed}, after the norm from an unramified
extension splitting the unramified part of the torus, the
character on each such coroot is nontrivial on units. This
follows equally by restricting the torus parameter to that
extension and evaluating inertia. Transitivity of norm gives
the same nontriviality over a smaller field of definition.
This is the \(F\)-non-singularity condition
\cite[Def.~3.1.1]{Kal}.

In the connected finite quotient \(\mathbf C\) is toral by the
local comparison. Thus the connected type belongs to the signed
Deligne--Lusztig character for the marked torus with this unit
character. Indeed the connected centralizer of the rational
semisimple point is the torus itself, so the rational series
uses just this dual torus, and its constituents occur in that
character. These assertions concern the seed and hold for every
choice of the full coefficient above it.

Return from \(M_1\) to the original Levi. The marked torus maps
onto a maximal torus with the same adjoint image, preserving
ellipticity and maximal unramifiedness. The central kernel \(T_0\)
is unramified, so the sequence on inertia-invariant cocharacter
lattices is exact by \(H^1(I,X_*(T_0))=0\). These are the lattices
of the connected residual tori. The affine root groups are
unchanged. We obtain the central quotient with connected torus
kernel on the connected reductive quotients, as in
\cite[\S10]{Seed}. The unit character is trivial on the kernel
units by the matched central character, and descends by Lang.
The restricted coroots and their evaluations agree. The connected
Deligne--Lusztig character also descends, since the Lang variety
modulo the rational kernel computes the lower one. Indeed the
unipotent radicals map isomorphically, and lifting the defining
Lang equation only requires Lang surjectivity in the kernel
torus.

Finally the full torus can have components not supplied by the
centre. Fix the actual scalars on the lattice of split central
uniformizers. It has finite index in the free degrees of the
torus by ellipticity, and intersects the parahoric trivially.
Extend the unit character with these scalars and sum over its
finitely many extensions to the full torus. In the full
Deligne--Lusztig construction this gives precisely induction
of the connected character to the full fixer with those central
scalars, by \cite[Lem.~2.6.1 and Cor.~2.6.2]{Kal} and
\cite[(2.3)--(2.5)]{SX}. Equivalently first take the right
character space for the connected torus on the Lang variety
and then decompose it under the remaining finite abelian
quotient. The two central actions agree, so the same argument
works after imposing the prescribed central scalars. Every
extension is non-singular by the unit test. Frobenius
reciprocity places the given full type in at least one such
representation. This proves the inclusion from the parameter
side.

Put $U=X_{\nr}(M)$ and let $U^\vee$ be the torus of ordinary
unramified twists of the dual Levi. The two non-singular loci are
unions of orbits of these tori. On the representation side an
unramified twist leaves the coroot tests on units unchanged. On the
parameter side it preserves discreteness and the triviality of the
Deligne homomorphism. By \eqref{eq:cov} the inclusion just proved induces an
injection
\[
  \Phi^{+,Z}_{0,\cusp,\ns}(M^*;\chi_{z_M})/U^\vee
       \ \lhook\joinrel\longrightarrow
  \Irr_{0,\cusp,\ns}(M(F))/U .
\]
The right-hand set is finite. There are finitely many vertex orbits
and connected cuspidal types. For each full fixer the split central
lattice has finite index in its free valuation degrees. Restriction of
$U$ to this lattice is surjective by the isogeny on split central
directions. After fixing those scalars there are only finitely many
full coefficients, by the finite quotient argument of \cite[Lemma 9.3]{Seed}.
By \cite[Thm.~4.8 and Rem.~4.9]{SX} the two orbit sets have the same
cardinality. Inversion on the twist torus preserves the orbits,
and the change of rigid coordinates described below, when needed,
induces a bijection on orbit sets. The injection is therefore onto.
Since the original inclusion is saturated, equality follows on the
full sets.
\end{proof}

\subsection*{Reciprocity and rigid relevance}

Write $\SX_J^{\rm nat}$ and $\Kal_J^{\rm nat}$ for the enhanced
outputs of \cite{SX} and \cite{Kal} in their geometric reciprocity
convention, before any change of rigid coordinates.

\newpart{Coordinates for the rigid character.}
Throughout the paper $\SX_J$ and $\Kal_J$ denote these outputs
expressed in the sector $\chi_z$ of the chosen rigid inner twist
of $J$. When the rigid pairing is fixed, we simply use the native
outputs. If the entire class-field convention is reversed, including
the rigid pairing, the native character is $\chi_z^{-1}$. In this
case put
\[
 I_J[\varphi,\rho]=[\varphi,\rho^\vee],\qquad
 \SX_J=I_J\circ\SX_J^{\rm nat},\qquad
 \Kal_J=I_J\circ\Kal_J^{\rm nat}.
\]
The choice of Frobenius alone does not determine the rigid pairing.
Use one convention for all groups in the tower and their Levis, even
when the rigid character has order two. We construct the packets and
compare the pushouts in native coordinates, before applying $I_J$ if
required.

Here is the sign calculation for a simultaneous reversal.
For a torus, inversion of the fundamental class inverts both torus
reciprocity and the Tate--Nakayama pairing. For rigid classes one must
also compare the bands. In the finite-level construction of
\cite[\S\S4.4--4.6]{TI-Rigid}, replace the fundamental cocycles $c_k$
by $c_k^{-1}$ and the root sections $l_k$ by
$x\mapsto l_k(x^{-1})^{-1}$. Thus $l_kc_k$ is replaced by its inverse.
The formulas for the gerbe cocycles $\xi_k$ and the transition
cochains $\alpha_k$ then replace each by its inverse. The maps
\[
            (u,\gamma)\longmapsto(u^{-1},\gamma)
\]
identify the two towers, inducing the identity on the Galois quotient.
In the formula preceding \cite[Lemma~4.7]{TI-Rigid} the band factor
$\phi_{\bar\lambda,k}(u)$ and the cochain factor involving $l_kc_k$
are therefore both inverted after pullback. Consequently the new
torus representative indexed by $\bar\lambda$ pulls back to the old
one indexed by $-\bar\lambda$. This leaves the underlying inner twist
unchanged for corresponding cocycles and inverts the associated
character, including on the covering kernel. Toral representatives
and functoriality in \cite[\S\S4.6--4.7, Cor.~5.4]{TI-Rigid} give the
assertion for the reductive group. This argument concerns a change of
class-field convention. It never inverts a nonabelian cocycle pointwise.

\newpart{Transport.}
Use positive Kottwitz degrees. For $D_M=Z(\wh M)^{I_F}$, the class
of an unramified cocycle $b$ is read in $(D_M)_{\Fr}$. Evaluation
on inverse Frobenius elements gives
\begin{equation}\label{eq:reciprocity}
 [b(\Fr_{\geo})]=[b(\Fr_{\ar})]^{-1},\qquad
 z_x^{\ar}=(z_x^{\geo})^{-1}=z_{x^{-1}}^{\geo}.
\end{equation}
Indeed $b(\Fr_{\ar}^{-1})=\Fr_{\ar}^{-1}(b(\Fr_{\ar})^{-1})$.
Here $z_x^{\ar}=z_x$ in \eqref{eq:cov}, and $z_x^{\geo}$ denotes
the geometric torus convention of \cite[\S3.1, (8.21)]{SX}.

Take the Chevalley involution $\Ch_J$ inverting the pinned torus and
acting by inverse transpose on the pinned rank-one groups. It commutes
with the pinned Weil action and extends by the identity on $W_F$.
It preserves standard Levi subgroups and fixes Weyl degrees, since it
fixes the pinned Tits representatives. Use compatible pinnings on the
dual covers and denote the induced map on component groups by $\Ch_J^+$.
On the coordinates specified above put
\begin{equation}\label{eq:enhanced-transport}
       \Tr_J[\varphi,\rho]=
         [\Ch_J\circ\varphi,\rho^\vee\circ(\Ch_J^+)^{-1}].
\end{equation}
The two inversions on the covered fixed centre preserve $\chi_z$.
In the simultaneous convention the composite $\Tr_J I_J$ is simply
covariant transport by $\Ch_J$ on the native enhancement. In particular
one must not apply a further dual in that convention.

The restriction to a standard Levi commutes with the relative
normalizer action and satisfies
$\Tr_M(z_x^{\geo}t)=z_x^{\ar}\Tr_M(t)$.
Boundedness and triviality of the Deligne homomorphism are preserved.
For ordinary central characters the Chevalley involution inverts the
abelianized dual coordinate, and reversing torus reciprocity inverts
the resulting character again. For a disconnected centre apply this
argument to the connected-centre enlargement in the proof of
\cite[Lemma~4.6]{SX} and restrict. Dualizing the enhancement alone
does not change the ordinary central character.

\begin{proposition}[Comparison on non-singular depth-zero blocks]\label{prop:sx}
On the non-singular depth-zero union put $F_M=\Tr_M\SX_M$ on
the inducing supercuspidals and $F_J=\Tr_J\SX_J$ on the ambient
representations. The map $F_M$ satisfies \eqref{eq:cov}. For each
block $\fs$ let $\sdual$ denote the series paired with it by $F_M$.
There is a bijection $b_\fs^{\cmp}:\Src_\fs\xrightarrow{\sim}\Et_\fs$
constructed from rational Langlands data and parameter removal on
tempered representations. With the projection $q_{\rm p}^{0,\cmp}$
obtained by forgetting its simple label, there is a bijection
$\Psi_\fs^{\cmp}:\Et_\fs\to\Et^\vee_{\sdual}$ such that
\[
 F_J|_{\Src_\fs}=(b^\vee_{\sdual})^{-1}\Psi_\fs^{\cmp}b_\fs^{\cmp},
 \qquad q_\vee^0 F_J=\overline F_M q_{\rm p}^{0,\cmp}.
\]
Thus \eqref{eq:lower} holds for these choices, with a bijection of
simple labels over each point orbit. The map $F_J$ matches
temperedness with boundedness. These assertions require no graded
isomorphism between the two stabilizer algebras.
\end{proposition}

\begin{proof}
Equivariance follows from \cite[Thm.~4.8]{SX} and
\eqref{eq:reciprocity}--\eqref{eq:enhanced-transport}. In particular
the map of inducing orbits is algebraic, with matching affine actions
and stabilizers, by the argument of Section~\ref{sec:orbits}. We
construct the source projection and labels before using the ambient
correspondence $F_J$.

\newpart{The point determined by a Langlands datum.}
Write $\pi$ as the Langlands quotient of the normalized induction
from $P=LU$ of $x\otimes\sigma$, where $\sigma$ is tempered and $x$
is a positive real unramified character, strictly positive for $P$.
Allow $L=J$, including real central twists. Choose a representative
$(M,y\tau)$ of the ordinary supercuspidal support of $\sigma$ in $L$,
where $\tau$ is unitary and $y$ is positive real unramified.
The absolute value of the central character of $y\tau$ determines
$y$ uniquely, since the split centre $A_M$ maps isogenously onto
the split part of the abelianization of $M$. A supercuspidal
representation with unitary central character is unitary.
Write $x_M=x|_{M(F)}$ and set
\begin{equation}\label{eq:g-real-projection}
     q_{\rm p}^{0,\cmp}(\pi)=[M,x_M\tau],
     \qquad v=x_M\tau,\qquad X=\log x_M .
\end{equation}
Brackets denote rational conjugacy, or the point orbit after returning
to a marked Levi. The Langlands classification and uniqueness of
cuspidal support make this independent of representatives.
In particular the positive factor $y$ from the
support of the tempered representation has been removed. Only the
Langlands exponent $x$ is retained.

For clarity we describe the inverse construction over a fixed $[M,v]$.
Put $\mathfrak a_M=X_*(A_M)\otimes_{\mathbb Z}\mathbb R$.
As in Section~\ref{sec:wild}, restrict a positive definite form
on the real cocharacter space of a marked maximal torus, invariant
under the absolute Weyl group and the Galois action. Use it to view
$X\in\mathfrak a_M^*$ as a vector in $\mathfrak a_M$.
Let $L$ be its centralizer in $J$, and take $P$ with Levi $L$ for
which $X$ is positive. Equivalently, use the roots vanishing on $X$
for $L$ and the strict inequalities for the radical, in the
Langlands chamber convention. The vector is in $\mathfrak a_L$, so
$x_M$ extends uniquely to a positive real unramified character $x$
of $L(F)$. The polar decomposition of $v$ gives
\[
       K_v=\{a\in N_J(M)(F)/M(F):aX=X,\ {}^a\tau\simeq\tau\}
           =N_L(M)(F)_\tau/M(F).
\]
Indeed a representative fixing $X$ belongs to its centralizer.
The uniqueness in the Langlands classification now identifies the
fibre of \eqref{eq:g-real-projection} with
\[
 \bigl\{\sigma\in\Irr_{\rm temp}(L(F)):
      \text{the unitary part of its cuspidal support is }[M,\tau]_L
 \bigr\}.
\]
Surjectivity follows by taking the indicated quotient. For injectivity,
a conjugacy returning the chosen real exponent lies in $L(F)$, and
conjugation there preserves the class of $\sigma$. This also shows
that the orbit is unitary precisely when $x=1$, equivalently when
$\pi$ is tempered.

\newpart{The simple source labels.}
Apply \cite[Prop.~9.1(i),(iv)]{SX} to $L$ at $\tau$. The condition
on the support of $\sigma$ is exactly membership in the real family
$X_{\nr}^+(M)\tau$ there. We obtain simple right modules of the
twisted graded Hecke algebra with real weights. This equivalence
preserves temperedness by \cite[Prop.~9.5(a) and Appendix~A]{SolEnd},
as in the first step of the proof of \cite[Lemma~10.9]{SX}.
By \cite[Thm.~8.6 and (8.13)--(8.14)]{SolEnd}, parameter removal
on this tempered real family gives a bijection with
\[
                   \Irr_{\rm right}\C[K_v,\natural_\tau].
\]
Indeed the polynomial character at parameter zero is then zero.
Equivalently, the weights at zero form a finite group orbit. A
dominant real representative in the tempered cone, including the
opposite inequalities on the central directions, is zero.
In passing between left and right conventions use the vector-space
dual at both ends, which leaves polynomial characters unchanged.

One can see directly how the twist is retained. In the source
presentation \cite[(8.55)]{SX} take a finite central extension of
the complement killing its multiplier. Before imposing a central
character, restriction of the tempered real simples to the extended
finite Weyl group gives a square nonsingular multiplicity matrix by
\cite[Thm.~6.1]{SolSurvey}. It is block diagonal by the character of
the finite central kernel. Each diagonal block is square and
nonsingular by injectivity and surjectivity. A nonzero term of its
determinant matches each row with one constituent. Take the block for
the required twist. This argument needs neither a preferred constituent
nor uniqueness of the matching.

To identify the rational corner, use the source intertwiner
description \cite[(8.32)--(8.33), (8.36)--(8.37)]{SX} in $L$.
For $g\in N_L(M)(F)_\tau$ the map \({}^g\tau\to\tau\) is an operator
$P_g$ with $P_g\tau(m)P_g^{-1}=\tau(gmg^{-1})$. Extending from a
section by $P_{gm}=P_g\tau(m)$, the relation
$P_gP_h=\natural_\tau(\bar g,\bar h)P_{gh}$ gives exactly
\eqref{eq:conv} on the section. The whole preimage $N_v$ lies in
$L(F)$ by the centralizer calculation above. For $v$ use $x(g)P_g$.
The equality $x(g)x(h)=x(gh)$ keeps the multiplier unchanged,
including the section defect. Thus the labels are simple right
$\cC_v$-modules, or equivalently simple left $A^{\rm p}_v$-modules
by Proposition~\ref{prop:pcorner}. Choose the removal once over each
point orbit and transport the classes as in
Proposition~\ref{prop:lower}. A return acts by an inner automorphism.
This gives $b_\fs^{\cmp}$ with projection \eqref{eq:g-real-projection}
using only the representation side.

\newpart{Recovering the same point on the parameter side.}
Work first with the native geometric outputs of \cite{SX}. Write
$\SX_L^{\rm nat}(\sigma)=(\varphi_\sigma,\rho_\sigma)$.
It is bounded by \cite[Lemma~10.9]{SX}. Its normalized cuspidal
support is the image of $[M,y\tau]_L$ by \cite[Lemma~10.8]{SX}.
The correction from unnormalized to normalized support is a positive
real unramified twist of the inducing Weil part, with the inducing
enhancement unchanged. Indeed the correcting element is a cocharacter
evaluated at $q^{1/2}$ by \cite[Lemma~4.6.6 and Def.~4.6.7]{DS}.
The unnormalized support retains the bounded Weil part, so it is the
unitary part of the normalized support. In particular it is the
native geometric image of $[M,\tau]_L$, including the enhancement.
There is no ambiguity from positive self-twists, since the inducing
self-twist group is finite.

By \cite[Prop.~10.13]{SX}, $\SX_J^{\rm nat}(\pi)$ is the image
in $\Lc J^*$ of $(z_x^{\geo}\varphi_\sigma,\rho_\sigma)$.
The covered Weil centralizer of $z_x^{\geo}\varphi_\sigma$ in
the ambient group coincides with that of $\varphi_\sigma$ in
the Levi. Indeed the hyperbolic part of a sufficiently divisible power
of Frobenius is the corresponding power of the positive twist, whose
centralizer is $\wh L$ by strict positivity. Inside $\wh L$ the twist
is central. Taking preimages gives the assertion on the covers,
as in \cite[(10.22)]{SX}. The local system and its quasi-cuspidal
support are consequently computed in the very same group. The
supporting $L$-Levi is the same inside the ambient group because the
connected central torus defining it contains the split central
directions of $\wh L$ fixed by $W_F$. Thus the only change in
unnormalized support is multiplication by $z_{x_M}^{\geo}$.

Dualizing the enhancement, whether in $I_J$ or in $\Tr_J$,
dualizes the inducing local system. Indeed, Verdier duality
on the induction diagram commutes with proper direct image and
dimension-normalized smooth pullback. It replaces an intersection
complex by that for the dual local system. Transport by $\Ch_J^+$ takes the diagram to that for the
transported parabolic. Both operations therefore commute with the
formation of unnormalized support, with the same operation on the
inducing datum. By \eqref{eq:reciprocity} we obtain
\[
        q_\vee^0 F_J(\pi)=[\Lc M^*,z_{x_M}^{\ar} F_M(\tau)]
               =\overline F_M q_{\rm p}^{0,\cmp}(\pi).
\]
This establishes the equality of projections independently of any
matching of the simple labels.

\newpart{Individual summands.}
By \cite[Thm.~10.4, Prop.~10.7 and Lemma~10.8]{SX} and
equivariance on the inducing data, $F_J$ is a bijection on each
paired block. Over a representative $v$ let $V$ be a source label
and take $\pi$ with $b_\fs^{\cmp}(\pi)=[v,V]$. Write $t=\SX_M(v)$
in the coordinates of \eqref{eq:enhanced-transport}. The output
$\SX_J(\pi)$ determines a simple summand $\mathcal U$ of $\cF_t$
by unnormalized Springer induction. Let $\mathsf D_{\Ch}$ be transport
by $\Ch_J^+$ followed by Verdier duality. Put $t'=\Tr_M t$.
The right label over $t'$ is
\begin{equation}\label{eq:dual-label}
 \begin{aligned}
  \Psi_\fs^{\cmp}[v,V]
     &=[t',\Hom(\cF_{t'},\mathsf D_{\Ch}\mathcal U)],\\
  \Hom(\cF_{t'},\mathsf D_{\Ch}\mathcal U)
     &\simeq\Hom(\mathcal U,\cF_t)
       \simeq\Hom(\cF_t,\mathcal U)^* .
 \end{aligned}
\end{equation}
The first isomorphism uses $\mathsf D_{\Ch}\cF_t\simeq\cF_{t'}$ and
reverses composition. The second uses the perfect pairing given by
composition on the simple object $\mathcal U$. Thus the right action
is precomposition, transported through the anti-isomorphism of the
two \emph{Springer} endomorphism algebras. In native coordinates with
the simultaneously reversed pairing the two dualities cancel.
The dual in \eqref{eq:dual-label} is taken on the Springer
multiplicity space. The construction requires no identification
of this space with the underlying vector space of $V$.

Equivalently $\Psi_\fs^{\cmp}=b^\vee_{\sdual} F_J
(b_\fs^{\cmp})^{-1}$. This is a bijection over $\overline F_M$ by
the projection equality, and so gives a bijection on every fibre.
It descends under conjugacy, since returns act trivially on simple
classes. This proves \eqref{eq:lower} for the displayed comparison
choices. Temperedness follows also directly from
\cite[Lemma~10.9]{SX}, since both changes of coordinates preserve
boundedness.
\end{proof}

\newpart{The parameter multiplier under transport.}
For an enhanced inducing point $s$ with stabilizer identified with
$K_v$, write $\cdl(s)$ for the implementing class of its enhancement
pulled back to $K_v$ as in \eqref{eq:classes}. In particular the
class denoted there by $\cdl(v)$ is $\cdl(F_0(v))$ for the original
inducing map. For geometric and arithmetic points in the same rigid
sector, transport the section by the ambient lift of $\Ch_J$ and
take inverse transposes of the operators in \eqref{eq:conv}. This gives
\begin{equation}\label{eq:inverse-multiplier}
          \cdl(\Tr_M t)=\cdl(t)^{-1}
           \quad\text{in }H^2(K_v,\C^\times),\qquad t=\SX_M(v).
\end{equation}
For a native point in the inverse rigid sector the covariant
transport $\Tr_M I_M$ preserves the multiplier. Both calculations
concern parameter classes alone. The equality with $\cp(v)$ in
Theorem~\ref{thm:main} uses the original inducing map $F_0$.
Proposition~\ref{prop:sx} makes no assumption that $b_\fs^{\cmp}$
agrees with a previously chosen $b_\fs$.

\newpart{Assembly.}
Let $\ell_J^{0,\cmp}$ be $F_J$ on the non-singular depth-zero union
and $\ell_J^0$ elsewhere. By Lemma~\ref{lem:nonsingular} the original
map carries this union onto exactly the series whose inducing
cuspidal parameter is discrete with trivial Deligne homomorphism.
The same is true for $F_J$ by \cite[Thm.~10.4 and Lemma~10.8]{SX}
and the induction argument above. The condition on the Deligne group
concerns the cuspidal support and allows nontrivial Deligne image for
a constituent of a block. Equality of the two image sets proves that
the replacement is a bijection.

For the full comparison use this replacement also when $M=J$.
On those blocks it gives $\Tr_J\Kal_J$ for the compatible packet
choices by \cite[Prop.~10.7]{SX}. Alternatively, replacing only the
blocks with proper inducing Levi preserves the original supercuspidal
restriction by \cite[Lemma~10.8]{SX}. We use the full replacement below.

For any fixed reductions of Section~\ref{sec:wild} put
\[
  \LL_z^{\cmp}\bigl(\E_{\omega,\eta}\pi_0\bigr)
       =J_{\omega,*}\ell_H^{0,\cmp}(\pi_0).
\]
Proposition~\ref{prop:slices} makes this a bijection. Suppose the
lower block has non-singular support in $M^0\subset H$. By
\eqref{eq:cov} and Proposition~\ref{prop:transport} its upper
orbit map and source projection are
\[
 F_\fs^{\cmp}=(f^\vee_{\mathcal D})^{-1}F_{M^0}f_\Sigma,
 \qquad
 q_{\rm p}^{\cmp}=\bar f_\Sigma^{-1}\,q_{\rm p}^{0,\cmp}
                      \,\E_{\omega,\eta}^{-1},
\]
where $F_{M^0}$ is restricted to the lower inducing orbit and
$q_{\rm p}^{0,\cmp}$ is given by \eqref{eq:g-real-projection}.
On the paired series use the same unnormalized projection $q_\vee$
as in Section~\ref{sec:global}. Proposition~\ref{prop:sx} gives
the comparison form of \eqref{eq:projection},
\[
 q_\vee\LL_\fs^{\cmp}=\overline F_\fs^{\cmp} q_{\rm p}^{\cmp},
\]
together with a bijection of simple labels on each fibre. On all
other lower blocks the argument of Section~\ref{sec:global} applies
unchanged. With identity reductions at trivial wild
inertia this proves the first line of \eqref{eq:ns-comparison}.
We next choose reductions for the second line.

\subsection*{Common choices on a wild summand}

We use the arithmetic indexing of wild classes fixed in Section~\ref{sec:wild}.

\begin{proposition}[Common tame embedding]\label{prop:common-tame-embedding}
Assume the hypotheses of Theorem~\ref{thm:A} and $p\nmid |W_{\rm abs}(G)|$.
Fix an elliptic wild class and its marking. One can choose a tame
$L$-embedding for its geometric reduction and a system of positive-depth
characters on the marked forms such that the toral factorization of
\cite[Rem.~4.1.5]{Kal} uses this same embedding for every non-singular
depth-zero starting pair.
\end{proposition}

\begin{proof}
Work first with geometric reciprocity. Write $\nu$ for the geometric
wild representative and make $\wh H=C_{\wh G}(\nu)$ standard.
Thus $\nu(P_F)\subset Z(\wh H)$, and the arithmetic representative is
$\omega=\nu^{-1}$. The actions on the based root datum of $\wh H$
coincide, since the conditions of carrying $\nu(u)$ to
$\nu(wuw^{-1})$ and of carrying their inverses to one another are
equivalent. Use the same $H^*,j_\omega$ and rigid fibre for both.

Use the tower $H=G^0\subset\cdots\subset G^d=G$ of \cite[\S2.3.4]{DF}.
At each stage choose one $p$-primary extension $\kappa_i$ of the
prescribed wild restriction at that stage in the connected centre of
the dual Levi, using \cite[\S2.4.5]{DF} and \cite[Lemmas 9.1--9.2]{TI-GYu}.
In particular $\kappa_0|_{P_F}=\nu$. To see directly that a pointwise
$p$-primary representative suffices, put $A=Z(\widehat{G^i})$ and
$m=|\pi_0 A|$, prime to $p$ since the connection indices divide the
relevant Weyl orders. If $\kappa^{p^n}=\partial a$, choose
$b\in A^\circ$ with $b^{p^n}=a^m$ and $mk\equiv1\bmod p^n$. Then
$(\kappa^m/\partial b)^k$ represents the same class and has values in
$A^\circ[p^n]$. Coboundaries are trivial on wild inertia because the
pinned action is tame.

Use the same cocycles on all the
marked inner forms. The tori $G^i/G^i_{\rm der}$ are canonically
identified under inner twisting. Denote the corresponding characters
pulled back to $G^i(F)$ by $\Theta_i$. Put
\begin{equation}\label{eq:positive-characters}
 \Theta_{d+1}=1,\qquad
 \psi_i=\Theta_i(\Theta_{i+1}|_{G^i(F)})^{-1},\qquad
 \Theta=\prod_{i=0}^{d}\psi_i|_{H(F)}=\Theta_0 .
\end{equation}
Use the trivial terminal character when the final depths coincide,
as in \cite[Rem.~3.6.9]{DF}, by taking the terminal extension trivial in
that case. For a central wild class the tower has no proper step and
\eqref{eq:positive-characters} gives just the central twist. Take the trivial system for
$\nu=1$.

Let $(S,\theta_0)$ be a non-singular depth-zero starting pair for $H$.
Use $F$-non-singularity in the sense of \cite[Defs.~3.1.1 and 3.4.1]{Kal}.
Set $\theta=\theta_0\,\Theta|_{S(F)}$. Ellipticity follows from
$A_H=A_G$. Since $\theta_0$ kills the positive units, the norm tests
of \cite[Lemma 2.3.3]{DF} give exactly the tower above, including $G^0=H$.
The character $\Theta$ is trivial on the image of $H_{\rm sc}(F)$,
so the non-singularity tests inside $H$ are unchanged. By
\cite[\S2.4.5 and Lemma 2.5.7]{DF} the ratios in \eqref{eq:positive-characters} have the required
depths and genericity. Together with $\theta_0$ they give a Howe
factorization. If $H=S$ and the initial depth-zero factor is required
to be trivial, absorb $\theta_0$ into the first character of $S(F)$.
This rewrites the individual Howe factorization. The equivalence
and the characters in \eqref{eq:positive-characters} remain fixed, and the product on
$S(F)$ is unchanged.

\newpart{Independence of the supporting torus.}
Use the twisted Yu convention of \cite{TI-FKS} and the packet construction
of \cite[\S4.2]{Kal}. For precision use the explicit $\chi''$-data of
\cite[(4.2.5), Notations 4.2.6 and 4.3.4]{TI-FKS} throughout. At every stage take the
same additive character of $F$, trivial on $\mathfrak p_F$ and
nontrivial on $\mathcal O_F$. If
$\alpha\in R(S,G^{i+1})\setminus R(S,G^i)$, put
$\alpha_i=\alpha|_{Z(G^i)^\circ}$. Let $X_i$ represent the depth
$r_i$ part of $\psi_i$ as in \cite[Lemma 2.5.7]{DF}. The leading term of
$a_\alpha=\langle X_i,H_\alpha\rangle$ is the one obtained from
$\theta$ on the norm of the coroot. Indeed the earlier factors are
trivial at depth $r_i$ and the later ones kill this coroot in the
simply connected group of $G^{i+1}$.

Here the leading term is common to all the marked realizations in the
following precise sense. The character $\psi_i$ factors through the
common abelianization of $G^i$. Fix a common tame splitting field
for two tori being compared. Under geometric conjugacy in $G^i$ the
projections of corresponding coroots to this abelianization agree.
Evaluating $\psi_i$ on their norms at depth $r_i$ gives the same
additive character of the graded field quotient. The trace pairing
there is nondegenerate by tame ramification, so the leading terms agree.
Equivalently one may use the same invariant linear form on the
abelianization. This argument also applies across the inner forms,
since their identifications on the abelianization are defined over $F$.
More explicitly, for a common tame splitting field $E$ the projection
of $\alpha^\vee$ to the abelianization is a cocharacter $\lambda$,
and the character tested on the graded piece is
\[
 u\longmapsto\overline\psi_i\bigl(N_{E/F}\lambda(1+u)\bigr),
 \qquad u\in E_{r_i}/E_{r_i+}.
\]
Here $\overline\psi_i$ denotes the character of the abelianization
constructed from the two cocycles in \eqref{eq:positive-characters}. This formula involves
only $\lambda$ and the fixed cocycles.

For different roots over $\alpha_i$, \cite[Lemma 5.4.9 and the argument after (4.2.5)]{TI-FKS} shows that $\ell(\alpha)a_\alpha$ depends only on
$\alpha_i$. The product $\ell(\alpha)\ell(\alpha^\vee)$ is constant
on the relevant irreducible component. Thus the argument
$\ell(\alpha^\vee)a_\alpha$ in (4.2.5) is determined up to a square
unit and a principal unit. Both are killed by the prescribed tame
quadratic restriction. The asymmetric and unramified symmetric
choices are already fixed.

It follows that the characters $\chi''_{\alpha_i}$ on the root fields
are common. Put $S^0=Z(H)^\circ$. The stage of a restricted root
$\beta=\alpha|_{S^0}\ne0$ is determined by the first $i$ for which
$\beta$ vanishes on $Z(G^{i+1})^\circ$. This follows from the
centralizer description of the tower. Since $Z(G^i)^\circ\subset S^0$,
also $\alpha_i=\beta|_{Z(G^i)^\circ}$ is determined. Set
\[
 \chi^0_\beta=\chi''_{\alpha_i}\circ N_{F_\beta/F_{\alpha_i}},
 \qquad
 \chi^0_\beta\circ N_{F_\alpha/F_\beta}=\chi''_\alpha .
\]
These are the inflated $\chi$-data of \cite[Rem.~4.1.5]{Kal} by transitivity
of norm. In fact restriction carries $-\beta$ to $-\alpha_i$ and
respects the Galois action. For a symmetric $\beta$, the involution
of $F_\beta/F_{\pm\beta}$ restricts to the nontrivial involution on
$F_{\alpha_i}$, so $F_\beta=F_{\pm\beta}F_{\alpha_i}$. The quadratic
restriction condition follows by base change for the norm character. On $R(S,H)$ use the canonical unramified data. The embedding
$J^t:\Lc H^*\to\Lc G^*$ defined by the common $\chi^0$ therefore
satisfies $\Lc j_{S,G}=J^t\circ\Lc j_{S,H}$ up to conjugacy.
Choose representatives once with the marked inclusion on $\wh H$.
The proof uses the root construction in \cite{TI-FKS}, without invoking its
analytic character formula.
\end{proof}

\begin{proposition}[Comparison for a choice of packet labels]\label{prop:packet-comparison}
In the exhaustion range one can choose the reductions in \eqref{eq:global}
so that the map formed with $\ell_H^{0,\cmp}$ satisfies \eqref{eq:ns-comparison}.
All choices for the positive-depth steps are made before choosing
an individual constituent of the lower Deligne--Lusztig representation.
\end{proposition}

\begin{proof}
For the preceding elliptic summand put
\begin{equation}\label{eq:comparison-embeddings}
  J^{\geo}_\nu(h,w)=\kappa_0(w)J^t(h,w),\qquad
  J^{\ar}_\omega=\Ch_G\circ J^{\geo}_\nu\circ\Ch_H^{-1}.
\end{equation}
Here the involutions act on the respective $L$-groups. In the standard
marking the restriction of $\Ch_G$ to $\wh H$ is $\Ch_H$ with the
induced pinning. Thus $J^{\ar}_\omega$ has the prescribed inclusion
on $\wh H$, its Weil section induces the pinned action, and its wild
restriction is $\omega$. The image of the tame section on wild
inertia is trivial in the dual coordinate. The extensions in
arithmetic coordinates are $\kappa_i^{-1}$ and give the same
$\Theta_i$.

Use the packet constructions in their native rigid coordinates for
the packet calculation below. If the native rigid pairing is reversed,
identify the rigid fibres by the band map above, and apply $I_H,I_G$
to the outputs only after comparing their labels. These operations
commute with transport along the common covered centralizer.

Let $(\varphi_0,\rho_0)$ be the native output of \cite{SX} for a non-singular depth-zero
supercuspidal $\pi_0$ of $H(F)$. Write
$\varphi_0=\Lc j_{S,H}\varphi_{S,\theta_0}$ with the canonical unramified
data inside $H$. Torus functoriality for $S\to H/H_{\rm der}$
and Proposition~\ref{prop:common-tame-embedding} give
\begin{equation}\label{eq:toral-factorization}
 J^{\geo}_\nu\varphi_0
   = J^t(\kappa_0\varphi_0)
   = \Lc j_{S,G}\varphi_{S,\theta}.
\end{equation}
All equalities involving a choice of torus embedding are on conjugacy
classes. This is the parameter of the pair in \cite[Prop.~4.1.8 and \S4.2]{Kal} with the indicated $\chi''$-data.

\newpart{Rigid sector.}
For the reference embedding take $j_{0,H}:S\to H^*$ from \cite[\S\S2,4]{SX}
and $j_0=j_\omega j_{0,H}$. The initial twisted Levi of $j_0$ is
the quasi-split $H^*$ and its vertex there is absolutely special.
These are the conditions of \cite[\S4.4]{Kal}. For an essentially depth-zero
parameter take the same Whittaker datum on the quasi-split group.
Twisting by $\Theta$ preserves genericity since it is trivial on
unipotent subgroups. The toral rigid invariant maps first to $\eta$
and then to $[z]$. Indeed the cocycle for the first transport, inserted
in $G^*$ by $j_\omega$, gives the ambient transport after the change
of reference $g$ of \cite[(21.4)]{Seed}. Explicitly, if
$j_\omega(z_H(e))=g^{-1}z(e)\gamma(g)$ and the toral reduction of
$z_H$ uses $h\in H^*(\overline F)$, the ambient reduction uses
$g j_\omega(h)$ and gives the same toral cocycle.

The full covered centralizers for $\varphi_0$ and \eqref{eq:toral-factorization} agree. An ambient
centralizer element centralizes $\nu$ and hence belongs to $\wh H$.
Inside $\wh H$ the additional cocycle is central. Taking inverse images
in the common cover proves the assertion, including the subgroup
coming from the torus. Thus the parameter extension (4.9) of \cite{Kal}
and the character used in its pushout agree in the two problems.

\newpart{Constituents.}
By \cite[Lemma 3.4.5]{Kal} the two rational normalizers are the same group
\[
  N=N_H(S)(F)_{\theta_0}=N_G(S)(F)_\theta .
\]
When $H=S$, the stabilizer quotient is trivial. Write $E_\lambda$
for the pushout of $N$ by $\lambda$ on $S(F)$, with
$[ns,c]_\lambda=[n,\lambda(s)c]_\lambda$. The map
\begin{equation}\label{eq:normalizer-pushout}
 E_\theta\longrightarrow E_{\theta_0},\qquad
 [n,c]_\theta\longmapsto[n,c\Theta(n)]_{\theta_0}
\end{equation}
is well defined since $\theta=\theta_0\Theta|_S$. It is multiplicative
because $\Theta$ is a character of $H(F)$, and the inverse uses
$\Theta^{-1}$. It fixes the central scalars and the quotient $N/S(F)$.

Use \eqref{eq:normalizer-pushout} to transport the lower extension comparison of
\cite[(4.9)--(4.10)]{Kal} to the essentially depth-zero pair in $H$.
Use the coherent geometric intertwiners of the lower depth-zero
factor. The family of cocycles is unchanged by refactorization
\cite[\S3.4, after Lemma 3.4.5]{Kal}. The twist of normalizer labels is
also the one in \cite[Prop.~3.4.6(3)]{Kal}. When $H\ne S$ the
positive factors cancel from the depth-zero coefficient since the
character denoted by $\delta_0$ in \cite[\S3.4]{Kal} is $\Theta^{-1}$.
In particular a lower normalizer label $\lambda_0$ becomes
$\Theta|_N\otimes\lambda_0$ and recovers exactly $\lambda_0$ on
removing the positive factors. When $H=S$ and $\theta_0$ has been
absorbed, $\delta_0=\theta^{-1}$, the initial coefficient is trivial
and the toral factor already contains $\theta_0$. This is the constituent rule of
\cite[Cor.~3.4.7(5) and \S4.4]{Kal}. The extension comparison is made once
for the entire set of simple modules over that invariant.

To verify that the transported comparison is a permitted packet
choice, compose the lower comparison with \eqref{eq:normalizer-pushout}. Compare
the result with any one extension comparison obtained for this
invariant by \cite[\S4.5]{Kal}. Both fix the central scalars and the
quotient. Their pointwise ratio therefore descends to a single
character $\delta_N$ of $N/S(F)$, since the common kernel is central.
If the new map is $\delta_N$ times the old one, pulling back a
representation with tautological central action tensors its label by
$\delta_N$. The identity in the proof of \cite[Lemma~4.5.8]{Kal},
together with \cite[Rem.~4.5.9]{Kal}, absorbs such a change by the
inverse change of the coherent splitting. Equivalently, starting with
the desired splitting for the transported comparison, use the
corresponding adjusted splitting for the initial comparison. This is
one choice for all constituents at that embedding. Make it on one
representative of each invariant orbit and transport by conjugation.
For a trivial quotient there is no choice to make.

\newpart{The individual representation.}
Write $\pi_0=\CInd_{B}^{H(F)}\delta$ with $B=H(F)_{[x]}$ and
$\delta$ the full irreducible coefficient for the chosen lower
constituent. The subgroup of $H(F)$ stabilizing the image of $x$
in the reduced building of $G$ is $B$. Indeed the enlarged embedding
is injective and the split central directions removed on both sides
are identical by $A_H=A_G$. With $K=BK^\dagger_{\iota,\bar x}$ the
equivalence of \cite[Cor.~3.4.14]{DF} gives
\begin{equation}\label{eq:twisted-yu}
 \E_{\omega,\eta}(\pi_0)\simeq
 \CInd_K^{G(F)}\bigl(W_{\iota,\bar x}\otimes\operatorname{infl}\delta\bigr).
\end{equation}
Inflation uses $K/K^\dagger_{\iota,\bar x}\simeq B/(B\cap K^\dagger_{\iota,\bar x})$, as in \eqref{eq:compact-generator}. The coefficient system of
\cite[Prop.~3.7.10]{DF} gives the twisted Heisenberg--Weil representation.
By \cite[\S\S3.6.6--3.6.8, Rem.~3.6.9 and Cor.~3.6.10]{DF} its character
on the initial stabilizer multiplying the Weil action is $\Theta$
and it includes the quadratic twist for the tower \eqref{eq:positive-characters}. Consequently
\eqref{eq:twisted-yu} is the twisted Yu induction for the constituent just specified.
The use of the full $\delta$ in \eqref{eq:twisted-yu} singles out the
individual irreducible within the block. For a toral initial group this statement uses simply the
product $\theta_0\Theta$ on $S(F)$. For a purely central wild
restriction it is tensoring by $\Theta$.

By \cite[Prop.~10.7]{SX} the lower map uses permitted choices of \cite{Kal}.
Transport them as above for each packet, first fixing its lower reference embedding and
then its extension comparison on each toral invariant orbit. Different
representatives of the same orbit are handled by conjugation as in
\cite[\S4.4]{Kal}. Since $\Theta$ is invariant under conjugation in $H(F)$,
\eqref{eq:normalizer-pushout} commutes with this transport. Equations \eqref{eq:toral-factorization}--\eqref{eq:twisted-yu}
and \cite[\S\S4.4--4.5]{Kal} now give an equality of enhanced classes in native coordinates
\[
 \Kal_G^{\rm nat}(\E_{\omega,\eta}\pi_0)=J^{\geo}_{\nu,*}\SX_H^{\rm nat}(\pi_0).
\]
In this identity we can pass on both sides to the sector convention
of \eqref{eq:enhanced-transport}, since dualizing an enhancement
commutes with an isomorphism of its component group.
Since the covered centralizers are the same, \eqref{eq:comparison-embeddings} implies
$\Tr_G J^{\geo}_{\nu,*}=J^{\ar}_{\omega,*}\Tr_H$, including on
enhancements. Hence
\begin{equation}\label{eq:enhanced-comparison}
 \boxed{\ \Tr_G\Kal_G(\E_{\omega,\eta}\pi_0)
       =J^{\ar}_{\omega,*}\ell_H^{0,\cmp}(\pi_0).\ }
\end{equation}

Conversely, let $\pi$ be any non-singular supercuspidal in
the indicated range. Its defining tame elliptic pair with the
compatible $\chi''$-data gives the packet in
\cite[Prop.~4.1.8 and \S4.2]{Kal}. The labelling of
\cite[\S\S4.4--4.5]{Kal} supplies its individual enhanced class.
Its parameter is discrete with trivial Deligne homomorphism.
Such parameters are torally wild here by
\cite[Lemma~4.1.3]{Kal}. Conjugate the actual wild restriction to
$\nu$ in native coordinates. Apply $(J^{\geo}_{\nu,*})^{-1}$ there,
or equivalently apply $(J^{\ar}_{\omega,*})^{-1}$ after transport.
By Proposition~\ref{prop:slices} the
enhancement specifies a unique lower rigid sector. The common
centralizer and discreteness give $A_H=A_G$ and a discrete depth-zero
parameter with trivial Deligne homomorphism on $H$. There is a unique
non-singular lower supercuspidal $\pi_0$ with this enhanced class by
\cite[Thm.~4.8 and Prop.~10.7]{SX}. Formula
\eqref{eq:enhanced-comparison} applied to $\pi_0$ returns the given
enhanced class. Injectivity of the packet parametrization, including
disjointness for distinct pairs up to the equivalences of
\cite[Cor.~3.4.7 and Prop.~4.1.8]{Kal}, identifies $\pi$ with $\E_{\omega,\eta}\pi_0$.

On non-elliptic summands use Section~\ref{sec:wild} unchanged.
The disjoint unions of Proposition~\ref{prop:slices} and the assembly
following Proposition~\ref{prop:sx} now give the global comparison by
\eqref{eq:global}, with $J_\omega=J^{\ar}_\omega$ on the elliptic
summands. For $\omega=1$ take identity reductions and the depth-zero
packet choices of \cite[Prop.~10.7]{SX}. This proves
\eqref{eq:ns-comparison}.
\end{proof}

\subsection*{Comparison with the fixed supercuspidal correspondence}

\begin{proposition}[Agreement with a fixed supercuspidal normalization]\label{prop:fixed-normalization}
Use the reductions of Proposition~\ref{prop:packet-comparison} in both \eqref{eq:global} and
\cite[(21.7)]{Seed}, with the same rational references. In the exhaustion range the
restriction of $\LL_z$ to the non-singular supercuspidals agrees
with $\Tr_G\Kal_G$ for the choices of Proposition~\ref{prop:packet-comparison} if and only if,
for every elliptic summand,
\begin{equation}\label{eq:seed-test}
 \ell_{H,\mathcal A}(\pi_0)=\Tr_H\SX_H(\pi_0)
 \qquad\bigl(\pi_0\in\Irr_{0,\cusp,\ns}(H(F))\bigr),
\end{equation}
where $\ell_{H,\mathcal A}$ is the depth-zero supercuspidal map for
the choices $\mathcal A$ of \cite[\S9.1]{Seed}, with the twist
normalization of Proposition~\ref{prop:twist}. For each fixed
summand it suffices to test \eqref{eq:seed-test} on a finite set of representatives
of unramified orbits.
\end{proposition}

\begin{proof}
Evaluate \eqref{eq:global} on $\E_{\omega,\eta}\pi_0$ and compare with \eqref{eq:enhanced-comparison}.
The parameter map $J^{\ar}_{\omega,*}$ is injective on enhanced
classes by Proposition~\ref{prop:slices}, proving both implications. The
twist rules \eqref{eq:twist} and \eqref{eq:reciprocity}--\eqref{eq:enhanced-transport} extend a match at one point to
its whole orbit. Finiteness is the argument at the end of Lemma~\ref{lem:nonsingular}.
\end{proof}

\newpart{Checking the comparison on a coefficient.}
Suppose the torus, vertex and connected seed have already been
identified. On a common stabilizer $B$ let $P_b,Q_b$ be bases of the
two systems of homogeneous lines with products $\alpha,\beta$.
A candidate comparison $P_b\mapsto c(b)Q_b$ must satisfy
$\partial c=\alpha/\beta$ and the prescribed toral identities.
Once one solution $c_0$ is fixed, the remaining possibilities have
the form $c_0\lambda$, with $\lambda$ a character trivial on degrees
whose scalars are prescribed. This follows by division of the product
identities. In a common graded presentation the required permutation
of multiplicity labels must therefore be realized by a single such
character, with the inverse character for pullback along the inverse
algebra map. One must
also respect the transports and common choices of \cite[\S9.1]{Seed}.
A permutation chosen separately for each constituent does not supply
this comparison.

Lemma~\ref{lem:nonsingular} identifies the non-singular subsets.
Agreement on their individual supercuspidal labels for a fixed system
requires \eqref{eq:seed-test}.
The matched changes in \cite[Prop.~21.15]{Seed} fix the marking and the
tame embedding. Equality with an independently prescribed parameter
requires the enhanced test of \cite[after (15.3)]{DR}.

\section{A finite test for all point stabilizers}\label{sec:grid}

The following test reduces the comparison of intertwining classes on
an inducing orbit to finitely many points. It is independent of the
vanishing argument in Section~\ref{sec:full}.
Choose an origin of the orbit and put \(T=U_M/S_\tau\),
\(W_0=W^{\fs}\), \(n=|W_0|\), \(r=\dim T\).
Use \(w\star y=c_w\,w(y)\) from \eqref{eq:affaction}, with \(w(y)\)
the linear action. For \(H\le W_0\) let \(T^{H,\star}\) and
\(T^H\) denote the affine and linear fixed loci, respectively.

\begin{proposition}\label{prop:grid}
The set
\begin{equation}\label{eq:grid}
    \mathcal G=\{y\in T:y^n=P\},\qquad P=\prod_{w\in W_0}c_w
\end{equation}
is a \(W_0\)-stable translate of \(T[n]\) of size \(n^r\).
It meets every connected component of \(T^{H,\star}\) for every
subgroup \(H\). Hence one can test \eqref{eq:last} on just one
representative of each \(W_0\)-orbit in \(\mathcal G\), using its
\emph{full} stabilizer.
\end{proposition}

\begin{proof}
The cocycle identity gives \(c_g^n g(P)=P\), proving stability.
The assertion about size follows from the power map of a complex
torus. Take \(y\in T^{H,\star}\), and put \(T_H=(T^H)^\circ\).
For the linear norm \(N_H(u)=\prod_{h\in H}h(u)\) the image lies
in \(T_H\) by connectedness. For any \(w\) we have
\[
        \prod_{h\in H}\frac{(hw)\star y}{y}
                  =N_H\left(\frac{w\star y}{y}\right).
\]
Multiply over \(H\backslash W_0\). This gives
\[
        P\,N_{W_0}(y)\,y^{-n}\in T_H .
\]
Also \(N_{W_0}(y)\in(T^{W_0})^\circ\subset T_H\).
Choose \(u\in T_H\) with \(u^n=P\,y^{-n}\).
Then \(g=yu\in\mathcal G\) lies in the component \(yT_H\).

For the last assertion take \(H=(W_0)_y\). One may have
\((W_0)_g\supsetneq H\). On both sides the class at \(y\) equals
the restriction to \(H\) of the class at \(g\). To recall the
argument, the isogeny \(U_M\to T\) maps \((U_M^H)^\circ\) onto
\(T_H\) by exactness on invariant Lie algebras. For such a lift
\(x\) of \(u\), keep the rational implementing operators. Their
class changes by the inverse class of the evaluated section defect
\(x(s_as_bs_{ab}^{-1})\) on \(H\). This is a homomorphism of
\(x\) from a divisible torus to a group killed by \(|H|\), hence
trivial. On the parameter side the Frobenius value can likewise
be lifted in the connected \(H\)-fixed part of the inertia-fixed
central torus, by the same Lie algebra argument for Frobenius
coinvariants. This leaves the covered transporter equations over
\(H\) and the enhancement unchanged. Finally conjugation transports
classes between points of one \(W_0\)-orbit.
\end{proof}

\paragraph{Reducing the number of comparisons.}
In \eqref{eq:ratio} the group \(B\) and the cocycle \(\ds\)
are fixed on a marked unramified orbit. Twists are trivial on
the connected parahoric and alter the internal operators by the
common characters of Appendix~\ref{sec:const}. In particular
\(W_0\subset B\). Thus the \emph{quotient} of the two classes
is constant across components having the same stabilizer.
It suffices to keep the inclusion-maximal stabilizers occurring
on \(\mathcal G\), up to conjugacy. Every actual stabilizer is
contained in one of them by Proposition~\ref{prop:grid}.
This last reduction uses \eqref{eq:ratio}, whereas the grid itself
only uses constancy after restriction on a fixed component.

There is also a lattice method to avoid listing \(n^r\) points.
For each subgroup \(H\), let \(\Lambda=X^*(T)\) and set
\[
 \Lambda_H=\sum_{h\in H}(1-h^*)\Lambda,\qquad
 h^*\lambda=\lambda\circ h.
\]
The equations for \(T^{H,\star}\) prescribe
\(y((1-h^*)\lambda)=\lambda(c_h)\), viewing \(y\) as a character
of \(\Lambda\). Test the integral relations of these generators.
If the values define a character on \(\Lambda_H\), a solution
exists by divisibility of \(\C^\times\). The distinct components
are obtained by extending the character to the saturation of
\(\Lambda_H\), which can be done by Smith normal form.
Within a component subtract the fixed loci of the elements
outside \(H\) to obtain the exact stratum. It is empty precisely
when one such element fixes the entire component, by irreducibility.
For \eqref{eq:ratio} it suffices instead to retain maximal subgroups
with nonempty fixed locus.

\paragraph{An example of the jump.}
On \(T=(\C^\times)^2\) let two commuting involutions act by
\((x,y)\mapsto(c_1/x,y)\) and \((x,y)\mapsto(x,c_2/y)\) for
\(c_1,c_2\ne0\). Off the divisors \(x^2=c_1\), \(y^2=c_2\) the
stabilizer is trivial, and on just one divisor it is cyclic.
The four intersections have stabilizer \(C_2^2\). Each occurs
in \(\mathcal G=\{x^4=c_1^2,\ y^4=c_2^2\}\). Only at the
intersections can the two classes differ. For generators \(a,b\)
the quotient of their alternating values is
\(\ds(a,b)/\ds(b,a)\), which is one by \eqref{eq:full}.

\paragraph{For a fixed ambient group.}
There are finitely many relevant rational Levi classes and reduced
vertex orbits. At each vertex, ordinary unramified characters
can normalize the action of a free lattice of split central
uniformizers, since their degrees have full rank and characters
extend from sublattices. The remaining fixer quotient modulo that
lattice and the positive radical is finite. Thus there are finitely
many depth-zero blocks for this \(J\). For this group the number of test points is
at most \(\sum_{\fs}|W^{\fs}|^{\dim T_{\fs}}\) over those blocks.

The translate in \eqref{eq:grid} matters if the chosen origin is
not fixed by \(W_0\). Equivalently, choose \(u_0^n=P\) and move
the origin to \(u_0\). The new translation factors
\(c'_w=u_0^{-1}c_w w(u_0)\) satisfy \((c'_w)^n=1\), and the
test set in these coordinates is exactly \(T[n]\).

\subsection{Checking an independently chosen system}
For an explicit check on \(L\) one can compute the cocycles
without decomposing induced representations. In the setting of
Lemma~\ref{lem:module}, solve the linear intertwining equations for
\(D_a\) using generators of \(\GLin\). A finite generating set
exists since \(R_0\) is finitely generated abelian of finite index.
The nonzero solutions are invertible and unique up to scalar.
Formula \eqref{eq:factor} gives
\[
  \xi_m(a,b)=\frac{1}{\dim U}
  \tr\!\left(D_aD_b D_{ab}^{-1}U(u_{a,b})^{-1}\right).
\]
Use \((m,U)=(\alpha,X)\) and \((\beta,W)\) when the two
reconstructions above apply. For a different prescription one
can start with the actual section operators in \eqref{eq:conv}
instead. Write \(d(a,b)\) for the ratio of the two resulting
normalized multipliers.

Let \(C_1,C_2\) be the free abelian groups on nonidentity elements
and ordered pairs of nonidentity elements of \(L\), respectively.
Form the integer matrix of
\[
       D:C_2\longrightarrow C_1,\qquad
       [a,b]\longmapsto [a]+[b]-[ab],\qquad [1]=0 .
\]
Compute an integral basis of \(\ker D\). The classes agree exactly
when every basis vector \(z\) satisfies
\[
                    \prod_{a,b} d(a,b)^{z_{a,b}}=1 .
\]
Indeed \(d\) then factors through \(\operatorname{im}D\), and
the resulting character extends to \(C_1\) by divisibility of
\(\C^\times\). Such an extension is the required scalar cochain.
Conversely a coboundary vanishes on these relations. For the
simultaneous choice, \eqref{eq:full} and \eqref{eq:ratio} prove
all these equalities at once.

\section*{Acknowledgments}
\addcontentsline{toc}{section}{Acknowledgments}
The author used ChatGPT to explore proof strategies, develop and revise
parts of the arguments, and edit the exposition. The author takes
responsibility for the statements and proofs in this paper.

\phantomsection

\bigskip
\noindent\begin{minipage}{\textwidth}
\small
Department of Mathematics, Indian Institute of Science Education and Research Pune,\\
Dr. Homi Bhabha Road, Pashan, Pune 411 008, India\par
\emph{Email address:} \href{mailto:manish@iiserpune.ac.in}{\nolinkurl{manish@iiserpune.ac.in}}
\end{minipage}
\end{document}